\documentclass[11pt]{amsart}
\usepackage[margin=1.1in]{geometry}
\usepackage{amsmath,amssymb,amsthm,mathtools}
\usepackage{xcolor}
\usepackage[colorlinks=true,linkcolor=blue!60!black,citecolor=blue!60!black]{hyperref}

\newtheorem{theorem}{Theorem}

\newtheorem{lemma}{Lemma}[section]
\newtheorem{proposition}[lemma]{Proposition}
\newtheorem{corollary}[lemma]{Corollary}
\theoremstyle{definition}

\newtheorem{remark}[lemma]{Remark}
\newtheorem{example}[lemma]{Example}
\numberwithin{equation}{section}

\newcommand{\R}{\mathbb{R}}
\newcommand{\C}{\mathbb{C}}
\newcommand{\N}{\mathbb{N}}
\newcommand{\Z}{\mathbb{Z}}
\newcommand{\T}{\mathbb{T}}
\newcommand{\bG}{\overline{G}}
\newcommand{\LL}{\mathbf{L}}
\newcommand{\eps}{\varepsilon}
\newcommand{\sess}{\sigma_{e}}
\newcommand{\sap}{\sigma_{ap}}
\newcommand{\per}{\operatorname{Per}}
\newcommand{\ind}{\operatorname{ind}}
\newcommand{\supp}{\operatorname{supp}}
\newcommand{\dist}{\operatorname{dist}}
\newcommand{\ip}[2]{\langle #1, #2\rangle}

\title[Weighted composition operators in $C^{(1)}(\bG)$]{The spectrum of weighted composition operators\\ in spaces of continuously differentiable functions}

\author{Arkady Kitover}
\address{Department of Mathematics, Community College of Philadelphia, Philadelphia, PA, USA}
\email{akitover@ccp.edu}


\begin{document}

\begin{abstract}
Let $G\subset\R^n$ be a bounded domain whose inner metric is equivalent to the
Euclidean one, let $\varphi$ be a $C^{1}$-diffeomorphism of $\bG$ onto itself
whose periodic points form a set of first category, and let $M\in C^{(1)}(\bG)$
have no zeros. We study the spectrum of $Tf=M\cdot(f\circ\varphi)$ in $C^{(1)}(\bG)$
through the operator $(\LL\omega)(x)=M(x)D\varphi(x)^{T}\omega(\varphi(x))$ induced on
continuous vector fields; let $\rho_-\le\rho_+$ be its inner and outer spectral
radii. Our main results are the following.
(1) The Fredholm, Weyl and Browder spectra of $T$ equal the annulus
$\{\rho_-\le|z|\le\rho_+\}$, the upper semi-Fredholm spectrum equals the approximate point
spectrum of $\LL$, and outside the annulus the spectrum consists of the roots of
$\lambda^p=M_p(x)$ at periodic points $x$; in every gap of $\sigma(\LL)$ the index of $T-\lambda$ is $-\infty$.
(2) For north--south (source--sink) maps whose derivatives at the two fixed points have eigenvalues of
equal modulus, all six essential spectra are determined, and the index $+\infty$ occurs; for
general $\varphi$, periodic points force explicit (possibly empty) annuli into the lower semi-Fredholm spectrum.
(3) The description of the essential spectra extends to $C^{(m)}(\bG)$, and we show what
remains true when the periodic points have non-empty interior.
\end{abstract}

\maketitle

\section{Introduction}

Weighted composition operators $Tf=M\cdot(f\circ\varphi)$ are closely tied to
the structure of the spaces on which they act: every unital endomorphism of a
commutative semisimple Banach algebra acts on Gelfand transforms as a
composition $\hat f\mapsto\hat f\circ\varphi$.

The spectra of automorphisms and weighted automorphisms of commutative Banach
algebras have been studied extensively, starting from the theorem of Kamowitz and
Scheinberg \cite{KS} (see also \cite{Jo,Hu,Sc,GK,Ka}) that $\sigma(U)$ contains the unit circle
if $U$ is an automorphism of a commutative semisimple Banach algebra with $U^N\neq I$ for all
$N$. For weighted automorphisms see \cite{Ki79,KO}; for weighted composition operators in
$C(K)$ and weighted automorphisms of uniform algebras the spectrum was described in terms of the dynamics of $\varphi$
in \cite{K11}, and weighted isometric endomorphisms of uniform algebras were studied in
\cite{KO9}. By \cite[Example~4.3]{KO}, for a non-periodic elliptic M\"obius transformation $\varphi$
of the unit disc and an invertible weight, the spectrum in the algebra of continuously
differentiable functions coincides with the spectrum in $C(\overline{\mathbb D})$.

A closely related line of work concerns weighted shift operators in spaces of
continuous vector-valued functions. Mather \cite{Ma} proved, for the operator
$\zeta\mapsto Dg\circ\zeta\circ g^{-1}$ induced by a diffeomorphism $g$ of a
compact manifold on continuous vector fields, that its spectrum is rotation
invariant when the non-periodic points are dense, and that the unit circle
misses the spectrum if and only if $g$ is Anosov, i.e.\ the derivative cocycle
has an exponential dichotomy. His arguments apply to general weighted shifts of
vector-valued functions, and the theory was developed further by Antonevich and
Lebedev \cite{An,AL} and by Chicone and Latushkin \cite{CL}.

In spaces of smooth functions the situation is different, because $T$ acts
not only on the values of $f$ but also on its derivatives. For functions of one
variable, Antonevich and Serin' Aliu Lo \cite{ASL} showed that if $\alpha$ is a
$C^k$ bijection of a segment or a circle $X$, then the Fredholm spectrum of
$a\,T_\alpha$ in $C^k(X)$ coincides with the spectrum of $|\alpha'|^k a\,T_\alpha$ in
$C(X)$, and that the rest of the spectrum in $C^k(X)$ consists of at most countably
many eigenvalues of finite multiplicity; Antonevich \cite{An82} proved the
analogous result in $W^l_p(X)$. For $k=1$ these results are the one-dimensional
counterpart of Theorem~\ref{t:A}(1),(2): the Fredholm spectrum is governed by
the weighted shift acting on derivatives, and outside it there are only
eigenvalues. The spectrum and all the essential spectra of invertible weighted
composition operators in $C^{(n)}[0,1]$, in the algebras $\mathrm{Lip}_1^n[0,1]$ and in
Sobolev spaces were described in \cite{K16}. The case of a domain in $\R^m$,
$m>1$, was posed there as an open problem \cite[\S5, Problem~(3)]{K16}.
Belitskii and Bykov \cite{BB} described the range of $I-R$, where
$(R\phi)(x)=A(x)\phi(F(x))$ is a weighted substitution operator in $C^k$, in terms of
the cohomology of invariant coverings. In particular, for structurally stable
diffeomorphisms of the circle, $R-z$ is semi-Fredholm at all interior points $z$ of
the spectrum except on finitely many resonance circles \cite[Theorem~2.2]{BB}, and
for a diffeomorphism of $S^n$ with one attracting and one repelling fixed point the
range of $I-R$ is closed and its kernel finite-dimensional when $k$ is large
enough \cite[Example~4.1]{BB}; see the remark after Theorem~\ref{t:ns}. The aim
of this paper is to describe the spectrum of $T$ in $C^{(1)}(\bG)$, where $G$
is a domain in $\R^n$ of any dimension, for general $C^1$-diffeomorphisms
$\varphi$. Unlike in \cite[Example~4.3]{KO}, the
derivatives of the iterates of $\varphi$ need not be bounded, and then the
spectrum in $C^{(1)}(\bG)$ is governed by the derivative cocycle rather than by
the weight alone.

\subsection{Setting}
Let $G\subset\R^n$ be a bounded domain satisfying
\begin{itemize}
\item[(a)] any two points $x,y\in G$ can be joined by a rectifiable path in $G$
  of length at most $C_G|x-y|$.
\end{itemize}
No regularity of $\partial G$ is assumed (see Remark~\ref{r:boundary}).
Let $X=C^{(1)}(\bG)$ be the space of complex-valued functions $f\in C^1(G)$
such that $f$ and $\nabla f$ extend continuously to $\bG$, with the norm
\[
\|f\|=\max(\|f\|_\infty,\|\nabla f\|_\infty).
\]
Our standing hypotheses are:
\begin{itemize}
\item[(H)] $\varphi$ is a $C^{1}$-diffeomorphism of $\bG$ onto itself and
  $M\in X$ has no zeros on $\bG$;
\item[(Per)] the set $\per(\varphi)$ of periodic points of $\varphi$ is of first
  category in $\bG$.
\end{itemize}
Under (H) the operator $Tf=M\cdot(f\circ\varphi)$ is bounded and invertible in
$X$ (Remark~\ref{r:inv}). We write $\varphi_k$ for the $k$-th iterate
($k\in\Z$), $M_k=\prod_{j=0}^{k-1}M\circ\varphi_j$ for $k\ge0$, and $p(x)$ for
the least period of a periodic point $x$. A periodic point $x$ of least period
$p$ is \emph{attracting} (resp.\ \emph{repelling}) if all eigenvalues of
$D\varphi_p(x)$ have modulus $<1$ (resp.\ $>1$).

\subsection{The derivative operator}\label{ss:deriv}
Let $E=C(\bG,\C^n)$ be the space of continuous vector fields, with the sup-norm
of the Hermitian norm. By the chain rule,
\[
\nabla(Tf)=\LL(\nabla f)+(f\circ\varphi)\nabla M,\qquad
(\LL\omega)(x)=M(x)\,D\varphi(x)^{T}\omega(\varphi(x)).
\]
Condition (a) implies that the second term defines a compact operator $f\mapsto(f\circ\varphi)\nabla M$
from $X$ to $E$. Thus, modulo compact
operators, $T$ acts on gradients as the weighted shift $\LL$ of the derivative
cocycle. Put
\[
\rho_+=r(\LL)=\lim_{k\to\infty}\Bigl(\max_{x\in\bG}|M_k(x)|\,\|D\varphi_k(x)\|\Bigr)^{1/k},\qquad
\rho_-=r(\LL^{-1})^{-1} .
\]
Then $0<\rho_-\le\rho_+$. Both radii can be expressed in terms of the
invariant measures of $\varphi$; see \eqref{e:radii} below.

\emph{Extreme Lyapunov exponents.} For an invertible matrix $B$ we put
$\mathfrak m(B)=\|B^{-1}\|^{-1}=\min_{|v|=1}|Bv|$. Let $\mu$ be an ergodic
$\varphi$-invariant Borel probability measure on $\bG$. Since
\[
\|D\varphi_{k+l}(x)\|\le\|D\varphi_l(\varphi_kx)\|\,\|D\varphi_k(x)\|,\qquad
\mathfrak m(D\varphi_{k+l}(x))\ge\mathfrak m(D\varphi_l(\varphi_kx))\,\mathfrak m(D\varphi_k(x)),
\]
the sequence $\int\log\|D\varphi_k\|\,d\mu$ is subadditive and the sequence
$\int\log\mathfrak m(D\varphi_k)\,d\mu$ is superadditive. So the limits
\begin{equation}\label{e:lyap}
\chi_1(\mu)=\lim_{k\to\infty}\frac1k\int\log\|D\varphi_k\|\,d\mu,\qquad
\chi_n(\mu)=\lim_{k\to\infty}\frac1k\int\log\mathfrak m(D\varphi_k)\,d\mu
\end{equation}
exist; they are the largest and smallest Lyapunov exponents of $D\varphi$ with respect to $\mu$,
but we use only definition \eqref{e:lyap}. Since $D\varphi_{-k}(y)=D\varphi_k(\varphi_{-k}y)^{-1}$, the invariance of
$\mu$ gives, indicating the map when necessary,
\begin{equation}\label{e:inverse}
\chi_n(\mu;\,\varphi)=-\chi_1(\mu;\,\varphi^{-1}).
\end{equation}

\emph{The radii.} We have
\begin{equation}\label{e:radii}
\log\rho_+=\sup_{\mu}\Bigl(\int\log|M|\,d\mu+\chi_1(\mu)\Bigr),\qquad
\log\rho_-=\inf_{\mu}\Bigl(\int\log|M|\,d\mu+\chi_n(\mu)\Bigr),
\end{equation}
where $\mu$ runs over the ergodic $\varphi$-invariant probability measures.
Indeed,
\[
F_k(x)=\log\bigl(|M_k(x)|\,\|D\varphi_k(x)\|\bigr)
\]
is a continuous subadditive sequence over $\varphi$, and
$\frac1k\max_xF_k=\frac1k\log\|\LL^k\|\to\log\rho_+$ (for the equality
$\max_xF_k=\log\|\LL^k\|$ see \eqref{e:Lk}). Since
$\frac1k\int\log|M_k|\,d\mu=\int\log|M|\,d\mu$ by the invariance of $\mu$, we
have $\lim_k\frac1k\int F_k\,d\mu=\int\log|M|\,d\mu+\chi_1(\mu)$. Hence the first
formula is Schreiber's theorem on growth rates of subadditive functions
\cite[Theorem~1, p.~336]{Sch}; the non-trivial inequality
$\log\rho_+\le\sup_\mu(\dots)$ is also the semi-uniform subadditive ergodic
theorem of Sturman and Stark \cite[Theorem~1.7, p.~119]{SS}. For the second
formula note that the pair $(\psi,\widetilde M)$, $\widetilde M=1/(M\circ\psi)$, has vector
operator $\LL^{-1}$ (\S\ref{ss:eigper}, Step~5), its ergodic measures are those of $\varphi$,
and $\int\log|\widetilde M|\,d\mu=-\int\log|M|\,d\mu$; apply the first formula to
it and use \eqref{e:inverse}. The supremum and the infimum in \eqref{e:radii}
are attained: by subadditivity
$\mu\mapsto\lim_k\frac1k\int F_k\,d\mu=\inf_k\frac1k\int F_k\,d\mu$ is affine and
upper semicontinuous on the compact convex set of invariant measures, so it
attains its maximum on a closed face, which contains an extreme point, that is,
an ergodic measure. For the infimum apply this to the pair $(\psi,\widetilde M)$.
Formulas of this type for weighted shift operators in spaces of vector-valued
functions are due to Latushkin and Stepin \cite{LS90,LS91} and
Antonevich \cite{An}; see also Johnson, Palmer and Sell \cite{JPS} and
Antonevich, Bakhtin and Lebedev \cite{ABL}. We have included the short derivation above for
completeness.

\emph{The weight alone.} Put
\begin{equation}\label{e:eta}
\eta_-=\exp\min_\mu\int\log|M|\,d\mu,\qquad \eta_+=\exp\max_\mu\int\log|M|\,d\mu,
\end{equation}
where $\mu$ runs over the $\varphi$-invariant Borel probability measures; the
extrema are attained, at ergodic measures, because $\mu\mapsto\int\log|M|\,d\mu$
is affine and weak$^*$ continuous. The numbers $\eta_+$ and $\eta_-^{-1}$ are the
exponential growth rates of $\max_x|M_k(x)|$ and $\max_x|M_k(x)|^{-1}$
(Lemma~\ref{l:unifM}); equivalently, $\eta_+$ and $\eta_-^{-1}$ are the spectral radii of the
operators $f\mapsto M\cdot(f\circ\varphi)$ and $f\mapsto(f\circ\psi)/(M\circ\psi)$ on $C(\bG)$ \cite[Theorem~3.23]{K11}.
For a periodic point $x$ of least period $p$ put
$\gamma(x)=|M_p(x)|^{1/p}$; this number depends only on the orbit of $x$. The
invariant measure equidistributed on the orbit of $x$ shows that
\begin{equation}\label{e:gamma}
\eta_-\le\gamma(x)\le\eta_+ .
\end{equation}

\subsection{Essential spectra}\label{ss:ess}
Recall that a bounded operator $S$ on a Banach space is \emph{upper
semi-Fredholm} ($S\in\Phi_+$) if its range is closed and its kernel is
finite-dimensional, \emph{lower semi-Fredholm} ($S\in\Phi_-$) if its range is
closed and of finite codimension, \emph{semi-Fredholm} if
$S\in\Phi_+\cup\Phi_-$, and \emph{Fredholm} if $S\in\Phi_+\cap\Phi_-$. For a
semi-Fredholm $S$ the index $\ind S=\dim\ker S-\operatorname{codim}S(X)$ is
defined, with values in $\Z\cup\{\pm\infty\}$; it equals $-\infty$ exactly when
$S\in\Phi_+\setminus\Phi_-$ and $+\infty$ exactly when $S\in\Phi_-\setminus\Phi_+$.
For a bounded operator $T$ we use the following essential spectra:
\begin{itemize}
\item the \emph{upper semi-Fredholm spectrum}
  $\sigma_{uF}(T)=\{\lambda:T-\lambda\notin\Phi_+\}$;
\item the \emph{lower semi-Fredholm spectrum}
  $\sigma_{lF}(T)=\{\lambda:T-\lambda\notin\Phi_-\}$;
\item the \emph{semi-Fredholm spectrum}
  $\sigma_{sF}(T)=\sigma_{uF}(T)\cap\sigma_{lF}(T)$, the set of $\lambda$ for
  which $T-\lambda$ is not semi-Fredholm;
\item the \emph{Fredholm spectrum}
  $\sess(T)=\sigma_{uF}(T)\cup\sigma_{lF}(T)$, the set of $\lambda$ for which
  $T-\lambda$ is not Fredholm;
\item the \emph{Weyl spectrum} $\sigma_w(T)$, the set of $\lambda$ for which
  $T-\lambda$ is not Fredholm of index $0$;
\item the \emph{Browder spectrum} $\sigma_b(T)=\sess(T)\cup\operatorname{acc}\sigma(T)$,
  where $\operatorname{acc}\sigma(T)$ is the set of accumulation points of
  $\sigma(T)$. Equivalently, $\sigma_b(T)$ is obtained from $\sigma(T)$ by
  removing the isolated points of $\sigma(T)$ that are eigenvalues of finite
  algebraic multiplicity.
\end{itemize}
These sets are compact, and
\[
\sigma_{sF}(T)=\sigma_{uF}(T)\cap\sigma_{lF}(T),\qquad
\sigma_{uF}(T)\cup\sigma_{lF}(T)=\sess(T)\subseteq\sigma_w(T)\subseteq\sigma_b(T)\subseteq\sigma(T).
\]
Moreover $\partial\sess(T)\subseteq\sigma_{sF}(T)$, and all six sets are
non-empty when the underlying space is infinite-dimensional; see
\cite[Ch.~IV, \S\S5.1--5.6]{Kato} and \cite{GGK}. In the notation of \cite[Ch.~I, \S4]{EE}, $\sigma_{sF}$, $\sigma_{uF}$, $\sess$, $\sigma_w$ and $\sigma_b$ are
$\sigma_{e1},\dots,\sigma_{e5}$; Kato's essential spectrum \cite[Ch.~IV, \S5.6]{Kato} is $\sigma_{sF}$.
Finally, the \emph{approximate point spectrum} $\sap(S)$ of a bounded operator $S$ is the set of
$\lambda$ for which $S-\lambda$ is not bounded below, i.e.\ for which there are unit vectors $x_k$ with
$(S-\lambda)x_k\to0$.

\subsection{Main results}

\begin{theorem}\label{t:A}
Assume (a), (H) and (Per). Then:
\begin{enumerate}
\item $\sess(T)=\sigma_w(T)=\sigma_b(T)=\{\rho_-\le|z|\le\rho_+\}$, where $\rho_\pm$ are given by
  \eqref{e:radii}. In particular, the essential spectral radius of $T$ is $\rho_+$.
\item If $|\lambda|>\rho_+$ or $|\lambda|<\rho_-$, then $T-\lambda$ is Fredholm of index $0$, and
  $\lambda\in\sigma(T)$ if and only if there is a periodic point $x$, of least period $p$,
  with $M_p(x)=\lambda^p$. Every such $x$ is attracting if $|\lambda|>\rho_+$ and repelling if
  $|\lambda|<\rho_-$. The points of $\sigma(T)$ outside the annulus are isolated eigenvalues of
  finite algebraic multiplicity, and every eigenfunction $f$ with $Tf=\lambda f$ is non-zero
  at some periodic point $x$ with these properties.
\item $\sigma_{uF}(T)$, $\sigma_{lF}(T)$ and $\sigma_{sF}(T)$ lie in $\{\rho_-\le|z|\le\rho_+\}$ and contain
  both circles $|z|=\rho_\pm$. The set $\sigma_{uF}(T)$ is rotation invariant, and $\sigma_{lF}(T)$
  is rotation invariant if and only if $\sigma_{sF}(T)$ is. In particular
  $\sigma_{uF}(T)$, $\sess(T)$, $\sigma_w(T)$ and $\sigma_b(T)$ are rotation invariant.
\item $\sigma(T)=\{\rho_-\le|z|\le\rho_+\}\ \cup\ \bigl\{\lambda:\ \lambda^{p(x)}=M_{p(x)}(x)\ \text{for some }x\in\per(\varphi)\bigr\}$.
\end{enumerate}
\end{theorem}

\noindent The finer structure of the semi-Fredholm spectra inside the annulus
is described by the operator $\LL$ of \S\ref{ss:deriv}.

\begin{theorem}\label{t:SF}
Assume the hypotheses of Theorem~\ref{t:A}.
\begin{enumerate}
\item $\sigma_{uF}(T)=\sap(\LL)$. For every $\lambda$ with $\rho_-\le|\lambda|\le\rho_+$ and $\lambda\notin\sap(\LL)$,
  the operator $T-\lambda$ is upper semi-Fredholm with $\ind(T-\lambda)=-\infty$, i.e.\ it has
  closed range of infinite codimension.
\item $\sigma_{lF}(T)=\bigl(\sess(T)\setminus\sap(\LL)\bigr)\cup\sigma_{sF}(T)$, a disjoint union, and
  \[
  \partial\sigma(\LL)\subseteq\sigma_{sF}(T)\subseteq\sap(\LL)\subseteq\sigma(\LL).
  \]
\end{enumerate}
\end{theorem}

\noindent The set $\sigma(\LL)$ is rotation invariant and contains the circles
$|z|=\rho_\pm$ (Proposition~\ref{p:specL}); it has at most $n$ components, and its
gaps, i.e.\ the bounded components of $\C\setminus\sigma(\LL)$ other than $\{|z|<\rho_-\}$, are open
annuli (Lemma~\ref{l:prelim}, Proposition~\ref{p:ncomp}). By Theorem~\ref{t:SF}(1) the gaps,
and also $\sigma(\LL)\setminus\sap(\LL)$, lie in $\sigma_{lF}(T)\setminus\sigma_{uF}(T)$.

The next theorem collects the consequences of Theorems~\ref{t:A} and~\ref{t:SF} for
the spectral radii, for connectedness, and for the relations between the
spectra.

\begin{theorem}\label{t:rel}
Assume (a) and (H), and let $\eta_\pm$ be given by \eqref{e:eta}. Then (1) holds.
If in addition (Per) holds, then (2) and (3) hold.
\begin{enumerate}
\item \emph{Radii.} $r(T)=\max(\rho_+,\eta_+)$ and $r(T^{-1})^{-1}=\min(\rho_-,\eta_-)$.
  Each of the six essential spectra of \S\ref{ss:ess} has outer radius
  $\max|z|=\rho_+$ and inner radius $\min|z|=\rho_-$; in particular the essential
  spectral radii of $T$ and $T^{-1}$ are $\rho_+$ and $\rho_-^{-1}$.
\item \emph{Connectedness.} $\sess(T)=\sigma_w(T)=\sigma_b(T)$ is connected. The following
  are equivalent:
  \begin{enumerate}
  \item[(i)] $\sigma(T)$ is connected;
  \item[(ii)] $\sigma(T)$ is rotation invariant;
  \item[(iii)] $\sigma(T)=\sigma_b(T)=\{\rho_-\le|z|\le\rho_+\}$;
  \item[(iv)] $\rho_-\le\eta_-$ and $\eta_+\le\rho_+$;
  \item[(v)] $r(T)=\rho_+$ and $r(T^{-1})^{-1}=\rho_-$;
  \item[(vi)] $\sigma(T)$ has no isolated points.
  \end{enumerate}
  The sets $\sigma_{uF}(T)$, $\sigma_{lF}(T)$ and $\sigma_{sF}(T)$ need not be connected.
\item \emph{Inclusions.} $\sigma_{uF}(T)=\sess(T)$ if and only if
  $\sap(\LL)=\{\rho_-\le|z|\le\rho_+\}$, that is, if and only if there is no $\lambda$ with
  $\ind(T-\lambda)=-\infty$. Each of the general inclusions
  $\sigma_{sF}\subseteq\sigma_{uF}$, $\sigma_{sF}\subseteq\sigma_{lF}$, $\sigma_{uF}\subseteq\sess$, $\sigma_{lF}\subseteq\sess$ and
  $\sigma_b\subseteq\sigma$ of \S\ref{ss:ess} is an equality for some $(\varphi,M)$ and proper for
  others (Remark~\ref{r:sharp}).
\end{enumerate}
\end{theorem}

\noindent Thus, under (Per), of the rotation invariant essential spectra, $\sess$,
$\sigma_w$ and $\sigma_b$ always coincide, while $\sigma_{uF}$ can be a proper subset of
them, even when $\sigma(\LL)$ has no gaps. Part (1) also has a purely dynamical
consequence, valid under (a) and (H) alone: if $\int\log|M|\,d\mu>\log\rho_+$ for
some invariant $\mu$, then $r(T)=\eta_+>\rho_+$, so by Theorem~\ref{t:A}(2) (which
holds without (Per), Proposition~\ref{p:free}(2)) the maximum of $\int\log|M|\,d\mu$
is attained at the orbit measure of an attracting periodic point.

\begin{remark}[sharpness of Theorems~\ref{t:A}, \ref{t:SF} and~\ref{t:rel}]\label{r:sharp}
These statements cannot be improved in general. In the disc of Example~\ref{ex:disc}
(a north--south map, Corollary~\ref{c:ns} and Example~\ref{ex:disc3}) with $\rho_-<\rho_+$, case~I means
that $\rho_+$ is attained at the attracting fixed point and case~II that it is attained at the
repelling one. The essential spectra in the examples are:
\begin{center}
\begin{tabular}{lll}
Example & smaller essential spectra & larger ones \\ \hline
disc, case I & $\sigma_{sF}=\sigma_{lF}=\partial\sigma(\LL)$ (two circles) & $\sigma_{uF}=\sap(\LL)=\sess$ \\
disc, case II & $\sigma_{sF}=\sigma_{uF}=\sap(\LL)=\partial\sigma(\LL)$ (two circles) & $\sigma_{lF}=\sess$ \\
torus (Ex.~\ref{ex:torus}) & $\sigma_{sF}=\sigma_{uF}=\sigma(\LL)$ (three circles) & $\sigma_{lF}=\sess$ \\
interval (Ex.~\ref{ex:interval}) & all six essential spectra coincide & \\
\end{tabular}
\end{center}
\begin{itemize}
\item So each inclusion of Theorem~\ref{t:rel}(3) between $\sigma_{sF},\sigma_{uF},\sigma_{lF}$ and $\sess$ can be proper or an
  equality, the bounds in Theorems~\ref{t:A}(3) and~\ref{t:SF}(2) are attained, and $\sigma_{uF}$, $\sigma_{lF}$, $\sigma_{sF}$
  need not be connected. In case~II, $\sigma(\LL)\setminus\sap(\LL)\ne\emptyset$, since $\sigma(\LL)$ is the whole annulus for the disc (Proposition~\ref{p:conn}), and in the torus example the
  gaps of $\sigma(\LL)$ lie in $\sigma_{lF}\setminus\sigma_{uF}$.
\item $\sigma_b(T)\subsetneq\sigma(T)$ in Example~\ref{ex:interval}, where $r(T)=\eta_+=4>\rho_+=2$ and $\sigma(T)$ contains
  the isolated eigenvalues $1$ and $4$, so it is not rotation invariant; $\sigma_b(T)=\sigma(T)$ in the disc
  with $M\equiv1$.
\item The inclusion $\partial\sigma(\LL)\subseteq\sigma_{sF}(T)$ can be strict (Example~\ref{ex:inside}).
\item Condition (Per) cannot be dropped: without it, $\sess(T)$ (Remark~\ref{r:noPer}) and even
  $\sigma(\LL)$ and all six essential spectra (Example~\ref{ex:rot}) can fail to be rotation invariant.
\end{itemize}
\end{remark}

\subsubsection*{Further results}
The derivative operator $\LL$ can have gaps in its spectrum: for a hyperbolic
toral automorphism on a thickened torus in $\R^3$ (Example~\ref{ex:torus}),
$\sigma(\LL)$ is three circles. Nevertheless, the index of $T-\lambda$ is $-\infty$ in every
gap (Proposition~\ref{p:gaps}), so $\sess(T)$ is always the full annulus and
Theorem~\ref{t:A} gives $\sigma(T)$ completely.

On $\sap(\LL)$ the lower semi-Fredholm spectrum is harder to determine (on
$\sigma(\LL)\setminus\sap(\LL)$ it is given by Theorem~\ref{t:SF}); its complete description is the
main open problem of the paper (Section~\ref{s:open}). In
Section~\ref{s:per} we show, under (a) and (H) alone, that every periodic point
in $G$, and every suitably attracting or repelling periodic point on
$\partial G$, forces explicit, possibly empty, annuli into $\sigma_{lF}(T)$, on which
$\dim\ker(T^*-\lambda)=\infty$ (Theorem~\ref{t:per}). For north--south maps (one attracting and one
repelling fixed point, all other orbits running from the second to the
first) we go further (Section~\ref{s:ns}). On the open annulus, $T-\lambda$ is
surjective with infinite-dimensional kernel, or upper semi-Fredholm (indeed
bounded below, with at most one exception) with range of infinite
codimension, according as $\rho_+$ is attained at the attracting or at
the repelling fixed point, provided the eigenvalues of the derivative at each fixed point
have equal moduli. So the index $+\infty$ occurs as well, and all six essential
spectra are determined, for example, for the disc of Example~\ref{ex:disc}.

In Section~\ref{s:noPer} we drop (Per). Theorem~\ref{t:A}(2), the
upper semi-Fredholm property off $\sigma(\LL)$ and the equality of the
essential spectral radius of $T$ with $\rho_+$ hold under (a) and (H) alone (Proposition~\ref{p:free}). If the least periods
of the interior points of $\per(\varphi)$ are bounded, Theorem~\ref{t:noPer}
splits $\sigma(\LL)$ into a rotation invariant part coming from the closure of
the non-periodic points and an explicit part coming from the interior of
$\per(\varphi)$, and shows that $\sigma(\LL)\subseteq\sess(T)$ still holds.

In Section~\ref{s:Cm} we show that Theorems~\ref{t:A}(1),(3) and~\ref{t:SF} extend to
$C^{(m)}(\bG)$, with $\LL$ replaced by the induced operator on fields of symmetric
$m$-linear forms (Theorem~\ref{t:Cm}); outside the annulus, the $(m-1)$-jets at
periodic points then contribute further eigenvalues
(Proposition~\ref{p:jets}).

\subsection{Methods and organization of the paper}
The proofs of Theorems~\ref{t:A} and~\ref{t:SF} rest on a localization lemma for $\LL$
(Lemma~\ref{l:loc}). It produces approximate eigenvectors of $\LL$, or of
$\LL^*$, supported near finite pieces of non-periodic orbits. These are then
lifted to $X$ by means of bump functions with a prescribed gradient. The key
point is that the $C^{(1)}$-norm of $T^kh$ is controlled by the vector cocycle
$M_kD\varphi_k^T$ applied to $\nabla h$; a scalar reduction to the sphere bundle does not suffice
(Remark~\ref{r:proj}). The proof of Theorem~\ref{t:A}(2) uses the fact that a
suitable iterate of $\varphi$ is a strict contraction of the set
$\{f\neq0\}$ for the conformal metric $|dx|/|f(x)|$. In the gaps of $\sigma(\LL)$ the index
is computed with functionals that integrate $(\LL-\lambda)^{-1}\nabla f$ over small loops. The
eigenvectors of $T^*$ in Theorem~\ref{t:per} are built from pairs of point masses along
orbits converging to the periodic point.

Section~\ref{s:prelim} collects preliminaries on the space $X$, iterates, test functions and semi-Fredholm operators.
Section~\ref{s:L} relates $T$ to $\LL$ and proves the localization lemma. Section~\ref{s:Fred}
studies $\sigma(\LL)$ and the semi-Fredholm properties of $T-\lambda$, Section~\ref{s:outside} the
spectrum outside the annulus, and Section~\ref{s:gaps} connectedness and gaps; it ends with
the proofs of Theorems~\ref{t:A}, \ref{t:SF} and~\ref{t:rel}. Sections~\ref{s:per}, \ref{s:noPer}
and~\ref{s:Cm} contain the further results described above, and Section~\ref{s:open} lists open
problems.

\section{Preliminaries}\label{s:prelim}

\subsection{The space}\label{ss:space}
By a limiting argument (Arzel\`a--Ascoli applied to paths of bounded length),
condition (a) extends to $\bG$: any two points $x,y\in\bG$ are joined by a
rectifiable path in $\bG$ of length $\le C_G|x-y|$. Throughout, $|\cdot|$ is
the Hermitian norm on $\C^n$ and $\ip{a}{b}=\sum a_ib_i$ is the bilinear
pairing, so that $|\ip ab|\le|a||b|$, with equality for $a=\bar b$.

\begin{lemma}\label{l:taylor}
For $f\in X$ and $x,y\in\bG$ we have $|f(x)-f(y)|\le C_G\|\nabla f\|_\infty|x-y|$
and
\[
f(y)=f(x)+\ip{\nabla f(x)}{y-x}+o(|y-x|)\quad\text{uniformly in }x,y\in\bG .
\]
In particular the closed unit ball of $X$ is relatively compact in $C(\bG)$.
\end{lemma}
\begin{proof}
Integrate $\nabla f$ along a path from $x$ to $y$ of length $\le C_G|x-y|$
(first for $x,y\in G$, then by continuity). The error term is bounded by
$C_G|x-y|\,\varpi(C_G|x-y|)$, where $\varpi$ is the modulus of continuity of
$\nabla f$ on $\bG$. The last claim follows from Arzel\`a--Ascoli.
\end{proof}

A map $\varphi:\bG\to\bG$ is of class $C^{1}$ if its (real) coordinates lie in
$X$. By Lemma~\ref{l:taylor} it is differentiable relative to $\bG$ at every
point, uniformly, and the chain rule holds:
\begin{equation}\label{e:chain}
f\in X\ \Longrightarrow\ f\circ\varphi\in X,\qquad
\nabla(f\circ\varphi)(x)=D\varphi(x)^{T}\nabla f(\varphi(x)).
\end{equation}
A $C^{1}$-diffeomorphism is a bijection $\varphi$ of $\bG$ such that $\varphi$
and $\psi=\varphi^{-1}$ are of class $C^{1}$. Then $D\psi(x)=D\varphi(\psi(x))^{-1}$.

\begin{remark}[no regularity of $\partial G$ is assumed]\label{r:boundary}
All that is needed about $G$ is condition (a).
\begin{enumerate}
\item By Lemma~\ref{l:taylor}, for $f\in X$ the pair $(f,\nabla f)$ satisfies
  Whitney's condition $f(y)-f(x)-\ip{\nabla f(x)}{y-x}=o(|y-x|)$ uniformly on
  $\bG$. By Whitney's extension theorem \cite{Wh}, $X$ is therefore exactly the
  space of restrictions to $\bG$ of functions in $C^1(\R^n)$, and $\nabla f$ on
  $\bG$ is the restriction of the gradient of any such extension. Likewise, a
  map of class $C^1$ in the above sense is the restriction of a $C^1$ map of
  $\R^n$ into $\R^n$. So our definitions agree with the usual ones, and
  derivatives at boundary points are well defined.
\item If $\varphi$ is a $C^{1}$-diffeomorphism of $\bG$, then applying the chain
  rule to $\psi\circ\varphi=\mathrm{id}$ gives $D\psi(\varphi(x))\,D\varphi(x)=I$
  for every $x\in\bG$. Hence $\det D\varphi\ne0$ on all of $\bG$, including
  $\partial G$. In particular, at every $x\in\partial G$ the linear map
  $D\varphi(x)$ carries the tangent cone of $\bG$ at $x$ onto the tangent cone
  at $\varphi(x)$; for example, corners are mapped to corners with linearly
  equivalent tangent cones. This restricts which diffeomorphisms exist on a
  given domain, but it is not an additional hypothesis.
\item Condition (a) holds, for example, for convex domains, bounded Lipschitz domains,
  domains with re-entrant corners or outward-pointing cusps, and the punctured disc. It fails
  for a slit disc and for domains with an inward-pointing cusp.
\end{enumerate}
\end{remark}

\begin{remark}\label{r:inv}
Under (H), $T$ is invertible and $T^{-1}f=\widetilde M\cdot(f\circ\psi)$ with
$\widetilde M=1/(M\circ\psi)$. Conversely, let $\varphi:\bG\to\bG$ be of class $C^1$ and $M\in X$,
and suppose that $T$ is invertible in $X$. Then (H) holds. We use that the maximal ideal space of the
algebra $X$ is $\bG$, so that $X$ is inverse-closed. (For $X=C^n[a,b]$ see \cite[Example~2.2.9]{Kan};
the same argument applies here: if an ideal $I$ is contained in no ideal $\{f:f(x)=0\}$, then by
compactness there are $f_1,\dots,f_m\in I$ without common zeros, and $\sum_if_i\overline{f_i}\in I$ is invertible
in $X$, so $I=X$.) If $M(x_0)=0$, then $(Tf)(x_0)=0$ for all $f$, so $1\notin T(X)$; hence $M$
has no zeros and $1/M\in X$. Then $C_\varphi f=f\circ\varphi$, $C_\varphi=M^{-1}T$, is an invertible unital
endomorphism of $X$, and so is $S=C_\varphi^{-1}$. For $x\in\bG$, $f\mapsto(Sf)(x)$ is a character of $X$, hence
a point evaluation $f\mapsto f(\psi(x))$. With the coordinate functions $x_i$ we get
$\psi=(Sx_1,\dots,Sx_n)$, so $\psi$ is of class $C^1$, and $C_\varphi S=SC_\varphi=I$ applied to the $x_i$
gives $\psi\circ\varphi=\varphi\circ\psi=\mathrm{id}$. So $\varphi$ is a $C^1$-diffeomorphism.
\end{remark}

\subsection{Iterates}
Assume (H). For $k\in\Z$ put $M_k=\prod_{j=0}^{k-1}M\circ\varphi_j$ ($k\ge0$)
and $M_{-m}=1/(M_m\circ\varphi_{-m})$ ($m\ge1$). Then
$M_{k+l}=M_k\cdot(M_l\circ\varphi_k)$, and for all $k\in\Z$
\begin{equation}\label{e:Tk}
T^kf=M_k\cdot(f\circ\varphi_k),\qquad
\nabla(T^kf)=M_k\,D\varphi_k^{T}\,(\nabla f\circ\varphi_k)+(f\circ\varphi_k)\nabla M_k .
\end{equation}

\subsection{Test functions}

\begin{lemma}[bump with prescribed gradient]\label{l:bump}
Let $z_0\in\R^n$, $a\in\C^n$, $0<\eps<1$ and $\delta>0$. There are
$h\in C_c^\infty(\R^n)$ and a function $0\le\chi\le1$ such that
$\supp h$ is contained in the closed ball $\overline B(z_0,\delta/2)$,
$\nabla h(z_0)=a$, $\|h\|_\infty\le\delta|a|/2$, and
\[
|\nabla h(z)-\chi(z)a|\le2\eps|a|\qquad(z\in\R^n).
\]
\end{lemma}
\begin{proof}
Let $\beta\in C^\infty(\R)$ be non-increasing, with $\beta=1$ on $(-\infty,0]$,
$\beta=0$ on $[1,\infty)$ and $|\beta'|\le2$. Let $\delta_1=\tfrac12\delta e^{-1/\eps}$,
and put $\chi_0(t)=\beta(\eps\log(t/\delta_1))$ for $t>\delta_1$ and
$\chi_0(t)=1$ for $0\le t\le\delta_1$. Then $\chi_0$ is smooth, $\chi_0(t)=0$
for $t\ge\delta/2$, and $|t\chi_0'(t)|\le2\eps$. Let
$h(z)=\ip a{z-z_0}\chi_0(|z-z_0|)$ and $\chi(z)=\chi_0(|z-z_0|)$. Then
$\nabla h-\chi a=\ip a{z-z_0}\chi_0'(|z-z_0|)\frac{z-z_0}{|z-z_0|}$, whose norm
is at most $|a|\,|z-z_0|\,|\chi_0'(|z-z_0|)|\le2\eps|a|$.
\end{proof}

\begin{lemma}[atomic gradient functionals]\label{l:realize}
Let $z_1,\dots,z_J\in\bG$ be distinct points, let $a_1,\dots,a_J\in\C^n$, and let
$\ell(f)=\sum_j\ip{\nabla f(z_j)}{a_j}$. Then $\ell\in X^*$ and
$\|\ell\|_{X^*}=\sum_j|a_j|$.
\end{lemma}
\begin{proof}
The bound $\le$ is clear. For $\ge$, let $\eps\in(0,1)$ and choose $\delta>0$ so
small that the balls $B(z_j,\delta)$ are disjoint and $\delta<\eps$. Apply
Lemma~\ref{l:bump} to $z_j$ and the vector $\bar a_j/(|a_j|(1+2\eps))$ (omit
$j$ if $a_j=0$), and let $f$ be the sum of the restrictions to $\bG$. Then
$\|\nabla f\|_\infty\le1$ and $\|f\|_\infty\le\eps$, so $\|f\|\le1$, while
$\ell(f)=\sum|a_j|/(1+2\eps)$.
\end{proof}

\subsection{Semi-Fredholm operators}\label{ss:semiF}
With the notation of \S\ref{ss:ess}, we use the following standard facts (see
\cite[Ch.~IV, \S5]{Kato} and \cite{GGK}; precise references to \cite{Kato} are
given after each item).
\begin{itemize}
\item[(F1)] If $\|x\|\le C\|Sx\|+\|Jx\|$ for all $x$, with $J$ compact, then
  $S\in\Phi_+$. (If $\|x_k\|=1$ and $Sx_k\to0$, then a subsequence of $(Jx_k)$
  converges, and the inequality applied to $x_k-x_l$ shows that this
  subsequence of $(x_k)$ is Cauchy; now use \cite[Ch.~IV, Theorems~5.10
  and~5.11]{Kato}.)
\item[(F2)] If $S\in\Phi_+$ and $(x_k)$ is bounded with $(Sx_k)$ convergent,
  then $(x_k)$ has a convergent subsequence. (The operator induced by $S$ on
  $X/\ker S$ is bounded below \cite[Ch.~IV, Theorem~5.2]{Kato}, so the cosets $[x_k]$ have
  a convergent subsequence, and we can choose representatives $z_k$ of these cosets that
  converge. Then $x_k-z_k$ is a bounded sequence in the finite-dimensional space $\ker S$.)
\item[(F3)] If $S\in\Phi_-$, then $S^*\in\Phi_+$. (\cite[Ch.~IV, Theorem~5.13]{Kato}.)
\item[(F4)] The index is constant on each component of the semi-Fredholm
  domain $\{\lambda:T-\lambda\in\Phi_+\cup\Phi_-\}$. (\cite[Ch.~IV, Theorem~5.17
  and \S5.6]{Kato}.)
\item[(F5)] If $T-\lambda$ is Fredholm of index $0$ on a connected open set
  $\Omega$ that contains a point of the resolvent set, then
  $\sigma(T)\cap\Omega$ is a discrete subset of $\Omega$ consisting of
  eigenvalues with finite-rank Riesz projections. (\cite[Ch.~IV, \S5.6 and
  Theorems~5.28 and~5.31]{Kato}.)
\end{itemize}

\section{The operator \texorpdfstring{$\LL$}{L}}\label{s:L}

By \eqref{e:Tk},
\begin{equation}\label{e:Lk}
(\LL^k\omega)(x)=M_k(x)D\varphi_k(x)^T\omega(\varphi_k(x)),\qquad k\in\Z ,
\end{equation}
and $\|\LL^k\|=\max_x|M_k(x)|\,\|D\varphi_k(x)\|$ (constant fields give the
lower bound). By \eqref{e:chain}, for $f\in X$
\begin{equation}\label{e:intertwine}
\nabla(Tf)=\LL(\nabla f)+Kf,\qquad Kf:=(f\circ\varphi)\nabla M .
\end{equation}
The operator $K:X\to E$ is compact by Lemma~\ref{l:taylor}.

\begin{remark}\label{r:proj}
Let $S_1=\bG\times S^{n-1}$, $\hat\varphi(x,l)=(\varphi(x),D\varphi(x)l/|D\varphi(x)l|)$ and $L_{\mathrm{sc}}g=w\cdot(g\circ\hat\varphi)$
on $C(S_1)$, with $w(x,l)=M(x)|D\varphi(x)l|$. Then $\iota\omega(x,l)=\ip{\omega(x)}{l}$ embeds $E$ into $C(S_1)$ with
$L_{\mathrm{sc}}\iota=\iota\LL$, and $\|L_{\mathrm{sc}}^k\|=\|\LL^k\|$ for all $k\in\Z$, so the two operators have the same
spectral radii. But $\sigma(L_{\mathrm{sc}})$ can be strictly larger. In Example~\ref{ex:torus}, $\sigma(\LL)$ is three
circles, while $\sigma(L_{\mathrm{sc}})\supseteq\{\Lambda_s\le|z|\le\Lambda_u\}$. We only sketch the argument: for a direction $l$ with non-zero components along both
eigenvectors of $A_0$, $|D\varphi_{-k}(x)l|^{-1}$ is of order $\Lambda_s^k$ as $k\to+\infty$ and $\Lambda_u^{-|k|}$ as $k\to-\infty$, so for
$\Lambda_s<|\lambda|<\Lambda_u$ the construction of
Proposition~\ref{p:rot}, case (P), applies. (The computation is done in the flat coordinates of
Example~\ref{ex:torus}; the scalar operators for $\bG$ and for these coordinates are similar,
since their weights differ by a continuous coboundary.) The approximate eigenvectors that produce
this extra spectrum are functions on $S_1$ that, at each point $x$, are concentrated near one
direction $l$. A function of the form $\iota\omega$ is linear in $l$ and cannot be concentrated in this way.
So these approximate eigenvectors do not come from vector fields, let alone from gradients of
functions in $X$, and the extra part of $\sigma(L_{\mathrm{sc}})$ carries no information about $T$. This is why we
work with $\LL$ rather than with $L_{\mathrm{sc}}$.
\end{remark}

\subsection{Localization}
For $N\in\N$ put $c^{(N)}_k=(1-N^{-1/2})^{|k|}$ for $|k|\le N$ and
$c^{(N)}_k=0$ otherwise. Then $c^{(N)}_0=1$ and
\begin{equation}\label{e:c}
\sum_{k}|c^{(N)}_{k-1}-c^{(N)}_k|=2,\qquad
\tau_N:=\max_k|c^{(N)}_{k-1}-c^{(N)}_k|\le N^{-1/2},\qquad
\Sigma_N:=\sum_kc^{(N)}_k\ge\tfrac12\sqrt N\ \ (N\ge4).
\end{equation}
For $y\in\bG$ and $k\in\Z$ let
$A_k(y)=M_k(\varphi_{-k}y)D\varphi_k(\varphi_{-k}y)^T$, so that
$(\LL^k\omega)(\varphi_{-k}y)=A_k(y)\omega(y)$. For $x\in\bG$ let
$B_k(x)=M_k(x)D\varphi_k(x)$. We identify $E^*$ with the space of
$\C^n$-valued regular Borel measures $\nu$, acting by the bilinear pairing
$\nu(\omega)=\int\ip{\omega}{d\nu}$, with the total variation norm taken with
respect to $|\cdot|$. Since
$\ip{M_kD\varphi_k^T\omega(\varphi_k x)}{v}=\ip{\omega(\varphi_kx)}{M_kD\varphi_kv}$,
the adjoint acts on point masses by
$\LL^{*k}(v\delta_x)=B_k(x)v\,\delta_{\varphi_k(x)}$ for $k\in\Z$.

\begin{lemma}[localization]\label{l:loc}
Assume (H) and that the non-periodic points are dense in $\bG$ (this follows
from (Per) by Baire's theorem). Let $\lambda\in\sigma(\LL)$, let $F\subset\bG$ be
finite and let $N\ge4$.
\begin{itemize}
\item[(P)] If $\lambda\in\sap(\LL)$, there are a non-periodic
  $y\notin\bigcup_{|k|\le N+1}\varphi_k(F)$ and a unit vector $\xi\in\C^n$ with
  $|\lambda|^{-k}|A_k(y)\xi|\le2$ for $|k|\le N+1$.
\item[(Q)] If $\lambda\notin\sap(\LL)$, there are a non-periodic
  $x\notin\bigcup_{|k|\le N+1}\varphi_k(F)$ and a unit $v\in\C^n$ such that,
  with $b_k=|\lambda|^{-k}|B_k(x)v|$,
  \[
  \sum_{k=-N}^{N+1}|c^{(N)}_{k-1}-c^{(N)}_k|\,b_k\ \le\ \frac{6}{\Sigma_N}\sum_{|k|\le N}c^{(N)}_kb_k .
  \]
\end{itemize}
\end{lemma}

\begin{proof}
(P) For $|k|\le N+1$ write $\lambda^{-k}\LL^k-I$ as a sum of at most $N+1$ terms
of the form $(\lambda^{\mp1}\LL^{\pm1})^j(\lambda^{-1}\LL-I)$ (for negative $k$
use $\lambda\LL^{-1}-I=-\lambda\LL^{-1}(\lambda^{-1}\LL-I)$). This gives a
constant $C_N$ with $\|\lambda^{-k}\LL^k\omega-\omega\|\le C_N\|(\LL-\lambda)\omega\|$
for $|k|\le N+1$. Take a unit $\omega$ with
$\|(\LL-\lambda)\omega\|\le(2C_N)^{-1}$ and a point $y_0$ with
$|\omega(y_0)|=1$, and put $\xi=\omega(y_0)$. Then
\[
|\lambda^{-k}A_k(y_0)\xi|=|(\lambda^{-k}\LL^k\omega)(\varphi_{-k}y_0)|\le|\omega(\varphi_{-k}y_0)|+\tfrac12\le\tfrac32 .
\]
The finitely many functions $y\mapsto|\lambda^{-k}A_k(y)\xi|$ are continuous,
so the inequality $\le2$ persists on a neighbourhood of $y_0$. This
neighbourhood contains a non-periodic point outside the finite set
$\bigcup_{|k|\le N+1}\varphi_k(F)$.

(Q) Here $\LL-\lambda$ is bounded below and not surjective, so its range is
closed and proper. Hence there is $\nu\in E^*$ with $\|\nu\|=1$ and
$\LL^*\nu=\lambda\nu$. Write $d\nu=u\,d|\nu|$ with $|u|=1$. Then
$\LL^{*k}\nu=(\varphi_k)_\#(B_ku\,|\nu|)$, and since $\varphi_k$ is injective,
$\|\LL^{*k}\nu\|=\int|B_k(x)u(x)|\,d|\nu|(x)$. As $\LL^{*k}\nu=\lambda^k\nu$, we
get $\int b_k(x)\,d|\nu|(x)=1$ for all $k\in\Z$, where
$b_k(x)=|\lambda|^{-k}|B_k(x)u(x)|$. Let $D(x)$ be the left-hand sum in (Q) and
$S(x)=\sum_{|k|\le N}c_kb_k(x)$. By \eqref{e:c},
$\int D\,d|\nu|=2$ and $\int S\,d|\nu|=\Sigma_N$, so the set
$\{x:D(x)\le(4/\Sigma_N)S(x)\}$ has positive $|\nu|$-measure. Choose $x_0$ in it
and put $v=u(x_0)$. With $v$ fixed, $D(x,v)$ and $S(x,v)$ are continuous in
$x$, and $S(x_0,v)\ge b_0=1$. Hence $D(x,v)\le(6/\Sigma_N)S(x,v)$ near $x_0$, and
we can choose a non-periodic $x$ there that avoids the finite set.
\end{proof}

\begin{proposition}\label{p:rot}
Under the assumptions of Lemma~\ref{l:loc}, $\sigma(\LL)$ is rotation
invariant. Hence it contains the circles $|z|=\rho_+$ and $|z|=\rho_-$.
\end{proposition}
\noindent For the operator induced by a diffeomorphism on vector fields this is
the Lemma on p.~481 of \cite{Ma}; Mather's proof also uses approximate
eigenvectors supported along a finite orbit segment, with weights decaying
linearly (ours decay geometrically). We
give the short argument based on Lemma~\ref{l:loc}, since we need the
localized approximate eigenvectors anyway.
\begin{proof}
Let $|\alpha|=1$. In case (P), let $y,\xi$ be as in Lemma~\ref{l:loc}. Choose a
neighbourhood $V$ of $y$ such that $|\lambda|^{-k}|A_k(z)\xi|\le3$ for
$z\in V$, $|k|\le N+1$, and such that the sets $\varphi_{-k}(V)$, $|k|\le N+1$,
are disjoint. Let $g\in C(\bG)$ with $0\le g\le1$, $g(y)=1$, $\supp g\subset V$,
and put $\omega_N=\sum_kc_k(\alpha\lambda)^{-k}\LL^k(g\xi)$. Its summands have
disjoint supports. Hence $\|\omega_N\|\ge|\omega_N(y)|=1$ and
$\|(\LL-\alpha\lambda)\omega_N\|\le3|\lambda|\tau_N\to0$.

In case (Q), put $\nu_N=\sum_kc_k(\alpha\lambda)^{-k}\LL^{*k}(v\delta_x)$.
This is a sum of atoms at the distinct points $\varphi_k(x)$, so
$\|\nu_N\|=\sum c_kb_k$, while
$\|(\LL^*-\alpha\lambda)\nu_N\|\le|\lambda|\sum|c_{k-1}-c_k|b_k\le(6|\lambda|/\Sigma_N)\|\nu_N\|$.

In both cases $\alpha\lambda\in\sigma(\LL)$. The circles follow because
$\sigma(\LL)$ meets $|z|=\rho_+$ and $|z|=\rho_-$.
\end{proof}

\section{The spectrum of \texorpdfstring{$\LL$}{L} and semi-Fredholm properties of \texorpdfstring{$T-\lambda$}{T-lambda}}\label{s:Fred}

\begin{proposition}\label{p:P}
Assume (a), (H), (Per). If $\lambda\in\sap(\LL)$, then $T-\lambda\notin\Phi_+$.
\end{proposition}
\begin{proof}
Fix $N\ge4$ and take $y,\xi$ from Lemma~\ref{l:loc}(P) (with $F=\emptyset$).
Let
\[
R=\max(\|\lambda^{-1}\LL\|,\|\lambda\LL^{-1}\|)\ge1 ,
\]
since $\|\lambda^{-1}\LL\|\,\|\lambda\LL^{-1}\|\ge1$.
Choose $\delta_0>0$
such that $|\lambda|^{-k}|A_k(z)\xi|\le3$ for $z\in\bG\cap B(y,\delta_0)$ and
$|k|\le N+1$, and such that the sets $\varphi_{-k}(\bG\cap B(y,\delta_0))$,
$|k|\le N+1$, are pairwise disjoint. Let $h$ be the restriction to $\bG$ of
the function in Lemma~\ref{l:bump}, with $z_0=y$, $a=\xi$,
$\eps=\eps_N=R^{-N-1}/(2N)$, and $\delta\le\delta_0$ to be fixed. For
$z\in\supp h$,
\[
|\lambda^{-k}A_k(z)\nabla h(z)|\le\chi(z)|\lambda^{-k}A_k(z)\xi|+R^{|k|}\cdot2\eps_N\le3+\tfrac1N .
\]
Put
\[
f_N=\sum_{|k|\le N}c_k\lambda^{-k}T^kh,\qquad
\omega_N=\sum_{|k|\le N}c_k\lambda^{-k}\LL^k\nabla h .
\]
By \eqref{e:Tk}, $\nabla f_N=\omega_N+e_N$ with
$e_N=\sum c_k\lambda^{-k}(h\circ\varphi_k)\nabla M_k$. Both $\|e_N\|$ and
$\|f_N\|_\infty$ are at most $C'_N\|h\|_\infty\le C'_N\delta$, where $C'_N$ does
not depend on $\delta$. Choose $\delta$ so small that $C'_N\delta\le1/N$ and
$C'_N\delta\,(\|\LL\|+|\lambda|+\|\nabla M\|_\infty)\le1/N$.

The field $\LL^k\nabla h$ is supported in $\varphi_{-k}(\supp h)$, and
$(\LL^k\nabla h)(\varphi_{-k}z)=A_k(z)\nabla h(z)$. Since these supports are
disjoint, $\|\omega_N\|\ge|\omega_N(y)|=|\xi|=1$ and $\|\omega_N\|\le4$.
Moreover
\[
(\LL-\lambda)\omega_N=\lambda\sum_{k=-N}^{N+1}(c_{k-1}-c_k)\lambda^{-k}\LL^k\nabla h,
\]
so $\|(\LL-\lambda)\omega_N\|\le4|\lambda|\tau_N$. By \eqref{e:intertwine},
\[
\nabla\bigl((T-\lambda)f_N\bigr)=(\LL-\lambda)\omega_N+(\LL-\lambda)e_N+Kf_N ,
\]
and $\|(T-\lambda)f_N\|_\infty\le(\|M\|_\infty+|\lambda|)\|f_N\|_\infty$. Hence
$\|(T-\lambda)f_N\|\to0$, $1-1/N\le\|f_N\|\le5$ and $\|f_N\|_\infty\to0$. A
convergent subsequence of $(f_N)$ would have a limit $g$ with
$\|g\|_\infty=0$ and $\|g\|\ge1/2$, which is impossible. By (F2) (see \S\ref{ss:semiF}),
$T-\lambda\notin\Phi_+$.
\end{proof}

\begin{proposition}\label{p:Q}
Assume (a), (H), (Per). If $\lambda\in\sigma(\LL)\setminus\sap(\LL)$, then $T-\lambda\notin\Phi_-$.
\end{proposition}
\begin{proof}
Using Lemma~\ref{l:loc}(Q), construct inductively points $x_N$ and vectors
$v_N$ ($N\ge4$), choosing $F$ at step $N$ to be the union of the supports
already used. Put
\[
\nu_N=\frac{1}{s_N}\sum_{|k|\le N}c_k\lambda^{-k}\LL^{*k}(v_N\delta_{x_N}),\qquad s_N=\sum c_kb_k .
\]
Then $\|\nu_N\|=1$, $\|(\LL^*-\lambda)\nu_N\|\le6|\lambda|/\Sigma_N\to0$, and the
finite supports of the $\nu_N$ are pairwise disjoint. Define
$\ell_N(f)=\nu_N(\nabla f)$. By Lemma~\ref{l:realize}, $\|\ell_N\|=1$ and
$\|\ell_N-\ell_{N'}\|=2$ for $N\ne N'$. By \eqref{e:intertwine},
\[
(T-\lambda)^*\ell_N=\nabla^*(\LL^*-\lambda)\nu_N+K^*\nu_N .
\]
The first term tends to $0$. Since $K^*$ is compact, a subsequence of
$(K^*\nu_N)$ converges. If $T-\lambda\in\Phi_-$, then $(T-\lambda)^*\in\Phi_+$
by (F3), and (F2) gives a convergent subsequence of $(\ell_N)$. This
contradicts $\|\ell_N-\ell_{N'}\|=2$.
\end{proof}

When the non-periodic points are dense, $\log|\sigma(\LL)|$ is the Sacker--Sell spectrum of the
cocycle $M_kD\varphi_k$ over $\varphi$, that is, the set of $t\in\R$ for which the linear
extension
\[
(x,v)\mapsto\bigl(\varphi(x),\,e^{-t}M(x)D\varphi(x)v\bigr)
\]
of $\varphi$ on $\bG\times\C^n$ admits no exponential dichotomy \cite{LS91} (see also \cite{JPS}). So the
facts about $\sigma(\LL)$ alone in Proposition~\ref{p:specL}(1), Lemma~\ref{l:prelim} and
Proposition~\ref{p:ncomp} are known in that setting (see also \cite{An,CL}); we give
proofs adapted to our situation.

\begin{proposition}\label{p:specL}
Assume the hypotheses of Theorem~\ref{t:A}.
\begin{enumerate}
\item $\sigma(\LL)$ and $\sap(\LL)$ are rotation invariant,
  $\partial\sigma(\LL)\subseteq\sap(\LL)\subseteq\sigma(\LL)\subseteq\{\rho_-\le|z|\le\rho_+\}$, and $\sigma(\LL)$ contains the
  circles $|z|=\rho_\pm$, which lie in $\partial\sigma(\LL)$.
\item If $\lambda\in\sap(\LL)$, then $T-\lambda\notin\Phi_+$; if $\lambda\in\sigma(\LL)\setminus\sap(\LL)$, then
  $T-\lambda\notin\Phi_-$. In particular $\sigma(\LL)\subseteq\sess(T)$.
\item If $\lambda\notin\sap(\LL)$, then $T-\lambda\in\Phi_+$; thus $\sigma_{uF}(T)=\sap(\LL)$. On
  $\Omega_+=\{|z|>\rho_+\}$ and $\Omega_-=\{|z|<\rho_-\}$ the operator $T-\lambda$ is Fredholm of
  index $0$, and $\sigma(T)\cap(\Omega_+\cup\Omega_-)$ consists of isolated eigenvalues of finite
  algebraic multiplicity.
\item If $\lambda\in\partial\sigma(\LL)$, then $T-\lambda$ is not semi-Fredholm.
\end{enumerate}
\end{proposition}
\begin{proof}
(1) By Proposition~\ref{p:rot}, $\sigma(\LL)$ is rotation invariant and contains the
circles $|z|=\rho_\pm$; the proof of Proposition~\ref{p:rot} in case (P) shows that
$\alpha\lambda\in\sap(\LL)$ whenever $\lambda\in\sap(\LL)$ and $|\alpha|=1$. The boundary of the spectrum of
any operator consists of approximate eigenvalues, so $\partial\sigma(\LL)\subseteq\sap(\LL)$, and
$\sigma(\LL)$ lies in the annulus by the definition of $\rho_\pm$. Since $\sigma(\LL)$ lies in the
closed annulus, the circles $|z|=\rho_\pm$, which are contained in $\sigma(\LL)$, lie in
$\partial\sigma(\LL)$.

(2) This is Propositions~\ref{p:P} and~\ref{p:Q}.

(3) Let $\lambda\notin\sap(\LL)$, so that $\|\omega\|\le C\|(\LL-\lambda)\omega\|$ for $\omega\in E$. By
\eqref{e:intertwine},
\[
\|\nabla f\|\le C\|(\LL-\lambda)\nabla f\|\le C\|\nabla((T-\lambda)f)\|+C\|Kf\|,
\]
so $\|f\|\le C\|(T-\lambda)f\|+\|Jf\|$, where $Jf=(f,C\,Kf)\in C(\bG)\oplus E$ is compact. By
(F1), $T-\lambda\in\Phi_+$. Together with (2), $\sigma_{uF}(T)=\sap(\LL)$. For uniform algebras
the analogous equality $\sigma_{usf}=\sigma_{a.p.}$ is \cite[Theorem~2.1]{KO9}. By (1),
$\Omega_+$ and $\Omega_-$ are components of $\C\setminus\sigma(\LL)$. $\Omega_+$ contains points
$|z|>\|T\|$, and $\Omega_-$ contains $0$, where $T$ is invertible. By (F4) the index
vanishes on both, so $T-\lambda$ is Fredholm there, and (F5) gives the rest.

(4) Let $\lambda\in\partial\sigma(\LL)$ and suppose that $T-\lambda$ is semi-Fredholm. By (2) it is
not in $\Phi_+$, so $\ind(T-\lambda)=+\infty$. The semi-Fredholm domain is open, so by
(F4) $\ind(T-\mu)=+\infty$ for all $\mu$ in a disc around $\lambda$. This disc contains
points $\mu\notin\sigma(\LL)$, for which $T-\mu\in\Phi_+$ by (3), and hence $\ind(T-\mu)<+\infty$,
a contradiction.
\end{proof}

\begin{lemma}\label{l:prelim}
Assume the hypotheses of Theorem~\ref{t:A}, and let $\Omega'$ be a gap of $\sigma(\LL)$.
Then $\Omega'$ is an open annulus $\{r_1<|z|<r_2\}$, $T-\lambda$ is upper semi-Fredholm
on $\Omega'$ with constant index, and $\Omega'\subseteq\sess(T)$ if this index is $-\infty$,
while $\Omega'\cap\sess(T)=\emptyset$ otherwise. In particular
$\sigma(\LL)\subseteq\sess(T)\subseteq\{\rho_-\le|z|\le\rho_+\}$, and $\sess(T)\setminus\sigma(\LL)$ is the union
of the gaps on which the index is $-\infty$.
\end{lemma}
\begin{proof}
The inclusions follow from Proposition~\ref{p:specL}. On a bounded component
$\Omega'\neq\Omega_-$ of $\C\setminus\sigma(\LL)$ the operator $T-\lambda$ is
upper semi-Fredholm by Proposition~\ref{p:specL}(3), and its index is constant by (F4). If the index
is finite, then $T-\lambda$ is Fredholm, so $\Omega'\cap\sess(T)=\emptyset$. If
it is $-\infty$, then $T-\lambda$ is not Fredholm, so $\Omega'\subseteq\sess(T)$.
Since $\sigma(\LL)$ is rotation invariant, for $\lambda\in\Omega'$ the whole
circle $\{|z|=|\lambda|\}$ is a connected subset of $\C\setminus\sigma(\LL)$
containing $\lambda$, hence lies in $\Omega'$. So $\Omega'$ is a union of
circles centred at $0$; being open, connected and bounded, and not containing
$0$ (which lies in $\Omega_-$), it is an open annulus $\{r_1<|z|<r_2\}$ (the
set of radii of these circles is an open interval, being the image of the
connected open set $\Omega'$ under $|\cdot|$). 
\end{proof}

\begin{remark}[(Per) cannot be dropped]\label{r:noPer}
The rotation invariance of $\sess(T)$ in
Theorem~\ref{t:A}(1),(3) depends on (Per). Let $G$ be the unit disc in $\R^2$,
$\varphi$ the identity map and $M(x)=2+x_1$, so that (a) and (H) hold but every
point is fixed. Then $T$ is multiplication by $M$ and, since $X$ is
inverse-closed (Remark~\ref{r:inv}), $\sigma(T)=M(\bG)=[1,3]$. On the
unbounded component of $\C\setminus\sess(T)$ the operator $T-\lambda$ is
Fredholm of index $0$, so by (F5) this component meets $\sigma(T)$ only in
isolated points. The interval $[1,3]$ has no isolated points, hence
$\sess(T)=[1,3]$, which is not rotation invariant. Similarly, for
$\varphi(x)=-x$ on the same disc, $T^2$ is multiplication by $M(x)M(-x)$ and
$\sess(T)$ lies on the real axis. Both examples are covered by
Theorem~\ref{t:noPer} below; see Example~\ref{ex:rot}.
\end{remark}

\section{The spectrum outside the annulus}\label{s:outside}

\subsection{Periodic points give eigenvalues}\label{ss:pereig}
Let $x$ be periodic of least period $p$ with $M_p(x)=\lambda^p$. Since
$T^*\delta_y=M(y)\delta_{\varphi(y)}$, the functional
$\ell=\sum_{j=0}^{p-1}\lambda^{-j}T^{*j}\delta_x
=\sum_{j<p}\lambda^{-j}M_j(x)\delta_{\varphi_j(x)}$ satisfies
$T^*\ell=\lambda\ell$ (use $T^{*p}\delta_x=M_p(x)\delta_x=\lambda^p\delta_x$).
Point evaluations at the distinct points $\varphi_j(x)$ are linearly
independent, so $\ell\ne0$ and $\lambda\in\sigma(T)$.

If $|\lambda|>\rho_+$, then $x$ is attracting. Indeed,
$\|\LL^{pk}\|\ge|M_{pk}(x)|\,\|D\varphi_{pk}(x)\|=|\lambda|^{pk}\|D\varphi_p(x)^k\|$,
so $r(D\varphi_p(x))\le(\rho_+/|\lambda|)^p<1$. Applying this to $T^{-1}$
(see Step~5 below), a periodic point with $M_p(x)=\lambda^p$ and
$|\lambda|<\rho_-$ is repelling.

\subsection{Eigenvalues come from periodic points}\label{ss:eigper}
Let $|\lambda|>\rho_+$ and $\lambda\in\sigma(T)$. By Proposition~\ref{p:specL}(3) (or
Proposition~\ref{p:free}(1) without (Per)), $\lambda$ is an eigenvalue. Let
$Tf=\lambda f$, $f\ne0$. Put $Z=\{f=0\}$ and $U=\bG\setminus Z$.

\smallskip\noindent\emph{Step 1: invariance, and $\nabla f=0$ on $Z$.} From
$M(x)f(\varphi x)=\lambda f(x)$ and $M\ne0$ we get $\varphi(Z)=Z$ and
$\varphi(U)=U$. By \eqref{e:intertwine}, $(\LL-\lambda)\nabla f=-Kf$. Since
$|\lambda|>r(\LL)$, we have $(\LL-\lambda)^{-1}=-\sum_{j\ge0}\lambda^{-j-1}\LL^j$,
hence
\[
\nabla f(x)=\sum_{j\ge0}\lambda^{-j-1}M_j(x)D\varphi_j(x)^Tf(\varphi_{j+1}x)\nabla M(\varphi_jx),
\]
and for $x\in Z$ every term vanishes. So $\nabla f=0$ on $Z$.

\smallskip\noindent\emph{Step 2: a contracting metric.} Fix $N$ with
$\|\LL^N\|\le q|\lambda|^N$, $q<1$. For $z\in U$ we have
$|M_N(z)|=|\lambda|^N|f(z)|/|f(\varphi_Nz)|$, hence
\begin{equation}\label{e:contr}
\|D\varphi_N(z)\|\le\frac{\|\LL^N\|}{|M_N(z)|}\le q\,\frac{|f(\varphi_Nz)|}{|f(z)|}\qquad(z\in U).
\end{equation}
Let $W$ be a component of $U$. By the extension of (a) to $\bG$
(\S\ref{ss:space}), two points of $\bG\cap B(x,r)$ are joined by a rectifiable path
in $\bG\cap B(x,(2C_G+1)r)$; so every relatively open subset of $\bG$ is locally
connected by rectifiable paths. Hence $W$ is relatively open in $\bG$ and any two
of its points are joined by a rectifiable path in $W$. Define
\[
\tilde d(x,y)=\inf_\gamma\int_\gamma\frac{|dz|}{|f(z)|},
\]
the infimum over rectifiable paths $\gamma$ in $W$. By \eqref{e:contr},
$\int_{\varphi_N\circ\gamma}|dw|/|f(w)|\le q\int_\gamma|dz|/|f(z)|$.

The space $(W,\tilde d)$ is complete. If $Z=\emptyset$, then $W=\bG$ and $\tilde d$
is comparable to the path distance $d_G$ in $\bG$. Otherwise,
$\tilde d\ge d_G/\|f\|_\infty$, so a $\tilde d$-Cauchy sequence $(z_k)$ converges in
$\bG$ to some point $z_*$. By Lemma~\ref{l:taylor}, $|f(z)|\le C_f\dist(z,Z)$
with $C_f=C_G\|\nabla f\|_\infty$, and $t\mapsto\dist(\gamma(t),Z)$ is
$1$-Lipschitz in arclength. Hence
$\tilde d(z_1,z_k)\ge C_f^{-1}\log\bigl(\dist(z_1,Z)/\dist(z_k,Z)\bigr)$ whenever
$\dist(z_k,Z)\le\dist(z_1,Z)$, which forces $z_*\notin Z$. Near $z_*$ the
metric $\tilde d$ is comparable to the Euclidean one (by the same local
property, since $|f|$ is bounded away from $0$ near $z_*$), so $z_*\in W$ and
$z_k\to z_*$ in $\tilde d$.

\smallskip\noindent\emph{Step 3: periodic components.} $\varphi$ permutes the
components of $U$. If $\varphi_k(W)=W$ for some $k\ge1$, replace $N$ by $Nk$.
Then $\varphi_N$ is a $q$-contraction of $(W,\tilde d)$ into itself. Let $x$
be its fixed point and $p$ the least period of $x$. Then $f(x)\ne0$, and
$(T^pf)(x)=M_p(x)f(x)=\lambda^pf(x)$ gives $M_p(x)=\lambda^p$.

\smallskip\noindent\emph{Step 4: wandering components are impossible.} Suppose
the components $W_j=\varphi_j(W)$, $j\in\Z$, are pairwise distinct. Put
$f_j=f\cdot\mathbf 1_{W_j}$. A boundary point $b$ of $W_j$ lies in $Z$, where
$f(b)=0$ and $\nabla f(b)=0$, so $|f_j(z)|\le|f(z)|=o(|z-b|)$. Hence
$f_j\in X$ and $\nabla f_j=\nabla f\cdot\mathbf 1_{W_j}$. Next, $\|f_j\|\to0$ as
$|j|\to\infty$. Otherwise there are $\eps>0$ and points $y_j\in W_j$ with
$|f(y_j)|+|\nabla f(y_j)|\ge\eps$ for infinitely many $j$. A limit point $y_*$ of
these satisfies $|f(y_*)|+|\nabla f(y_*)|\ge\eps$, so $y_*\in U$ by Step~1. A small
path-connected neighbourhood of $y_*$ in $U$ then meets infinitely many distinct
$W_j$, a contradiction. Since $\mathbf 1_{W_j}\circ\varphi=\mathbf 1_{W_{j-1}}$, we have
$Tf_j=\lambda f_{j-1}$. The functions $f_j$ have pairwise disjoint supports, and
$\nabla f_j=\nabla f\cdot\mathbf 1_{W_j}$, so at each point at most one of the $f_j$ and at most
one of the $\nabla f_j$ is non-zero. Hence, for $|\mu|=|\lambda|$, the norm in $X$ of any finite
block $\sum_{j\in J}(\mu/\lambda)^jf_j$ equals $\max_{j\in J}\|f_j\|$, and since $\|f_j\|\to0$ the
partial sums of the series
$g_\mu=\sum_{j\in\Z}(\mu/\lambda)^jf_j$ form a Cauchy net in $X$. So the series converges in $X$, $g_\mu\ne0$, and
$Tg_\mu=\mu g_\mu$. This contradicts Proposition~\ref{p:specL}(3). So some component
is periodic, and Step~3 applies.

\smallskip\noindent\emph{Step 5: the case $|\lambda|<\rho_-$.} The operator
$T^{-1}=\widetilde M\cdot(f\circ\psi)$ is of the same type, with the same
periodic points. Its vector operator is $\LL^{-1}$, because
$\widetilde M(x)D\psi(x)^T=\bigl(M(\psi x)D\varphi(\psi x)^T\bigr)^{-1}$. So
$r(\LL^{-1})=\rho_-^{-1}<|\lambda|^{-1}$, and Steps~1--4 give a periodic $x$
with $f(x)\ne0$ and $\widetilde M_p(x)=\lambda^{-p}$, that is,
$M_p(x)=\lambda^p$.

Together with \S\ref{ss:pereig} and Proposition~\ref{p:specL}(3), this proves Theorem~\ref{t:A}(2); Theorem~\ref{t:A}(4) then follows from Theorem~\ref{t:A}(1), proved in \S\ref{ss:gaps}, and~(2). \qed

\section{Connectedness, gaps and examples}\label{s:gaps}

\begin{proposition}\label{p:conn}
Assume (H) and (Per), and suppose that $\varphi$ is conformal, i.e.\
$D\varphi(x)=s(x)O(x)$ with $s(x)>0$ and $O(x)$ orthogonal for every
$x\in\bG$. Then $\sigma(\LL)=\{\rho_-\le|z|\le\rho_+\}$. This includes every
$\varphi$ when $n=1$ (take $s=|\varphi'|$, $O=\pm1$), and every holomorphic or
antiholomorphic $\varphi$ when $n=2$.
\end{proposition}
\begin{proof}
Suppose $\rho_-<r<\rho_+$ and the circle $|z|=r$ does not meet $\sigma(\LL)$.
We use Mather's argument \cite[proof of c$\Rightarrow$d, pp.~482--483]{Ma},
which applies verbatim to $\LL$. Let $E=E_0\oplus E_\infty$ be the Riesz
decomposition of $E=C(\bG,\C^n)$ corresponding to the parts of $\sigma(\LL)$ in
$\{|z|<r\}$ and in $\{|z|>r\}$, and put $r_0=r(\LL|_{E_0})$ and
$r_\infty=r\bigl((\LL|_{E_\infty})^{-1}\bigr)$, so that $r_0<r<r_\infty^{-1}$.
By the spectral radius formula,
\[
E_0=\{\omega\in E:\ \limsup_k\|\LL^k\omega\|^{1/k}\le r_0\},\qquad
E_\infty=\{\omega\in E:\ \limsup_k\|\LL^{-k}\omega\|^{1/k}\le r_\infty\}.
\]
Since $\LL^k(g\omega)=(g\circ\varphi_k)\LL^k\omega$ for $g\in C(\bG)$ and $k\in\Z$,
both $E_0$ and $E_\infty$ are $C(\bG)$-submodules of $E$. Hence the Riesz
projection $\mathbf P$ onto $E_\infty$ along $E_0$ commutes with multiplication by
functions in $C(\bG)$. Writing $\omega=\sum_j\omega_je_j$ with $\omega_j\in C(\bG)$ and the
standard basis vectors $e_j$, we get $(\mathbf P\omega)(x)=P(x)\omega(x)$, where $P(x)$ is the
matrix with columns $(\mathbf Pe_j)(x)$. So $P$ is a continuous projection-valued
function, and $E_\infty$ and $E_0$ are the spaces of continuous sections of the
complementary subbundles $E^+(x)=P(x)\C^n$ and $E^-(x)=\ker P(x)$ of $\bG\times\C^n$
(the rank of $P(x)$ is locally constant). These subbundles are invariant:
$M(x)D\varphi(x)^T$ maps $E^\pm(\varphi x)$ onto $E^\pm(x)$. Applying the estimates
$\|\LL^k|_{E_0}\|\le Cq_0^k$ and $\|\LL^{-k}|_{E_\infty}\|\le Cq_\infty^k$
(with $r_0<q_0<r$, $r_\infty<q_\infty<r^{-1}$) to the sections
$(I-P)\xi$ and $P\xi$ of constant vectors $\xi$, we obtain an exponential
dichotomy: for some $C'$ and all $k\ge0$, $x\in\bG$,
\begin{align*}
|M_k(x)D\varphi_k(x)^T\xi|&\le C'q_0^k|\xi|&&(\xi\in E^-(\varphi_kx)),\\
|M_k(x)D\varphi_k(x)^T\xi|&\ge C'^{-1}q_\infty^{-k}|\xi|&&(\xi\in E^+(\varphi_kx)).
\end{align*}
Since $\bG$ is connected, $\dim E^+(x)\equiv d$ is constant. By
Proposition~\ref{p:rot}, $\sigma(\LL)$ meets both $\{|z|>r\}$ and $\{|z|<r\}$,
so $E_0\ne0\ne E_\infty$ and $1\le d\le n-1$; in particular both $E^+(x)$ and
$E^-(x)$ are non-zero. But $D\varphi_k(x)=s_k(x)O_k(x)$ with
$s_k=\prod_{j<k}s\circ\varphi_j$ and $O_k(x)$ orthogonal, so
$|M_k(x)D\varphi_k(x)^T\xi|=|M_k(x)|s_k(x)|\xi|$ for every $\xi\in\C^n$. All
vectors in a fibre therefore grow at the same rate, which is impossible for
large $k$ because $q_0<r<q_\infty^{-1}$. (For $n=1$ the contradiction is already
that $1\le d\le0$.)
\end{proof}

The argument above also bounds the number of gaps in general.

\begin{proposition}\label{p:ncomp}
Assume (H) and (Per). Then $\sigma(\LL)$ is the union of at most $n$ pairwise
disjoint closed annuli $\{a_i\le|z|\le b_i\}$ (circles allowed). In particular,
$\sigma(\LL)$ has at most $n-1$ gaps.
\end{proposition}
\begin{proof}
By Proposition~\ref{p:rot}, every connected component of $\sigma(\LL)$ is a
compact, connected, rotation invariant set, hence a closed annulus, and any two
components are separated by a circle that misses $\sigma(\LL)$. Suppose that
$\sigma(\LL)$ has at least $J$ components. Then there are
$0=r_0<r_1<\dots<r_{J-1}<r_J=\infty$ such that the circles $|z|=r_i$,
$1\le i\le J-1$, miss $\sigma(\LL)$ and $\sigma(\LL)$ meets every annulus
$\Delta_i=\{r_{i-1}<|z|<r_i\}$. Let $E=E_1\oplus\dots\oplus E_J$ be the
corresponding Riesz decomposition, so that $E_i\neq0$ for every $i$. As in the
proof of Proposition~\ref{p:conn},
\[
E_i=\Bigl\{\omega\in E:\ \limsup_k\|\LL^k\omega\|^{1/k}<r_i,\ \
\limsup_k\|\LL^{-k}\omega\|^{1/k}<r_{i-1}^{-1}\Bigr\}
\]
(for $i=1$ the backward condition is void, and for $i=J$ the forward
condition is void; a component of $\omega$ in $E_j$, $j>i$, would force forward growth at least
$\min\{|z|:z\in\sigma(\LL)\cap\Delta_j\}>r_i$, and similarly for $j<i$). Hence
each $E_i$ is a $C(\bG)$-submodule, and, as in the proof of
Proposition~\ref{p:conn}, the Riesz projection onto $E_i$ is multiplication by a
continuous projection-valued function. So $E_i$ is the space of sections of a subbundle $V_i$, with
$\bG\times\C^n=V_1\oplus\dots\oplus V_J$. Since $\bG$ is connected and
$E_i\neq0$, each $V_i$ has constant dimension at least $1$. Hence $J\le n$.
\end{proof}

\noindent For $n=1$ this is a special case of \cite[Corollary~7.4, p.~110]{AL},
which bounds the number of components of $|\sigma(aT)|$ for weighted shifts in
Banach $C(M)$-modules by the number of components of $M$. For weighted shifts
in $C^*$-algebras whose irreducible representations have dimension at most
$n$, the bound by $n$ is \cite[Theorem~19.30, pp.~281--282]{AL}, under additional assumptions
(continuity of the traces of the irreducible representations and an irreducibility condition on the
primitive ideal space).

\subsection{Gaps: the index; proof of Theorems~\texorpdfstring{\ref{t:A}}{A}, \texorpdfstring{\ref{t:SF}}{B} and~\texorpdfstring{\ref{t:rel}}{C}}\label{ss:gaps}

\begin{proposition}\label{p:gaps}
Assume the hypotheses of Theorem~\ref{t:A}. Then $\ind(T-\lambda)=-\infty$ for every $\lambda$ in
every gap of $\sigma(\LL)$.
\end{proposition}

Let $\Omega'$ be a gap of $\sigma(\LL)$, that is, a bounded component of
$\C\setminus\sigma(\LL)$ other than $\Omega_-$; by Lemma~\ref{l:prelim} it is an annulus
$\{r_1<|z|<r_2\}$. Let $\lambda\in\Omega'$. Choose $r\in(r_1,r_2)$, and let
$E=E_0\oplus E_\infty$ and $P(x)$ be as in the proof of Proposition~\ref{p:conn}:
\begin{itemize}
\item The Riesz projection onto $E_\infty$ is multiplication by a continuous
  projection-valued function $P(x)$; this uses only the $C(\bG)$-module
  property.
\item $P$ commutes with $\LL$.
\item $\operatorname{rank}P(x)\equiv d$ with $1\le d\le n-1$, because $\sigma(\LL)$ meets
  both $\{|z|\le r_1\}$ and $\{|z|\ge r_2\}$.
\end{itemize}
Since $r(\LL|_{E_0})\le r_1<|\lambda|$ and $r(\LL^{-1}|_{E_\infty})\le r_2^{-1}<|\lambda|^{-1}$, there are
$C$ and $q_0<1$ with $\|\lambda^{-k-1}\LL^k(I-P)\|\le Cq_0^k$ and $\|\lambda^k\LL^{-k-1}P\|\le Cq_0^k$ for
$k\ge0$. Hence
\begin{equation}\label{e:res}
(\LL-\lambda)^{-1}=\sum_{k\ge0}\lambda^k\LL^{-k-1}P-\sum_{k\ge0}\lambda^{-k-1}\LL^k(I-P),
\end{equation}
as one checks by multiplying by $\LL-\lambda$ on $E_\infty$ and on $E_0$.

\begin{lemma}\label{l:alg}
Let $P_0$ be a complex $n\times n$ matrix that is not a multiple of the
identity. Then there are $h\in C^\infty_c(\R^n)$ with $\|h\|_\infty,\|\nabla h\|_\infty\le1$
and the positively oriented boundary $\mathfrak c$ of the unit square centred at $0$ in a
coordinate plane such that $\int_{\mathfrak c}\ip{P_0\nabla h}{dy}\ne0$.
\end{lemma}
\begin{proof}
For a real symmetric matrix $H$ let $h(y)=\frac c2\ip{Hy}y\,\chi(y)$, where
$\chi\in C^\infty_c(\R^n)$ equals $1$ on $B(0,2)$ and $c>0$ is small. On $B(0,2)$
we have $\ip{P_0\nabla h}{dy}=c\sum_{i,j}(P_0H)_{ij}y_j\,dy_i$. By Green's theorem,
its integral over the boundary of the unit square in the $(y_k,y_i)$-plane
equals $c\bigl((P_0H)_{ik}-(P_0H)_{ki}\bigr)$. If all these integrals vanished, then
$P_0H$ would be symmetric for every real symmetric $H$. Taking $H=I$ gives
$P_0^T=P_0$, so $P_0H=HP_0$ for all such $H$. The choices $H=e_ie_i^T$ and
$H=e_ie_j^T+e_je_i^T$ (with the standard basis vectors $e_i$) then show that $P_0$ is scalar, a contradiction.
\end{proof}

\begin{proof}[Proof of Proposition~\ref{p:gaps}]
By Proposition~\ref{p:specL}(3), $T-\lambda\in\Phi_+$. Suppose that $\ind(T-\lambda)>-\infty$. Then the
annihilator $Y=\ker(T^*-\lambda)$ of $(T-\lambda)(X)$ is finite-dimensional. Since $T^*-\lambda$
has closed range, there is $C_1$ with
\begin{equation}\label{e:below}
\dist(\ell,Y)\le C_1\|(T^*-\lambda)\ell\|\qquad(\ell\in X^*).
\end{equation}

\emph{Loop functionals.} By (Per) and Baire's theorem there is a non-periodic
point $x_0\in G$. Since $\operatorname{rank}P(x_0)=d$ with $1\le d\le n-1$, $P(x_0)$ is not a multiple of the identity, and
Lemma~\ref{l:alg}, applied to $P_0=P(x_0)$, gives $h$ and
$\mathfrak c$, which we parametrize on $[0,1]$. Put
\[
c_*=\frac1{|\mathfrak c|}\int_0^1\ip{P(x_0)\nabla h(\mathfrak c(t))}{\mathfrak c'(t)}\,dt\ne0 ,
\]
where $|\mathfrak c|$ is the length of $\mathfrak c$. Let $R$ be such that
$\supp h\cup\mathfrak c\subseteq B(0,R)$. For small $\eps>0$ put $B_\eps=B(x_0,R\eps)$, and define
\[
\mu_\eps(\omega)=\frac1{|\mathfrak c|}\int_0^1\ip{\omega(x_0+\eps\mathfrak c(t))}{\mathfrak c'(t)}\,dt
\qquad(\omega\in E),\qquad f_\eps(x)=\eps h\bigl((x-x_0)/\eps\bigr).
\]
These have the following properties.
\begin{itemize}
\item $\|\mu_\eps\|_{E^*}\le1$.
\item $\mu_\eps(\nabla f)=0$ for every $f\in X$, because the loop $x_0+\eps\mathfrak c$ is closed
  and lies in $G$.
\item $\mu_\eps\to0$ weak$^*$ as $\eps\to0$. Indeed, for $\omega\in E$, $\mu_\eps(\omega)\to
  |\mathfrak c|^{-1}\int_0^1\ip{\omega(x_0)}{\mathfrak c'(t)}\,dt=0$.
\item $\|f_\eps\|\le1$ for $\eps\le1$, $\nabla f_\eps(x)=\nabla h((x-x_0)/\eps)$ is supported in
  $B_\eps$, and $\mu_\eps(P(x_0)\nabla f_\eps)=c_*$.
\end{itemize}

\emph{The functionals $\ell_\eps$.} Put $\nu_\eps=(\LL^*-\lambda)^{-1}\mu_\eps$ and
$\ell_\eps=\nu_\eps\circ\nabla\in X^*$, so that $\ell_\eps(f)=\mu_\eps((\LL-\lambda)^{-1}\nabla f)$. The
family $(\ell_\eps)$ is bounded, and $\ell_\eps\to0$ weak$^*$, since $(\LL^*-\lambda)^{-1}$ is an
adjoint operator. By \eqref{e:intertwine},
\[
\ell_\eps((T-\lambda)f)=\nu_\eps\bigl((\LL-\lambda)\nabla f+Kf\bigr)=\mu_\eps(\nabla f)+\nu_\eps(Kf)=(K^*\nu_\eps)(f).
\]
Since $K$ is compact, $K^*$ maps bounded weak$^*$-null nets to norm-null nets,
so $\|(T^*-\lambda)\ell_\eps\|\to0$. By \eqref{e:below}, $\dist(\ell_\eps,Y)\to0$. Take any
sequence $\eps_i\to0$ and $y_i\in Y$ with $\|\ell_{\eps_i}-y_i\|\to0$. Since $\dim Y<\infty$, a
subsequence of $(y_i)$ converges in norm to some $y\in Y$. The corresponding
$\ell_{\eps_i}$ then converge in norm to $y$, and also weak$^*$ to $0$, so $y=0$. Hence
$\|\ell_\eps\|\to0$ as $\eps\to0$.

\emph{A lower bound.} Fix $N$ with $2C\sum_{k\ge N}q_0^k<|c_*|/(4|\lambda|)$. As $x_0$ is
not periodic, for small $\eps$ we have:
\begin{itemize}
\item $\varphi_j(B_\eps)\cap B_\eps=\emptyset$ for $0<|j|\le N$;
\item $\sup_{B_\eps}|P(x)-P(x_0)|<|c_*|/4$.
\end{itemize}
By \eqref{e:Lk}, $(\LL^j\omega)(x)$ depends only on $\omega(\varphi_jx)$. So in the expansion
\eqref{e:res} of $(\LL-\lambda)^{-1}\nabla f_\eps$, every term with $k<N$ vanishes on $B_\eps$,
except $-\lambda^{-1}(I-P)\nabla f_\eps$. The terms with $k\ge N$ have total norm
$<|c_*|/(4|\lambda|)$. Moreover,
\begin{itemize}
\item $-\mu_\eps((I-P)\nabla f_\eps)=\mu_\eps(P\nabla f_\eps)$, since $\mu_\eps(\nabla f_\eps)=0$;
\item $|\mu_\eps((P-P(x_0))\nabla f_\eps)|<|c_*|/4$.
\end{itemize}
Hence
\[
\|\ell_\eps\|\ge|\ell_\eps(f_\eps)|\ge|\lambda|^{-1}\bigl(|c_*|-|c_*|/4\bigr)-|c_*|/(4|\lambda|)=|c_*|/(2|\lambda|)
\]
for all small $\eps$. This contradicts $\|\ell_\eps\|\to0$. So $\ind(T-\lambda)=-\infty$.
\end{proof}

\noindent The proof shows where the index $-\infty$ comes from: near a
non-periodic point, $(\LL-\lambda)^{-1}$ acts on localized gradients essentially as
$-\lambda^{-1}(I-P(x_0))$. A projection that is not scalar does not map gradient
fields to gradient fields, not even approximately at small scales. In
$\Omega_+$ and $\Omega_-$ the corresponding projection is $0$ or $I$, and the
argument gives nothing, as it must.

\begin{proof}[Proof of Theorems~\ref{t:A} and~\ref{t:SF}]
(A1) By Lemma~\ref{l:prelim}, $\sess(T)\setminus\sigma(\LL)$ is the union of the gaps on which
the index is $-\infty$, and by Proposition~\ref{p:gaps} this is every gap. Since $\sigma(\LL)$
lies in $\{\rho_-\le|z|\le\rho_+\}$ and contains both circles (Proposition~\ref{p:specL}(1)),
$\sess(T)$ is the closed annulus. Every $\lambda$ with $T-\lambda$ Fredholm then lies in
$\Omega_+\cup\Omega_-$, where the index is $0$ (Proposition~\ref{p:specL}(3)); so $\sigma_w(T)=\sess(T)$.
By Proposition~\ref{p:specL}(3), $\sigma(T)\setminus\sess(T)$ consists of isolated eigenvalues of
finite algebraic multiplicity, so $\sigma_b(T)=\sigma_w(T)$.

(A2) This is Proposition~\ref{p:specL}(3) together with Section~\ref{s:outside}. The formula for $\sigma(T)$
follows from (A1) and (A2).

(B1) By Proposition~\ref{p:specL}(3), $\sigma_{uF}(T)=\sap(\LL)$. If $\rho_-\le|\lambda|\le\rho_+$ and
$\lambda\notin\sap(\LL)$, then $T-\lambda\in\Phi_+$, and $T-\lambda$ is not Fredholm by (A1); so
$\ind(T-\lambda)=-\infty$.

(B2) For any operator, $\sigma_{lF}(T)$ is the disjoint union of $\sess(T)\setminus\sigma_{uF}(T)$ and
$\sigma_{lF}(T)\cap\sigma_{uF}(T)=\sigma_{sF}(T)$; use (B1). By Proposition~\ref{p:specL}(4),
$\partial\sigma(\LL)\subseteq\sigma_{sF}(T)$, and $\sigma_{sF}(T)\subseteq\sigma_{uF}(T)=\sap(\LL)\subseteq\sigma(\LL)$.

(A3) All six essential spectra lie in $\sigma_b(T)$, which is the annulus by (A1),
and contain $\sigma_{sF}(T)\supseteq\partial\sigma(\LL)\supseteq\{|z|=\rho_\pm\}$ (by (B2) and
Proposition~\ref{p:specL}(1)). By (B1), $\sigma_{uF}(T)=\sap(\LL)$ is rotation invariant. Since
$\sigma_{lF}(T)$ is the disjoint union of the rotation invariant set $\sess(T)\setminus\sigma_{uF}(T)$
and $\sigma_{sF}(T)$, it is rotation invariant if and only if $\sigma_{sF}(T)$ is.
\end{proof}

\begin{proof}[Proof of Theorem~\ref{t:rel}]
(1) Here we assume only (a) and (H). Since $T^k1=M_k$, we have
$\|T^k\|\ge\|M_k\|_\infty$. Let $\mu$ be an ergodic measure with
$\int\log|M|\,d\mu=\log\eta_+$. By Birkhoff's ergodic theorem,
$\frac1k\log|M_k(x)|\to\log\eta_+$ for $\mu$-almost every $x$, so $r(T)\ge\eta_+$. Also
$r(T)\ge\rho_+$, because $\rho_+$ is the essential spectral radius
(Proposition~\ref{p:free}(3)). Conversely, by Proposition~\ref{p:free}(2), every
$\lambda\in\sigma(T)$ with $|\lambda|>\rho_+$ satisfies $\lambda^p=M_p(x)$ for a periodic $x$ of least
period $p$, so $|\lambda|=\gamma(x)\le\eta_+$ by \eqref{e:gamma}. Hence $r(T)=\max(\rho_+,\eta_+)$.
The operator $T^{-1}$ is the weighted composition operator of the pair
$(\psi,\widetilde M)$, which satisfies (a) and (H), with vector operator $\LL^{-1}$
(\S\ref{ss:eigper}, Step~5); so its numbers $\rho_+$ and $\eta_+$ are $\rho_-^{-1}$ and
$\eta_-^{-1}$, because $\int\log|\widetilde M|\,d\mu=-\int\log|M|\,d\mu$ and the invariant
measures of $\varphi$ and $\psi$ coincide. This gives
$r(T^{-1})=\max(\rho_-^{-1},\eta_-^{-1})$.

For the essential spectra, Proposition~\ref{p:free}(1) shows that $T-\lambda$ is
Fredholm for $|\lambda|>\rho_+$ and for $|\lambda|<\rho_-$, and that the points of $\sigma(T)$ in
these two regions are isolated eigenvalues of finite algebraic multiplicity.
Hence $\sigma_b(T)$, and with it all six essential spectra, lie in
$\{\rho_-\le|z|\le\rho_+\}$. By Proposition~\ref{p:free}(3), $\sess(T)$ contains points
$\lambda_\pm$ with $|\lambda_\pm|=\rho_\pm$. They lie in $\partial\sess(T)\subseteq\sigma_{sF}(T)$, which is
contained in each of the six essential spectra. (That the outer radii of $\sigma_{e1},\dots,\sigma_{e5}$
coincide holds for every bounded operator \cite[Corollary~4.11, p.~44]{EE}.)

(2) An annulus is connected. By Theorem~\ref{t:A}(2), $\sigma(T)\setminus\sigma_b(T)$ consists of
isolated points of $\sigma(T)$, and $\sigma_b(T)\ne\emptyset$. So (i) implies (iii): an
isolated point would be a component of $\sigma(T)$ different from the one
containing $\sigma_b(T)$. Also (ii) implies (iii): if $\lambda\in\sigma(T)\setminus\sigma_b(T)$, then
$\lambda\ne0$ and the whole circle $|z|=|\lambda|$ lies in $\sigma(T)$, so $\lambda$ is not isolated.
Clearly (iii) implies (i), (ii) and (vi), and (vi) implies (iii) because the
points of $\sigma(T)\setminus\sigma_b(T)$ are isolated. By (1), (iv) and (v) are equivalent, and
(iii) implies (v). If (iv) holds and $\lambda\in\sigma(T)$ lies outside the annulus, then
$|\lambda|=\gamma(x)\in[\eta_-,\eta_+]\subseteq[\rho_-,\rho_+]$ by \eqref{e:gamma}, a contradiction;
so (iv) implies (iii). That $\sigma_{uF}$, $\sigma_{lF}$ and $\sigma_{sF}$ need not be connected
follows from Corollary~\ref{c:ns}: for $\rho_-<\rho_+$, the two circles $\mathcal C$ of Corollary~\ref{c:ns} form
$\sigma_{sF}(T)$, and also $\sigma_{lF}(T)$ in case (1) and $\sigma_{uF}(T)$ in case (2).

(3) Since $\sigma_{uF}(T)=\sap(\LL)$ (Theorem~\ref{t:SF}(1)) and $\sess(T)$ is the closed
annulus (Theorem~\ref{t:A}(1)), the first equivalence holds. The set
$\sess(T)\setminus\sigma_{uF}(T)$ consists of the $\lambda$ with $T-\lambda\in\Phi_+\setminus\Phi_-$, that
is, with $\ind(T-\lambda)=-\infty$; this gives the second. (By
Theorem~\ref{t:SF}(2), these conditions are also equivalent to $\sigma_{lF}(T)=\sigma_{sF}(T)$.) The examples are listed in
Remark~\ref{r:sharp}.
\end{proof}

\noindent For conformal $\varphi$, Proposition~\ref{p:conn} shows moreover that
$\sigma(\LL)$ is the whole annulus.

\subsection{Examples}

\begin{example}[an interval]\label{ex:interval}
Let $G=(0,1)$ and let $\varphi$ be an increasing $C^1$-diffeomorphism of
$[0,1]$ with $\varphi(x)>x$ on $(0,1)$, $\varphi'(0)=2$ and $\varphi'(1)=1/2$.
Let $M\in C^{(1)}[0,1]$ be positive with $M(0)=1$ and $M(1)=4$. The only
invariant ergodic measures are $\delta_0$ and $\delta_1$, and
$|M\varphi'|=2$ at both points. Hence $\rho_-=\rho_+=2$ by \eqref{e:radii}, and by
Theorem~\ref{t:A}
\[
\sigma(T)=\{|z|=2\}\cup\{1,4\} .
\]
The eigenvalue $4$ comes from the attracting fixed point $1$, and the
eigenvalue $1$ from the repelling fixed point $0$. Here $\eta_-=1<\rho_-$ and
$\eta_+=4>\rho_+$, so $r(T)=4$ and $r(T^{-1})^{-1}=1$, and $\sigma(T)$ is neither
connected nor rotation invariant, in accordance with Theorem~\ref{t:rel}. Here
$\sigma(\LL)=\partial\sigma(\LL)=\{|z|=2\}$, so by Theorems~\ref{t:A} and~\ref{t:SF} all six
essential spectra of \S\ref{ss:ess} coincide with the circle $\{|z|=2\}$. For $n=1$ much finer
information, including the essential spectra $\sigma_{e1},\dots,\sigma_{e5}$ of \cite{EE}
and no condition on the
fixed points of $\varphi$, is contained in \cite[Theorem~2.1 and
Example~2.6]{K16}. After the change of variable $x\mapsto1-x$, this example is
\cite[Example~2.6(1)]{K16}, and our conclusions agree with it.
\end{example}

\begin{example}[the disc]\label{ex:disc}
Let $G$ be the unit disc in $\C=\R^2$, let $0<r<1$ and
$\varphi(z)=(z+r)/(1+rz)$, a hyperbolic M\"obius automorphism with fixed points
$\pm1$ and no other periodic points. Here $\varphi'(1)=\kappa^{-1}$ and
$\varphi'(-1)=\kappa$, where $\kappa=(1+r)/(1-r)$, and $D\varphi$ is conformal.
Let $M\in C^{(1)}(\bG)$ have no zeros, and put $m_\pm=M(\pm1)$. The ergodic
measures are $\delta_{\pm1}$, and both Lyapunov exponents at $\pm1$ equal
$\log|\varphi'(\pm1)|$, so by \eqref{e:radii}
\[
\rho_+=\max\{|m_+|\kappa^{-1},|m_-|\kappa\},\qquad
\rho_-=\min\{|m_+|\kappa^{-1},|m_-|\kappa\},
\]
and $\sigma(T)$ is the annulus $\{\rho_-\le|z|\le\rho_+\}$ together with those
of the numbers $m_+$, $m_-$ that lie outside it. For $M\equiv1$ we get
$\sigma(T)=\{\kappa^{-1}\le|z|\le\kappa\}$. In all cases
$\sess(T)=\sigma_w(T)=\sigma_b(T)=\{\rho_-\le|z|\le\rho_+\}$, while
$\sigma_{sF}(T)$, $\sigma_{uF}(T)$ and $\sigma_{lF}(T)$ contain the circles
$|z|=\rho_\pm$ and are contained in this annulus. If $\rho_-=\rho_+$, all six
essential spectra equal the circle $\{|z|=\rho_+\}$. If $\rho_-<\rho_+$, we know
$\sigma_{uF}(T)=\sap(\LL)$ by Theorem~\ref{t:SF}(1), but Theorem~\ref{t:SF} does not
decide which points of the open annulus belong to $\sap(\LL)$ and $\sigma_{sF}(T)$;
by Theorem~\ref{t:SF}(2) this would also determine $\sigma_{lF}(T)$. All six
essential spectra are determined in Example~\ref{ex:disc3}.
\end{example}

\begin{example}[gaps: a thickened torus]\label{ex:torus}
Let $Q=\T^2\times[1,2]$ with coordinates $(\theta,t)$, $\theta\in\T^2=\R^2/\Z^2$, and let
\[
A_0=\begin{pmatrix}2&1\\1&1\end{pmatrix},\qquad \varphi(\theta,t)=(A_0\theta,t),\qquad M\equiv1,\qquad Tf=f\circ\varphi .
\]
$A_0$ is symmetric with eigenvalues $\Lambda_u=(3+\sqrt5)/2$ and $\Lambda_s=\Lambda_u^{-1}$ and
orthonormal eigenvectors $e_u,e_s$ of irrational slope.

\emph{The setting.} The map
\[
\Theta(\theta_1,\theta_2,t)=\bigl((3+t\cos2\pi\theta_2)\cos2\pi\theta_1,\ (3+t\cos2\pi\theta_2)\sin2\pi\theta_1,\ t\sin2\pi\theta_2\bigr)
\]
is a diffeomorphism of $Q$ onto a closed thickened torus $\bG\subset\R^3$, whose
interior $G$ has smooth boundary, so (a) holds (Remark~\ref{r:boundary}), and
$\Theta\circ\varphi\circ\Theta^{-1}$ satisfies (H). We use on $C^{(1)}(Q)$ the norm
$\max(\|f\|_\infty,\|\nabla f\|_\infty)$ in the flat coordinates. Since
$\nabla(f\circ\Theta)=D\Theta^T(\nabla f\circ\Theta)$, the substitution $f\mapsto f\circ\Theta$ is an
isomorphism $C^{(1)}(\bG)\to C^{(1)}(Q)$ intertwining the two operators $T$, and
$\omega\mapsto D\Theta^T(\omega\circ\Theta)$ intertwines the two operators $\LL$, which act as
pull-backs of $1$-forms. So all spectra may be computed on $Q$. The periodic
points of $A_0$ are the rational points of $\T^2$, so $\per(\varphi)$ is a countable
union of nowhere dense segments $\{\theta\}\times[1,2]$, and (Per) holds.

\emph{$\sigma(\LL)$ has two gaps.} In the frame $\{e_u,e_s,e_t\}$, $D\varphi^T=A_0\oplus1$ is
constant, so $\LL$ is the direct sum of $\Lambda_uC_\varphi$, $\Lambda_sC_\varphi$ and $C_\varphi$,
where $C_\varphi$ is composition with $\varphi$ on $C(Q)$. $C_\varphi$ is an isometric
automorphism of $C(Q)$ with $C_\varphi^N\ne I$ for all $N$, so
$\sigma(C_\varphi)=\{|z|=1\}$ by \cite{KS}. Hence
\[
\sigma(\LL)=\{|z|=\Lambda_s\}\cup\{|z|=1\}\cup\{|z|=\Lambda_u\},
\]
with the gaps $\{\Lambda_s<|z|<1\}$ and $\{1<|z|<\Lambda_u\}$.

\emph{The index in the gaps is $-\infty$.} This follows from Theorem~\ref{t:SF}(1). Directly: the
functionals $\ell_{\mathbf k}=\sum_{j\in\Z}\lambda^jF_{A_0^j\mathbf k}$, where $F_{\mathbf k}$ is the $\mathbf k$-th Fourier coefficient on a slice $t=t_0$,
satisfy $T^*\ell_{\mathbf k}=\lambda\ell_{\mathbf k}$ and converge for $\Lambda_s<|\lambda|<\Lambda_u$ by Parseval and Cauchy--Schwarz; those
attached to distinct $A_0$-orbits in $\Z^2\setminus\{0\}$ are independent. So $\dim\ker(T^*-\lambda)=\infty$ on the
whole annulus $\{\Lambda_s<|\lambda|<\Lambda_u\}$, while in the gaps $T-\lambda$ is injective, since $\|f\circ\varphi\|_\infty=\|f\|_\infty$.

\emph{Conclusion.} Since $\nabla(T^{\pm k}f)=(A_0^{\pm k}\oplus1)(\nabla f\circ\varphi_{\pm k})$,
we have $\|T^{\pm k}\|\le\Lambda_u^k$. Together with Theorems~\ref{t:A} and~\ref{t:SF} this gives
\[
\sigma(T)=\sess(T)=\sigma_w(T)=\sigma_b(T)=\sigma_{lF}(T)=\{\Lambda_s\le|z|\le\Lambda_u\},\qquad
\sigma_{uF}(T)=\sigma_{sF}(T)=\sigma(\LL).
\]
Thus $\sigma(\LL)$ can have gaps; by Theorem~\ref{t:SF}(1) they always lie in
$\sess(T)$. We expect that the same argument applies, up to constants, to any hyperbolic $A\in GL_2(\Z)$,
with the (not necessarily orthogonal) eigenvectors of $A^T$ in place of $e_u,e_s$
and $|\Lambda_u|$, $|\Lambda_s|$ in place of $\Lambda_u$, $\Lambda_s$.
\end{example}

\section{The lower semi-Fredholm spectrum on \texorpdfstring{$\sap(\LL)$}{sigma\_ap(L)}}\label{s:per}

By Theorem~\ref{t:SF}, $\sigma_{lF}(T)$ contains $\sess(T)\setminus\sap(\LL)$ (in
particular all gaps). This section concerns the points of $\sap(\LL)$ that lie in
$\sigma_{lF}(T)$. We determine them for north--south maps whose
derivatives at the two fixed points have eigenvalues of equal moduli, a class
that contains the disc of Example~\ref{ex:disc} (\S\ref{s:ns}). For general maps we
show that suitable periodic points force explicit, possibly empty, annuli into
$\sigma_{lF}(T)$ (\S\ref{ss:perpts}), and that every periodic point in the closure of
the non-periodic points (under (Per), every periodic point) puts finitely many
circles into $\sigma_{sF}(T)$ (Proposition~\ref{p:circ}). Theorem~\ref{t:per} and Proposition~\ref{p:circ} need
only (a) and (H), apart from this closure condition. The eigenvectors of $T^*$
that we construct are built from point masses along orbits converging to
periodic points.

\subsection{Notation}\label{ss:notation}
Recall the numbers $\eta_\pm$ of \eqref{e:eta} and the number
$\gamma(a)=|M_p(a)|^{1/p}$ of \S\ref{ss:deriv}, which satisfies $\eta_-\le\gamma(a)\le\eta_+$
by \eqref{e:gamma}. For a periodic point $a$ of least period $p$ put
\[
\varsigma_-(a)=\min_{e\in\sigma(D\varphi_p(a))}|e|^{1/p},\qquad
\varsigma_+(a)=\max_{e\in\sigma(D\varphi_p(a))}|e|^{1/p}.
\]
These numbers depend only on the orbit of $a$. We call
\[
\mathcal R(a)=\{\gamma(a)\varsigma_-(a)\le|z|\le\gamma(a)\varsigma_+(a)\}
\]
the \emph{local annulus} of $a$; it is a circle if all eigenvalues of $D\varphi_p(a)$ have the same modulus.

\subsection{North--south maps}\label{s:ns}

We say that $\varphi$ is a \emph{north--south map} if it has two fixed points
$a\ne a'$ in $\bG$ such that:
\begin{itemize}
\item $a$ is attracting, i.e.\ $r(D\varphi(a))<1$;
\item $a'$ is repelling, i.e.\ $r(D\varphi(a')^{-1})<1$;
\item $\varphi_kx\to a$ and $\varphi_{-k}x\to a'$ as $k\to\infty$, for every $x\in\bG\setminus\{a,a'\}$.
\end{itemize}
The fixed points may lie on $\partial G$. Then $a$ and $a'$ are the only periodic
points, so (Per) holds. In the notation of \S\ref{ss:notation} (with $p=1$),
$\gamma(a)=|M(a)|$, $\gamma(a')=|M(a')|$, and $\varsigma_\pm(a)$, $\varsigma_\pm(a')$ are the extreme moduli of
the eigenvalues of $D\varphi(a)$, $D\varphi(a')$. So
$\varsigma_\pm(a)<1<\varsigma_\pm(a')$.

\begin{theorem}\label{t:ns}
Assume (a) and (H), and let $\varphi$ be a north--south map.
\begin{enumerate}
\item If $\gamma(a')\varsigma_+(a')<|\lambda|<\gamma(a)\varsigma_-(a)$, then $T-\lambda$ is surjective and
  $\dim\ker(T-\lambda)=\infty$. So $\ind(T-\lambda)=+\infty$.
\item If $\gamma(a)\varsigma_+(a)<|\lambda|<\gamma(a')\varsigma_-(a')$, then $T-\lambda\in\Phi_+$ and
  $\dim\ker(T^*-\lambda)=\infty$. So $\ind(T-\lambda)=-\infty$. Moreover $T-\lambda$ is
  bounded below unless $\lambda=M(a)=M(a')$, in which case $\dim\ker(T-\lambda)\le1$.
\end{enumerate}
\end{theorem}

\begin{corollary}\label{c:ns}
Let $\varphi$ be a north--south map, assume (a) and (H), and suppose that all
eigenvalues of $D\varphi(a)$ have the same modulus $\varsigma$, and all eigenvalues of
$D\varphi(a')$ the same modulus $\varsigma'$. (This holds, for instance, if $D\varphi(a)$ and
$D\varphi(a')$ are conformal.) Put $\Delta=\{\rho_-<|z|<\rho_+\}$ and
$\overline\Delta=\{\rho_-\le|z|\le\rho_+\}$, and let $\mathcal C=\{|z|=\rho_-\}\cup\{|z|=\rho_+\}$. Then
$\sess(T)=\sigma_w(T)=\sigma_b(T)=\overline\Delta$, and:
\begin{enumerate}
\item if $|M(a)|\varsigma>|M(a')|\varsigma'$, then $\sigma_{uF}(T)=\sap(\LL)=\overline\Delta$,
  $\sigma_{lF}(T)=\sigma_{sF}(T)=\mathcal C$, and $\ind(T-\lambda)=+\infty$ on $\Delta$;
\item if $|M(a)|\varsigma<|M(a')|\varsigma'$, then $\sigma_{lF}(T)=\overline\Delta$,
  $\sigma_{uF}(T)=\sap(\LL)=\sigma_{sF}(T)=\mathcal C$, and $\ind(T-\lambda)=-\infty$ on $\Delta$;
\item if $|M(a)|\varsigma=|M(a')|\varsigma'$, all six essential spectra equal $\{|z|=\rho_+\}$.
\end{enumerate}
\end{corollary}
\begin{proof}
The ergodic measures are $\delta_a$ and $\delta_{a'}$: by Lemma~\ref{l:nbhd} below,
every orbit meets a given compact set $F\subseteq\bG\setminus\{a,a'\}$ at most $l_0=l_0(F)$
times. So for an invariant probability measure $\mu$,
$\sum_{k\in\Z}\mu(\varphi_k(F))\le l_0$, while $\mu(\varphi_k(F))=\mu(F)$; hence $\mu(F)=0$. As
$\bG\setminus\{a,a'\}$ is $\sigma$-compact, $\mu$ is carried by $\{a,a'\}$. By
\eqref{e:radii}, $\rho_+=\max(|M(a)|\varsigma,|M(a')|\varsigma')$ and $\rho_-=\min(|M(a)|\varsigma,|M(a')|\varsigma')$.

By Theorem~\ref{t:A}(1), $\sess=\sigma_w=\sigma_b=\overline\Delta$. In case~(1),
$\Delta=\{|M(a')|\varsigma'<|z|<|M(a)|\varsigma\}$, and Theorem~\ref{t:ns}(1) gives
$\Delta\subseteq\sigma_{uF}(T)\setminus\sigma_{lF}(T)$. By Theorems~\ref{t:A}(3) and~\ref{t:SF}(1):
\begin{itemize}
\item $\sigma_{uF}(T)$ and $\sigma_{lF}(T)$ lie in $\overline\Delta$ and contain $\mathcal C$;
\item $\sigma_{uF}(T)=\sap(\LL)$.
\end{itemize}
So $\sigma_{uF}(T)=\overline\Delta$ and $\sigma_{lF}(T)=\mathcal C=\sigma_{sF}(T)$. Case~(2) is the same, using
Theorem~\ref{t:ns}(2). In case~(3), $\rho_-=\rho_+$.
\end{proof}

\begin{example}[the disc, concluded]\label{ex:disc3}
In Example~\ref{ex:disc}, $a=1$ and $a'=-1$, with $\varsigma=\kappa^{-1}$, $\varsigma'=\kappa$, $|M(a)|=|m_+|$
and $|M(a')|=|m_-|$. So:
\begin{itemize}
\item if $\rho_+=|m_+|\kappa^{-1}>|m_-|\kappa$ is attained at the attracting point $1$, then
  for $\rho_-<|\lambda|<\rho_+$ the operator $T-\lambda$ is surjective with
  infinite-dimensional kernel;
\item if $\rho_+=|m_-|\kappa>|m_+|\kappa^{-1}$ is attained at the repelling point $-1$, then
  $T-\lambda\in\Phi_+$ with range of infinite codimension.
\end{itemize}
All six essential spectra are given by Corollary~\ref{c:ns}. The same applies
to the hyperbolic M\"obius transformations of the unit ball in $\R^n$, which
are conformal.
\end{example}

\subsubsection*{Neighbourhoods}

\begin{lemma}\label{l:nbhd}
Assume (a) and (H), let $\varphi$ be a north--south map, and let $\eps>0$ be smaller than
\[
1-\varsigma_+(a),\qquad \varsigma_-(a')-1,\qquad \varsigma_-(a),\qquad |M(a)|,\qquad |M(a')|.
\]
Put $s_\pm=\varsigma_\pm(a)$, $s'_\pm=\varsigma_\pm(a')$, $\alpha=|M(a)|$ and $\alpha'=|M(a')|$. There
are compact sets $U\ni a$ and $U'\ni a'$ in $\bG$, and a constant $C$, such that:
\begin{enumerate}
\item $\varphi(U)\subseteq U$, $\varphi^{-1}(U')\subseteq U'$, and the relative interiors of $U$ and $U'$ cover $\bG$;
\item for $z\in U$ and $k\ge0$:
  \begin{itemize}
  \item $|\varphi_kz-a|\le C(s_++\eps)^k$;
  \item $\|D\varphi_k(z)\|\le C(s_++\eps)^k$;
  \item $\|D\varphi_{-k}(\varphi_kz)\|\le C(s_--\eps)^{-k}$;
  \item $C^{-1}(\alpha-\eps)^k\le|M_k(z)|\le C(\alpha+\eps)^k$;
  \end{itemize}
\item for $z\in U'$ and $k\ge0$:
  \begin{itemize}
  \item $|\varphi_{-k}z-a'|\le C(s'_--\eps)^{-k}$;
  \item $\|D\varphi_{-k}(z)\|\le C(s'_--\eps)^{-k}$;
  \item $\|D\varphi_k(\varphi_{-k}z)\|\le C(s'_++\eps)^k$;
  \item $C^{-1}(\alpha'-\eps)^k\le|M_k(\varphi_{-k}z)|\le C(\alpha'+\eps)^k$.
  \end{itemize}
\end{enumerate}
Moreover, every $x\in\bG\setminus\{a,a'\}$ has a neighbourhood $B$ with $\varphi_k(B)\cap B=\emptyset$
for $k\ne0$, and every orbit meets a given compact subset of $\bG\setminus\{a,a'\}$ a
bounded number of times.
\end{lemma}
\begin{proof}
Choose a norm $\|\cdot\|_a$ on $\R^n$ with $\|D\varphi(a)\|_a<s_++\eps/2$ and
$\|D\varphi(a)^{-1}\|_a<(s_--\eps/2)^{-1}$. By the continuity of $D\varphi$ and $M$, and by
Lemma~\ref{l:taylor} applied to the coordinates of $\varphi$, there is a
closed $\|\cdot\|_a$-ball $B_a$ around $a$ such that for $y\in\bG\cap B_a$:
\begin{itemize}
\item $\|\varphi y-a\|_a\le(s_++\eps)\|y-a\|_a$;
\item $\|D\varphi(y)\|_a\le s_++\eps$ and $\|D\varphi(y)^{-1}\|_a\le(s_--\eps)^{-1}$;
\item $\alpha-\eps\le|M(y)|\le\alpha+\eps$.
\end{itemize}
In particular $\varphi(\bG\cap B_a)\subseteq\bG\cap B_a$, and the estimates in (2) hold on
$\bG\cap B_a$ by the chain rule. In the same way we get a ball $B_{a'}$ around $a'$
such that $\varphi^{-1}(\bG\cap B_{a'})\subseteq\bG\cap B_{a'}$ and (3) holds on $\bG\cap B_{a'}$.

Let $F=\bG\setminus\operatorname{int}B_{a'}$. Each $x\in F$ satisfies $\varphi_kx\in\operatorname{int}B_a$ for some $k$,
and then so does every point of a neighbourhood of $x$. By compactness and forward
invariance there is $N$ with $F\subseteq\varphi_{-N}(\operatorname{int}B_a)$. Put $U=\varphi_{-N}(\bG\cap B_a)$ and
$U'=\bG\cap B_{a'}$. Then (1) holds. An orbit segment in $U$ spends at most $N$ steps
outside $B_a$, which changes only the constants; so (2) holds on $U$.

If $F_0\subseteq\bG\setminus\{a,a'\}$ is compact, then the same compactness argument
gives $l_0$ such that $\varphi_k(F_0)$ lies in a small forward invariant neighbourhood
of $a$ disjoint from $F_0$ for $k\ge l_0$, and in a small backward invariant
neighbourhood of $a'$ disjoint from $F_0$ for $k\le-l_0$. This proves the last
two assertions; for the wandering neighbourhood, shrink $B$ to exclude the
finitely many $k$ with $0<|k|<l_0$, using that $x$ is not periodic.
\end{proof}

\subsubsection*{Proof of Theorem~\ref{t:ns}}
Keep the notation of Lemma~\ref{l:nbhd}, with $\eps$ so small that the strict
inequalities on $|\lambda|$ remain true with $s_\pm\pm\eps$, $s'_\pm\pm\eps$, $\alpha\pm\eps$, $\alpha'\pm\eps$ in
place of $s_\pm$, $s'_\pm$, $\alpha$, $\alpha'$. We use \eqref{e:Tk}, the formula
$\nabla M_k=M_k\sum_{i<k}D\varphi_i^T\bigl((\nabla\log M)\circ\varphi_i\bigr)$ for $k\ge0$, and the analogous
formulas for $T^{-j}f=(f\circ\varphi_{-j})/(M_j\circ\varphi_{-j})$ (Remark~\ref{r:inv}).

\emph{(1)} Let $\alpha's'_+<|\lambda|<\alpha s_-$. Then $|\lambda|>\alpha'$ and $|\lambda|<\alpha$.

If $g\in X$ and $\supp g\subseteq U$, then $(T^{-j}g)(z)\ne0$ only if $\varphi_{-j}z\in U$, and then
the orbit segment from $\varphi_{-j}z$ to $z$ lies in $U$. Lemma~\ref{l:nbhd}(2), applied
at $\varphi_{-j}z$, bounds the three terms of $T^{-j}g$ and of its gradient:
\begin{itemize}
\item the value, by $(\alpha-\eps)^{-j}$;
\item the term $D\varphi_{-j}^T(\nabla g\circ\varphi_{-j})/(M_j\circ\varphi_{-j})$, by $((\alpha-\eps)(s_--\eps))^{-j}$;
\item the term containing $\nabla(1/M_j\circ\varphi_{-j})$, by $(\alpha-\eps)^{-j}\sum_{i\le j}(s_--\eps)^{-i}$;
\end{itemize}
each times $C\|g\|$. So $\|T^{-j}g\|\le C((\alpha-\eps)(s_--\eps))^{-j}\|g\|$. Similarly, if
$\supp g\subseteq U'$, then $\|T^kg\|\le C((\alpha'+\eps)(s'_++\eps))^k\|g\|$ for $k\ge0$.

Let $\chi\in X$ take values in $[0,1]$, with $\chi=1$ on $\bG\setminus\operatorname{int}U'$ and $\supp\chi\subseteq U$; it exists because
$\bG\setminus\operatorname{int}U'$ is a compact subset of $\operatorname{int}U$ (interiors relative to $\bG$) (Lemma~\ref{l:nbhd}(1)).
For $g\in X$ the function
\[
f=\sum_{j\ge1}\lambda^{j-1}T^{-j}(\chi g)-\sum_{k\ge0}\lambda^{-k-1}T^k\bigl((1-\chi)g\bigr)
\]
is well defined, since both series converge in $X$, and telescoping gives
$(T-\lambda)f=g$. So $T-\lambda$ is surjective.

For the kernel, let $u\in X$, $u\ne0$, be supported in a wandering neighbourhood
$B$ with $\overline B\cap\{a,a'\}=\emptyset$. Choose $l_0$ with $\varphi_j(\overline B)\subseteq U$ and
$\varphi_{-j}(\overline B)\subseteq U'$ for $j\ge l_0$. By the estimates above, applied to $T^{\mp l_0}u$, the
series $f_u=\sum_{k\in\Z}\lambda^{-k}T^ku$ converges in $X$. Moreover $Tf_u=\lambda f_u$ and
$f_u=u$ on $B$, because $\varphi_k(B)\cap B=\emptyset$ for $k\ne0$. Take non-zero
$u_1,u_2,\dots\in X$ with pairwise disjoint supports in the same wandering
neighbourhood $B$. Then $f_{u_i}=u_i$ on $B$, so the eigenfunctions
$f_{u_1},f_{u_2},\dots$ are linearly independent.

\emph{(2)} Let $\alpha s_+<|\lambda|<\alpha's'_-$, let $f\in X$ and $g=(T-\lambda)f$. Put $\tilde f=f-f(a)$
and $\tilde g=(T-\lambda)\tilde f=g-f(a)(M-\lambda)$. Then $\tilde f(a)=0$, and $\tilde g(a)=0$ by
evaluating at $a$. For $h\in X$ with $h(a)=0$, $z\in U$ and $k\ge0$, Lemma~\ref{l:nbhd}(2)
and Lemma~\ref{l:taylor} give
\begin{equation}\label{e:Uest}
|(T^kh)(z)|+|\nabla(T^kh)(z)|\le C\bigl((\alpha+\eps)(s_++\eps)\bigr)^k\|\nabla h\|_\infty .
\end{equation}
Here we use that $|h(\varphi_kz)|\le C_G\|\nabla h\|_\infty|\varphi_kz-a|$, and that $\|\nabla M_k(z)\|\le C|M_k(z)|$,
because $\sum_i\|D\varphi_i(z)\|$ is bounded on $U$. Now
\[
\tilde f=-\sum_{0\le k<N_1}\lambda^{-k-1}T^k\tilde g+\lambda^{-N_1}T^{N_1}\tilde f .
\]
By \eqref{e:Uest}, the $C^1$-norm of the last term on $U$ tends to $0$ as $N_1\to\infty$.
Hence the $C^1$-norm of $f$ on $U$ is at most
\[
C\|\tilde g\|+|f(a)|\le C\|g\|+C|f(a)| .
\]
In the same way, $\tilde f=f-f(a')$ satisfies
$\tilde f=\sum_{1\le j\le J}\lambda^{j-1}T^{-j}\tilde g+\lambda^JT^{-J}\tilde f$. For $h(a')=0$, $z\in U'$ and $j\ge0$,
\[
|(T^{-j}h)(z)|+|\nabla(T^{-j}h)(z)|\le C\bigl((\alpha'-\eps)(s'_--\eps)\bigr)^{-j}\|\nabla h\|_\infty ,
\]
so the $C^1$-norm of $f$ on $U'$ is at most $C\|g\|+C|f(a')|$. Altogether
\[
\|f\|\le C\|(T-\lambda)f\|+C\bigl(|f(a)|+|f(a')|\bigr),
\]
and $T-\lambda\in\Phi_+$ by (F1).

If $\lambda\notin\{M(a),M(a')\}$, then $f(a)=g(a)/(M(a)-\lambda)$ and $f(a')=g(a')/(M(a')-\lambda)$;
so in this case $T-\lambda$ is bounded below. Suppose now that $\lambda=M(a)\ne M(a')$ and $Tf=\lambda f$. Then $f(a')=0$, so
$f=0$ on $U'$. For $z\in\bG\setminus(U'\cup\{a\})$ some $\varphi_{-j}z$ lies in $U'$, and
$f(\varphi_{-j}z)=\lambda^{-j}M_j(\varphi_{-j}z)f(z)$, so $f(z)=0$; by continuity also $f(a)=0$. Thus $T-\lambda$ is injective, hence bounded
below. The case $\lambda=M(a')\ne M(a)$ is symmetric. If $\lambda=M(a)=M(a')$ and $Tf=\lambda f$, then on $U$ the identity for $\tilde f$ (with $g=0$)
gives $f=f(a)\bigl(1+\sum_{k\ge0}\lambda^{-k-1}T^k(M-\lambda)\bigr)$, the series converging on $U$
by \eqref{e:Uest}; and for $z\in U'\setminus\{a'\}$, $f(z)=\lambda^{-k}M_k(z)f(\varphi_kz)$ with
$\varphi_kz\in U$ for large $k$. So $f$ is determined by $f(a)$, and $\dim\ker(T-\lambda)\le1$.

For the cokernel, put
\[
\pi(z)=\lim_k\frac{M_k(z)}{M(a)^k},\qquad \pi'(z)=\lim_j\frac{M_j(\varphi_{-j}z)}{M(a')^j}\qquad(z\ne a,a').
\]
These limits exist, are non-zero, and are approached at the rates $(s_++\eps)^k$
and $(s'_--\eps)^{-j}$, by Lemma~\ref{l:nbhd} and since $M$ is Lipschitz. Let
$z_1,\dots,z_m\in\bG\setminus\{a,a'\}$ lie on pairwise distinct orbits, and let $c\in\C^m$
satisfy
\[
\sum_ic_i\pi(z_i)=0,\qquad \sum_ic_i/\pi'(z_i)=0 ;
\]
these $c$ form a space of dimension at least $m-2$. Put
$\ell_c=\sum_{k\in\Z}\lambda^{-k}T^{*k}\bigl(\sum_ic_i\delta_{z_i}\bigr)$. For $k\ge0$,
\[
\lambda^{-k}T^{*k}\sum_ic_i\delta_{z_i}
=\lambda^{-k}\sum_ic_iM_k(z_i)(\delta_{\varphi_kz_i}-\delta_a)
+\Bigl(\frac{M(a)}{\lambda}\Bigr)^k\sum_ic_i\Bigl(\frac{M_k(z_i)}{M(a)^k}-\pi(z_i)\Bigr)\delta_a .
\]
By Lemma~\ref{l:pairnorm} below, its norm is at most $C((\alpha+\eps)(s_++\eps)/|\lambda|)^k$. For
$j\ge1$ we have $T^{*-j}\delta_z=M_j(\varphi_{-j}z)^{-1}\delta_{\varphi_{-j}z}$. The same decomposition
around $a'$, together with $\sum_ic_i/\pi'(z_i)=0$, bounds the $j$-th backward term by
$C(|\lambda|/((\alpha'-\eps)(s'_--\eps)))^j$. So the series converges absolutely, and
$T^*\ell_c=\lambda\ell_c$.

Let $f_l$ be a bump at $z_l$ whose support contains none of $a$, $a'$ and the
other points of the orbits of $z_1,\dots,z_m$; such a bump exists, because these
orbits accumulate only at $a$ and $a'$. Then $\ell_c(f_l)=c_l$, so $c\mapsto\ell_c$ is
injective. Hence $\dim\ker(T^*-\lambda)\ge m-2$ for every $m$. \qed

\begin{remark}
\begin{enumerate}
\item The upper semi-Fredholm part of Theorem~\ref{t:ns}(2) is close to
  \cite[Example~4.1]{BB}. There $F$ is a $C^k$-diffeomorphism of $S^n$ with one
  attracting and one repelling fixed point, the weight $A$ is matrix-valued and
  invertible, and it is shown, by the same series as in the proof above, that
  $I-R$ has closed range and finite-dimensional kernel in $C^k(S^n)$ when $k\ge k_0$.
  For $k=1$ and $A=M/\lambda$ the condition $k\ge k_0$ amounts, up to the boundary cases,
  to the inequalities $\gamma(a)\varsigma_+(a)<|\lambda|<\gamma(a')\varsigma_-(a')$ of part~(2). Our setting
  differs in that $\bG$ has a boundary, which may contain the fixed points, and we
  show in addition that $T-\lambda$ is bounded below (with one possible exception) and
  that its range has infinite codimension; part~(1) is not covered by
  \cite{BB}.
\item At most one of the two parts of Theorem~\ref{t:ns} applies: part~(1) when $\mathcal R(a')$ lies below
  $\mathcal R(a)$, i.e.\ $\gamma(a')\varsigma_+(a')<\gamma(a)\varsigma_-(a)$, and part~(2) when $\mathcal R(a)$ lies below $\mathcal R(a')$. It covers the
  open annulus between $\mathcal R(a)$ and $\mathcal R(a')$. Inside $\mathcal R(a)\cup\mathcal R(a')$, and when they overlap, the
  theorem says nothing. There, besides the circles of Proposition~\ref{p:circ}, which lie in
  $\sigma_{sF}(T)$ (Remark~\ref{r:circ}(1)), only the annuli $\mathcal A_\pm(a)$ and $\mathcal A_\pm(a')$ of
  Theorem~\ref{t:per} give information (Corollary~\ref{c:sFper}). They can meet the interior of
  a local annulus: $\mathcal A_-(a)$ meets the interior of $\mathcal R(a)$ whenever
  $\gamma(a)\varsigma_-(a)<\min\bigl(\eta_-,\gamma(a)\varsigma_+(a)\bigr)$. For the analogous vector-valued weighted shifts in $L_p$ on an
  interval \cite{An05}, the spectral type there is constant between consecutive
  ``resonance circles'' (compare the paragraph after Proposition~\ref{p:circ}); the new
  difficulty for $T$ is that the range of $T-\lambda$ is governed by $\LL-\lambda$ only on gradient fields.
\item Part~(2) uses heteroclinic orbits: point masses whose ``moments'' at
  both ends vanish. Unlike the one-sided construction of Theorem~\ref{t:per},
  it does not require $|\lambda|$ to avoid $\{\eta_-\le|z|\le\eta_+\}$. In the disc, when $\rho_+$ is
  attained at the repelling point, it covers
  the part of $\Delta$ inside the band $\min|m_\pm|\le|z|\le\max|m_\pm|$, which
  Theorem~\ref{t:per} does not reach.
\item Index $+\infty$, which occurs in part~(1), occurs for $n=1$ as well. For
  $n=1$ Theorem~\ref{t:ns} and Corollary~\ref{c:ns} agree with
  \cite[Corollaries~2.4 and~2.5 and Example~2.6(2),(3)]{K16}.
\end{enumerate}
\end{remark}

\subsection{Periodic points}\label{ss:perpts}

For a general map, the eigenvectors of $T^*$ are built from pairs of point
masses: one at a periodic point $a$ of period $p$, and one at a point that $\varphi_p$
attracts to $a$ at a rate $\vartheta$ with $|M_p(a)|\vartheta<|\lambda|^p$.

For $0<\vartheta<1$ let
\[
\mathcal W^s_\vartheta(a)=\Bigl\{b\in\bG:\ \sup_{k\ge0}\vartheta^{-k}|\varphi_{kp}b-a|<\infty\Bigr\},
\]
and define $\mathcal W^u_\vartheta(a)$ in the same way with $\varphi_{-kp}$ in place of
$\varphi_{kp}$. We call $a$ \emph{$s$-admissible} if $\mathcal W^s_\vartheta(a)$ is uncountable for
every $\vartheta\in(\varsigma_-(a)^p,1)$, and \emph{$u$-admissible} if $\mathcal W^u_\vartheta(a)$ is
uncountable for every $\vartheta\in(\varsigma_+(a)^{-p},1)$. Put
\[
\mathcal A_-(a)=\{\gamma(a)\varsigma_-(a)<|z|<\eta_-\},\qquad
\mathcal A_+(a)=\{\eta_+<|z|<\gamma(a)\varsigma_+(a)\};
\]
either annulus may be empty.

\begin{theorem}\label{t:per}
Assume (a) and (H), and let $a\in\bG$ be a periodic point of $\varphi$. If $a$ is
$s$-admissible (resp.\ $u$-admissible), then $\dim\ker(T^*-\lambda)=\infty$ for every
$\lambda\in\mathcal A_-(a)$ (resp.\ $\lambda\in\mathcal A_+(a)$). In particular $T-\lambda\notin\Phi_-$, that is,
$\lambda\in\sigma_{lF}(T)$.
\end{theorem}

\noindent No condition of type (Per) is needed here.

\begin{lemma}\label{l:adm}
Let $a$ be a periodic point of least period $p$.
\begin{enumerate}
\item If $a\in G$, then $a$ is $s$-admissible and $u$-admissible.
\item If $a\in\bG$ and all eigenvalues of $D\varphi_p(a)$ have the same modulus,
  then $a$ is $s$-admissible when this modulus is $<1$, and $u$-admissible
  when it is $>1$.
\end{enumerate}
\end{lemma}

\begin{corollary}\label{c:sFper}
Assume (a), (H) and (Per). If $a\in\bG$ is periodic and $s$-admissible (resp.\
$u$-admissible), then $\mathcal A_-(a)\subseteq\sigma_{lF}(T)$ and
$\mathcal A_-(a)\cap\sap(\LL)\subseteq\sigma_{sF}(T)$ (resp.\ the same for $\mathcal A_+(a)$).
\end{corollary}
\begin{proof}
By Theorem~\ref{t:SF}(1), $\sigma_{uF}(T)=\sap(\LL)$, and
$\sigma_{sF}(T)=\sigma_{uF}(T)\cap\sigma_{lF}(T)$.
\end{proof}

Unlike the annuli $\mathcal A_\pm(a)$, the following circles lie in $\sigma_{sF}(T)$ for every
periodic point in the closure of the non-periodic points (under (Per), for every periodic point).

\begin{proposition}\label{p:circ}
Assume (a) and (H). Let $a\in\bG$ be a periodic point that lies in the closure of the
set of non-periodic points (under (Per) every point does, by Baire's theorem),
let $p$ be a multiple of its least period, and let $e$ be an eigenvalue of
$D\varphi_p(a)$. Put $r=(|M_p(a)|\,|e|)^{1/p}=\gamma(a)|e|^{1/p}$. Then for every $\lambda$ with $|\lambda|=r$:
\[
\lambda\in\sap(\LL),\qquad T-\lambda\notin\Phi_+,\qquad T-\lambda\notin\Phi_- .
\]
So the circle $|z|=r$ lies in $\sigma_{sF}(T)$. In particular the circles
$|z|=\gamma(a)\varsigma_-(a)$ and $|z|=\gamma(a)\varsigma_+(a)$ lie in $\sigma_{sF}(T)$.
\end{proposition}

\begin{proof}
The equality $(|M_p(a)||e|)^{1/p}=\gamma(a)|e|^{1/p}$ holds because $M_p(a)=M_{p_0}(a)^{p/p_0}$
for the least period $p_0$. Let $|\lambda|=r$, and let $B_k$, $A_k$ and $c_k=c^{(N)}_k$ be as in
\S\ref{s:L}. Since $\varphi_p(a)=a$, the cocycle identities give, for $j\in\Z$ and $0\le i<p$,
\[
B_{jp}(a)=M_p(a)^jD\varphi_p(a)^j,\qquad B_{jp+i}(a)=B_i(a)B_{jp}(a),
\]
and similarly $A_{jp}(a)=M_p(a)^j(D\varphi_p(a)^T)^j$ and $A_{jp+i}(a)=A_i(a)A_{jp}(a)$.

\emph{$\sap(\LL)$ and $\Phi_+$.} Let $\xi$ be a unit eigenvector of $D\varphi_p(a)^T$ for $e$. Then
\[
A_{jp+i}(a)\xi=(M_p(a)e)^jA_i(a)\xi ,
\]
so $r^{-k}|A_k(a)\xi|\le\kappa_0$ for all $k\in\Z$, with $\kappa_0$ independent of $k$. Fix $N\ge4$. By continuity, $r^{-k}|A_k(y)\xi|\le\kappa_0+1$ for $|k|\le N+1$ and
all $y$ in a neighbourhood $U$ of $a$. Since $a$ is periodic and lies in the closure of
the non-periodic points, $U$ contains infinitely many non-periodic points; so this is
the conclusion of Lemma~\ref{l:loc}(P), with $\kappa_0+1$ in place of $2$, for points $y$ avoiding
any given finite set. The proofs of Proposition~\ref{p:rot} (case (P)) and
Proposition~\ref{p:P} use only this conclusion, (a), (H) and the non-periodicity of $y$, and
they work with any uniform bound in place of $2$. They give $\lambda\in\sap(\LL)$ and
$T-\lambda\notin\Phi_+$.

\emph{$\Phi_-$.} Let $v$ be a unit eigenvector of $D\varphi_p(a)$ for $e$, and put
$b_k(x)=r^{-k}|B_k(x)v|$. Then $b_{jp+i}(a)=r^{-i}|B_i(a)v|$, so $\kappa_-\le b_k(a)\le\kappa_+$ for all $k\in\Z$,
with $0<\kappa_-\le\kappa_+$. By \eqref{e:c},
\[
\sum_{k=-N}^{N+1}|c_{k-1}-c_k|\,b_k(a)\le2\kappa_+,\qquad \sum_{|k|\le N}c_kb_k(a)\ge\Sigma_N\kappa_-\ge\tfrac12\sqrt N\kappa_- .
\]
By continuity, near $a$ the first sum is at most $3\kappa_+$ and the second at least
$\frac14\sqrt N\kappa_-$. As above, we find non-periodic points $x$ there, outside any given finite
set, for which the inequality of Lemma~\ref{l:loc}(Q) holds with $12\kappa_+/(\kappa_-\sqrt N)$ in place of
$6/\Sigma_N$. The proof of Proposition~\ref{p:Q} uses only this inequality (with any
constants tending to $0$ as $N\to\infty$), the non-periodicity of the points $x_N$,
Lemma~\ref{l:realize} and the compactness of $K^*$. It gives $T-\lambda\notin\Phi_-$.
\end{proof}

\noindent The conditions in Proposition~\ref{p:circ} depend only on $|\lambda|$: the atomic
functionals in the proof of Proposition~\ref{p:Q} have total variation determined by
the moduli $b_k$. This is the reason why their contribution to $\sigma_{lF}(T)$ is rotation
invariant. For weighted shifts
$u\mapsto a_0\cdot(u\circ\alpha^{-1})$ with a matrix weight $a_0$ in $L_p$ spaces of vector functions on a
closed interval, where $\alpha$ has only the two fixed points $0$ and $1$, the analogous ``resonance circles''
$|z|=r$, $r$ running over the moduli of the eigenvalues of the reduced coefficient
$a=(\alpha'\circ\alpha^{-1})^{1/p}a_0$ at $0$ and $1$, were found by
Antonevich \cite[\S5, Theorems~1 and~3(1)]{An05}; between consecutive ones the spectral type is constant.

\begin{remark}\label{r:circ}
\begin{enumerate}
\item For a north--south map, Proposition~\ref{p:circ} puts the circles $|z|=|M(a)||e|$,
  $e\in\sigma(D\varphi(a))$, and $|z|=|M(a')||e'|$, $e'\in\sigma(D\varphi(a'))$, into $\sigma_{sF}(T)$. They lie in the local
  annuli $\mathcal R(a)$ and $\mathcal R(a')$, which Theorem~\ref{t:ns} does not cover; under the assumptions of
  Corollary~\ref{c:ns} they are the circles $|z|=\rho_\pm$.
\item In Example~\ref{ex:torus}, the fixed points $(0,t)$, $1<t<2$, give the circles
  $|z|=\Lambda_s,1,\Lambda_u$, that is, $\sigma(\LL)$.
\item In Example~\ref{ex:inside} below, the fixed points on the two boundary tori give
  the circles of radii $\Lambda_s$, $1.1$, $3\Lambda_s$, $1.2$, $\Lambda_u$ and $3\Lambda_u$ in $\sigma_{sF}(T)$.
\end{enumerate}
\end{remark}

In Example~\ref{ex:torus}, $M\equiv1$, so $\eta_\pm=1$, and the points $(0,t)$ with
$1<t<2$ are fixed points in the interior with $\gamma=1$, $\varsigma_-=\Lambda_s$ and
$\varsigma_+=\Lambda_u$. So Theorem~\ref{t:per} gives $\dim\ker(T^*-\lambda)=\infty$ for
$\Lambda_s<|\lambda|<1$ and $1<|\lambda|<\Lambda_u$, by an argument that does not use the linear
structure of $A_0$. (The Fourier argument in Example~\ref{ex:torus} also covers
the circle $|\lambda|=1$.)

\begin{remark}
By \eqref{e:radii} applied to the (ergodic) orbit measure of $a$, we have
$\rho_-\le\gamma(a)\varsigma_-(a)$ and $\gamma(a)\varsigma_+(a)\le\rho_+$, since the extreme Lyapunov
exponents of this measure are $\log\varsigma_\pm(a)$. This agrees with
Theorem~\ref{t:A}(3), by which $\sigma_{lF}(T)\subseteq\{\rho_-\le|z|\le\rho_+\}$.
\end{remark}

The annuli $\mathcal A_\pm(a)$ never meet $\{\eta_-\le|z|\le\eta_+\}$. The next example
shows that gaps of $\sigma(\LL)$ can lie inside this annulus; there only
Theorem~\ref{t:SF}(1) gives the index.

\begin{example}[a gap inside $\{\eta_-\le|z|\le\eta_+\}$]\label{ex:inside}
Let $Q$, $A_0$, $\Lambda_u\approx2.618$, $\Lambda_s=\Lambda_u^{-1}$ and $\Theta$ be as in
Example~\ref{ex:torus}. Let $g$ be an increasing $C^1$-diffeomorphism of $[1,2]$
with $g(t)>t$ on $(1,2)$, $g'(1)=6/5$ and $g'(2)=11/30$, and let $M=M(t)$ be
positive and $C^1$ with $M(1)=1$ and $M(2)=3$. Put $\varphi(\theta,t)=(A_0\theta,g(t))$, transported
to $\bG$ by $\Theta$. Then:
\begin{itemize}
\item (a) and (H) hold. The periodic points are the points $(\theta,1)$ and
  $(\theta,2)$ with rational $\theta$; they form a countable set, so (Per) holds.
\item Every invariant measure projects onto a $g$-invariant measure, which
  is supported on $\{1,2\}$. Hence $\eta_-=1$ and $\eta_+=3$.
\item In the frame $\{e_u,e_s,e_t\}$ we have $D\varphi^T=A_0\oplus g'(t)$. So $\LL$ is the direct
  sum of the scalar operators $\Lambda_uMC_\varphi$, $\Lambda_sMC_\varphi$ and $Mg'C_\varphi$ on $C(Q)$.
\item The spectral radius and the inner spectral radius of a weighted
  composition operator on $C(Q)$ are the exponentials of the extreme ergodic
  averages of the logarithm of the weight \cite[Theorem~3.23]{K11} (apply it to the
  operator and to its inverse). So these three spectra lie in
  $\{\Lambda_u\le|z|\le3\Lambda_u\}$, $\{\Lambda_s\le|z|\le3\Lambda_s\}$ (with $3\Lambda_s\approx1.146$) and
  $\{1.1\le|z|\le1.2\}$, respectively.
\item The circles $|z|=1.2$ and $|z|=\Lambda_u$ meet $\sigma(\LL)$, so by
  Proposition~\ref{p:specL}(1) they lie in it.
\end{itemize}
Hence $\{1.2<|z|<\Lambda_u\}$ is a gap of $\sigma(\LL)$ inside
$\{\eta_-\le|z|\le\eta_+\}=\{1\le|z|\le3\}$. By Theorem~\ref{t:SF}(1) the index of $T-\lambda$ in it is
$-\infty$. All periodic points lie on $\partial G$ and are both $s$- and
$u$-admissible (via the stable and unstable lines of $A_0$ in the boundary tori
and the $t$-direction). For a periodic point $a$ of period $p$ on the torus $t=2$, where
$\varsigma_-(a)=11/30<\Lambda_s$, $s$-admissibility for $\vartheta\in((11/30)^p,\Lambda_s^p]$ uses the $t$-direction,
since the stable line of $A_0$ only gives the rate $\Lambda_s^p$; similarly, on the torus $t=1$, where
$\varsigma_+(a)=\Lambda_u>6/5$, $u$-admissibility for $\vartheta\in(\Lambda_u^{-p},(5/6)^p]$ uses the unstable line of $A_0$. For those on the torus $t=1$, $\mathcal A_-(a)=\{\Lambda_s<|z|<1\}$
and $\mathcal A_+(a)=\emptyset$; for those on $t=2$, $\mathcal A_-(a)=\emptyset$ and
$\mathcal A_+(a)=\{3<|z|<3\Lambda_u\}$. So Theorem~\ref{t:per} does not reach this gap.
By \eqref{e:radii}, $\rho_-=\Lambda_s$ and $\rho_+=3\Lambda_u$ (note that
$3\cdot\tfrac{11}{30}=1.1>\Lambda_s$). Since
$[\eta_-,\eta_+]=[1,3]\subseteq[\rho_-,\rho_+]$, Theorem~\ref{t:rel}(2) gives
$\sigma(T)=\{\Lambda_s\le|z|\le3\Lambda_u\}$.

The example also shows that $\sigma_{sF}(T)$ can be strictly larger than $\partial\sigma(\LL)$. Put
$Y=\Lambda_sMC_\varphi$ on $C(Q)$ and let $\Lambda_s<|\lambda|<3\Lambda_s$. For $u\ne0$ supported in a compact set $B\subset\{1<t<2\}$
with $\varphi_k(B)\cap B=\emptyset$ for $k\ne0$, the series $f=\sum_{k\in\Z}\lambda^{-k}Y^ku$ converges uniformly, since
$Y^{\pm k}u$ is supported near $t=1$ (where $M\approx1$) or near $t=2$ (where $M\approx3$). Then $Yf=\lambda f$, and
$f\,e_s$, with $e_s$ the eigenvector of $A_0$ for $\Lambda_s$ (Example~\ref{ex:torus}), is an eigenvector of $\LL$. So the open annulus
$\{\Lambda_s<|z|<3\Lambda_s\}$ lies in the interior of $\sigma(\LL)$. A fixed point $a$ on the torus $t=1$ is
$s$-admissible with $\mathcal A_-(a)=\{\Lambda_s<|z|<1\}$, so by Corollary~\ref{c:sFper}
$\{\Lambda_s<|z|<1\}\subseteq\sigma_{sF}(T)$, and $\sigma_{sF}(T)\ne\partial\sigma(\LL)$.
\end{example}

\subsubsection*{Lemmas}

\begin{lemma}\label{l:unifM}
For every $0<\eps<\eta_-$ there is $C_\eps$ such that
$C_\eps^{-1}(\eta_--\eps)^k\le|M_k(x)|\le C_\eps(\eta_++\eps)^k$ for all $x\in\bG$ and
$k\ge0$. Consequently
\begin{equation}\label{e:back}
\|T^{*-j}\delta_x\|_{X^*}\le C_\eps(\eta_--\eps)^{-j}\qquad(x\in\bG,\ j\ge1).
\end{equation}
\end{lemma}
\begin{proof}
The sequences $\pm\log|M_k|$ are continuous and additive, hence subadditive,
over $\varphi$, and $\frac1k\int\log|M_k|\,d\mu=\int\log|M|\,d\mu$ for invariant $\mu$. By
Schreiber's theorem \cite[Theorem~1, p.~336]{Sch} (the supremum over ergodic
measures there equals the maximum over invariant ones, since the functional
is affine), $\frac1k\max_x(\pm\log|M_k(x)|)$ tends to $\log\eta_+$ and to $-\log\eta_-$,
respectively; this is also \cite[Theorem~3.23]{K11}, applied to the operators
$f\mapsto M\cdot(f\circ\varphi)$ and $f\mapsto(f\circ\psi)/(M\circ\psi)$ on $C(\bG)$, whose norms of powers are
$\max_x|M_k(x)|$ and $\max_x|M_k(x)|^{-1}$. This gives both bounds for large $k$, and we enlarge $C_\eps$ for
the remaining $k$. By Remark~\ref{r:inv}, $T^{*-j}\delta_x=M_j(\varphi_{-j}x)^{-1}\delta_{\varphi_{-j}x}$,
which gives \eqref{e:back}.
\end{proof}

\begin{lemma}\label{l:pairnorm}
For $x,y\in\bG$ and $\alpha,\beta\in\C$,
$\|\alpha\delta_x-\beta\delta_y\|_{X^*}\le|\alpha-\beta|+C_G|\beta|\,|x-y|$.
\end{lemma}
\begin{proof}
$|\alpha f(x)-\beta f(y)|\le|\alpha-\beta||f(x)|+|\beta||f(x)-f(y)|$; use
Lemma~\ref{l:taylor}.
\end{proof}

\begin{lemma}[strong stable manifold]\label{l:ss}
Let $g$ be a $C^1$-diffeomorphism of $\bG$, let $a\in G$ be a fixed point of $g$,
and let $0<\vartheta<1$ be different from the moduli of the eigenvalues of
$Dg(a)$, with at least one eigenvalue of modulus $<\vartheta$. Then there are a $C^1$
embedded disc $W\subset G$ of positive dimension through $a$ and a constant $C$
such that $g_k(W)\subset G$ and $|g_kb-a|\le C\vartheta^k|b-a|$ for $b\in W$, $k\ge0$.
\end{lemma}
\begin{proof}
This is the local strong stable manifold given by the Hadamard--Perron theorem
\cite[Theorem~6.2.8, pp.~242--244]{KH}. In coordinates centred at $a$, write
$g(z)=Dg(a)z+r(z)$ with $r(0)=0$ and $Dr(0)=0$. Let $V_s$ and $V_u$ be the real
$Dg(a)$-invariant subspaces whose complexifications are the sums of the
generalized eigenspaces for eigenvalues of modulus $<\vartheta$ and $>\vartheta$. Choose an
adapted norm and numbers $\theta_0<\vartheta<\mu_0$ with $\|Dg(a)|_{V_s}\|<\theta_0$ and
$\|(Dg(a)|_{V_u})^{-1}\|<\mu_0^{-1}$. By the Extension Lemma \cite[Lemma~6.2.7]{KH}
we may replace $r$ by a $C^1$ map on $\R^n$ that agrees with $r$ on a ball
$B(0,r_0)\subset G-a$ and has $C^1$-norm less than the $\delta$ of Theorem~6.2.8,
with $\delta$ so small that the contraction rate $\theta'$ of Theorem~6.2.8 (which tends to
$\theta_0$ as $\delta\to0$) is $<\vartheta$. Theorem~6.2.8 of \cite{KH}, applied to
the constant sequence equal to this extension, gives an invariant (by the
uniqueness clause, since the sequence is constant) $C^1$ graph $W^-$ over
$V_s$, tangent to $V_s$ at $0$, on which the extension contracts the adapted norm
by the factor $\theta'<\vartheta<1$. Hence for a ball $B'\subseteq B(0,r_0)$ of the adapted
norm, $W^-\cap B'$ is mapped into itself, the extension agrees with $g$ there,
and we may take $W=a+(W^-\cap B')$.
\end{proof}

\begin{proof}[Proof of Lemma~\ref{l:adm}]
(1) Let $g=\varphi_p$ and $\vartheta\in(\varsigma_-(a)^p,1)$. Choose $\vartheta'\in(\varsigma_-(a)^p,\vartheta)$ different from
all eigenvalue moduli of $Dg(a)$. Lemma~\ref{l:ss} gives a disc
$W\subseteq\mathcal W^s_{\vartheta'}(a)\subseteq\mathcal W^s_\vartheta(a)$ of positive dimension, so $\mathcal W^s_\vartheta(a)$ is
uncountable. For $u$-admissibility apply this to $\varphi^{-1}$, noting that
$D\varphi_{-p}(a)=D\varphi_p(a)^{-1}$.

(2) Suppose all eigenvalues of $Dg(a)$ have modulus $\varsigma_-(a)^p<1$, and let
$\vartheta\in(\varsigma_-(a)^p,1)$. Choose a norm $\|\cdot\|$ on $\R^n$ with $\|Dg(a)\|<\vartheta$. By
Lemma~\ref{l:taylor}, applied to the coordinates of $g$,
$g(y)=a+Dg(a)(y-a)+o(|y-a|)$ for $y\in\bG$. So there is $r_0>0$ with
$\|g(y)-a\|\le\vartheta\|y-a\|$ for all $y\in\bG$ with $\|y-a\|\le r_0$, and then
$\|g_ky-a\|\le\vartheta^k\|y-a\|$ for these $y$ and all $k\ge0$. Since $G$ is open and
$a\in\bG$, this ball meets $\bG$ in an uncountable set, which lies in
$\mathcal W^s_\vartheta(a)$. The case of modulus $>1$ follows by applying this to $\varphi^{-1}$.
\end{proof}

\subsubsection*{Point-pair functionals}

\begin{proposition}\label{p:pair}
Assume (a) and (H). Let $a\in\bG$ be a fixed point of $\varphi$, let $0<\vartheta<1$, and
let $b\in\bG\setminus\{a\}$ satisfy $|\varphi_kb-a|\le C\vartheta^k$ for $k\ge0$. Let
$|M(a)|\vartheta<|\lambda|<\eta_-$. Then:
\begin{enumerate}
\item $\pi_b=\lim_kM_k(b)/M(a)^k$ exists, $\pi_b\ne0$, and
  $|M_k(b)/M(a)^k-\pi_b|\le C'\vartheta^k$;
\item $\lambda\ne M(a)$, the series
  \[
  \ell_b=\sum_{k\ge0}\lambda^{-k}\bigl(M_k(b)\delta_{\varphi_kb}-\pi_bM(a)^k\delta_a\bigr)
  +\sum_{j\ge1}\lambda^jT^{*-j}\delta_b+\frac{\lambda\pi_b}{\lambda-M(a)}\,\delta_a
  \]
  converge absolutely in $X^*$ (the first one as a series of pairs), and
  $T^*\ell_b=\lambda\ell_b$.
\end{enumerate}
\end{proposition}
\noindent Formally, $\ell_b=\sum_{k\in\Z}\lambda^{-k}T^{*k}(\delta_b-\pi_b\delta_a)$: the terms with
$k<0$ give the second series and
\[
-\pi_b\sum_{k<0}\lambda^{-k}M(a)^k\delta_a=\frac{\lambda\pi_b}{\lambda-M(a)}\,\delta_a .
\]
The single masses
in the first series are not summable, since $|\lambda|<\eta_-\le|M(a)|$.
\begin{proof}
(1) Since $\varphi_kb\to a$, $M(a)\ne0$ and $M$ is Lipschitz (Lemma~\ref{l:taylor}),
we have $|M(\varphi_ib)/M(a)-1|\le C''\vartheta^i$. So the product
$\prod_{i\ge0}M(\varphi_ib)/M(a)$ converges to some $\pi_b\ne0$ at the stated rate.

(2) Since $\delta_a$ is invariant, $|M(a)|\ge\eta_->|\lambda|$. By
Lemma~\ref{l:pairnorm} and (1), the $k$-th term of the first series has norm
at most
$|\lambda|^{-k}\bigl(|M_k(b)-\pi_bM(a)^k|+C_G|\pi_b||M(a)|^k|\varphi_kb-a|\bigr)\le C'''(|M(a)|\vartheta/|\lambda|)^k$.
By \eqref{e:back} with $\eta_--\eps>|\lambda|$, the $j$-th term of the second series has norm
at most $C_\eps(|\lambda|/(\eta_--\eps))^j$. Denote the two series by $F$ and $B$. Using
$T^*\delta_x=M(x)\delta_{\varphi x}$ and applying $T^*$ termwise,
\[
T^*F=\sum_{k\ge0}\lambda^{-k}\bigl(T^{*(k+1)}\delta_b-\pi_bM(a)^{k+1}\delta_a\bigr)=\lambda\bigl(F-\delta_b+\pi_b\delta_a\bigr),
\qquad T^*B=\lambda\delta_b+\lambda B .
\]
Hence $T^*(F+B)=\lambda(F+B)+\lambda\pi_b\delta_a$, and with $c=\lambda\pi_b/(\lambda-M(a))$ we get
$T^*\ell_b-\lambda\ell_b=\bigl(\lambda\pi_b+c(M(a)-\lambda)\bigr)\delta_a=0$.
\end{proof}

\subsubsection*{Proofs}

\begin{proof}[Proof of Theorem~\ref{t:per}]
\emph{Step 1: the case of $\mathcal A_+(a)$.} The operator $T^{-1}$ is the
weighted composition operator with $\psi=\varphi^{-1}$ and $\widetilde M=1/(M\circ\psi)$
(Remark~\ref{r:inv}), which satisfy (a) and (H). The invariant measures of
$\varphi$ and $\psi$ coincide, and $\int\log|\widetilde M|\,d\mu=-\int\log|M|\,d\mu$, so the
numbers $\eta_\mp$ for $T^{-1}$ are $\eta_\pm^{-1}$. Since $\widetilde M_p(a)=M_p(a)^{-1}$ and
$D\psi_p(a)=D\varphi_p(a)^{-1}$, the numbers $\gamma$, $\varsigma_-$, $\varsigma_+$ for $T^{-1}$ are
$\gamma(a)^{-1}$, $\varsigma_+(a)^{-1}$, $\varsigma_-(a)^{-1}$, and $a$ is $s$-admissible for $\psi$
if and only if it is $u$-admissible for $\varphi$. So $\lambda\in\mathcal A_+(a)$ if and only if
$\lambda^{-1}$ lies in the annulus $\mathcal A_-(a)$ computed for $T^{-1}$. Finally,
$T^{*-1}-\lambda^{-1}=-\lambda^{-1}T^{*-1}(T^*-\lambda)$, so
$\ker(T^{*-1}-\lambda^{-1})=\ker(T^*-\lambda)$. Hence it suffices to treat
$\lambda\in\mathcal A_-(a)$.

\emph{Step 2: eigenvectors.} Let $p$ be the least period of $a$ and $w=\lambda^p$. The
operator $T^p$ is the weighted composition operator with $\varphi_p$ and $M_p$, and
$a$ is a fixed point of $\varphi_p$. A $\varphi_p$-invariant measure $\nu$ gives the
$\varphi$-invariant measure $\bar\nu=\frac1p\sum_{i<p}(\varphi_i)_\#\nu$, and
$\int\log|M_p|\,d\nu=p\int\log|M|\,d\bar\nu$; since
$\varphi$-invariant measures are $\varphi_p$-invariant, the number $\eta_-$ for $T^p$ is
$\eta_-^p$. Now $|M_p(a)|\varsigma_-(a)^p<|w|<\eta_-^p\le|M_p(a)|$. Choose $\vartheta$ with
$\varsigma_-(a)^p<\vartheta<|w|/|M_p(a)|$. Then $\vartheta<1$, and $W=\mathcal W^s_\vartheta(a)$ is uncountable.
For $b\in W\setminus\{a\}$, Proposition~\ref{p:pair} applied to $T^p$, $a$, $b$ and $w$
gives $\ell^{(p)}_b\in X^*$ with $T^{*p}\ell^{(p)}_b=w\ell^{(p)}_b$. Put
\[
\ell_b=\sum_{i=0}^{p-1}\lambda^{-i}T^{*i}\ell^{(p)}_b .
\]
Then
$T^*\ell_b=\sum_{i=1}^{p}\lambda^{1-i}T^{*i}\ell^{(p)}_b=\lambda\ell_b-\lambda\ell^{(p)}_b+\lambda^{1-p}w\ell^{(p)}_b=\lambda\ell_b$.

\emph{Step 3: independence.} A point $b\in W\setminus\{a\}$ is not periodic, since a
periodic point whose $\varphi_p$-orbit converges to $a$ equals $a$. As
$\varphi_{i+kp}b\to\varphi_ia$, the closure of $\{\varphi_qb:q\ge1\}$ is this set together with
the orbit $O(a)$ of $a$, and it does not contain $b$. Since $W\setminus\{a\}$ is
uncountable and orbits are countable, there are $b_1,b_2,\dots\in W\setminus\{a\}$ on
pairwise distinct orbits. Fix $m$. Expanding, $\ell_{b_i}$ is an absolutely
convergent series whose terms are:
\begin{itemize}
\item pairs
  $\lambda^{-i'}T^{*i'}\bigl(w^{-k}(M_{kp}(b_i)\delta_{\varphi_{kp}b_i}-\pi_{b_i}M_p(a)^k\delta_a)\bigr)$,
  $0\le i'<p$, $k\ge0$, with masses at $\varphi_{i'+kp}b_i$ and on $O(a)$;
\item single masses $\lambda^qT^{*-q}\delta_{b_i}$ at $\varphi_{-q}b_i$, $q\ge1$, coming from
  $\lambda^{-i'}T^{*i'}w^jT^{*-pj}\delta_{b_i}$ with $q=pj-i'$; each $q\ge1$ arises from
  exactly one pair $(j,i')$;
\item masses on $O(a)$, coming from the $\delta_a$ term.
\end{itemize}
By \eqref{e:back}, choose $J$ with
$\sum_{q>J}|\lambda|^q\max_{i\le m}\|T^{*-q}\delta_{b_i}\|<1/(2m)$. Let
\[
S=O(a)\cup\bigcup_{i=1}^m\Bigl(\{b_i\}\cup\{\varphi_qb_i:q\ge1\}\cup\{\varphi_{-q}b_i:1\le q\le J\}\Bigr).
\]
Each $b_l$ has positive distance $d_l$ from $S\setminus\{b_l\}$, by the above and
because the orbits are distinct. Let $f_l$ be the restriction to $\bG$ of a
function in $C^\infty_c(\R^n)$ with $0\le f_l\le1$, $f_l(b_l)=1$ and support in
$B(b_l,d_l/2)$. Then $f_l$ vanishes on $S\setminus\{b_l\}$. Hence on $f_l$ every pair
and every mass on $O(a)$ gives $0$, except the pair with $i=l$, $i'=0$ and
$k=0$, which gives $1$. The masses with $q>J$ contribute less than $1/(2m)$ in
modulus, because $\|f_l\|_\infty\le1$. So $|\ell_{b_i}(f_l)-\delta_{il}|<1/(2m)$, the
matrix $(\ell_{b_i}(f_l))_{i,l}$ is invertible, and $\ell_{b_1},\dots,\ell_{b_m}$ are
linearly independent elements of $\ker(T^*-\lambda)$. As $m$ is arbitrary,
$\dim\ker(T^*-\lambda)=\infty$. Then $(T-\lambda)(X)$ has infinite codimension, so
$T-\lambda\notin\Phi_-$.
\end{proof}

\section{Without the condition (Per)}\label{s:noPer}

In this section we assume only (a) and (H). The set
$\per(\varphi)=\bigcup_{p\ge1}\{x:\varphi_p(x)=x\}$ is a countable union of
closed sets, so by Baire's theorem (Per) fails exactly when the interior
\[
\mathcal P=\operatorname{int}\per(\varphi)
\]
of $\per(\varphi)$ in $\bG$ is non-empty. (If $\mathcal P=\emptyset$, every closed set
$\{\varphi_p(x)=x\}$ is nowhere dense, so $\per(\varphi)$ is of first category; if
$\mathcal P\neq\emptyset$, $\per(\varphi)$ contains a non-empty open subset of the complete
metric space $\bG$.) Put $\mathcal N=\bG\setminus \mathcal P$. Throughout this section we write
$\Gamma_j(y)=M_j(y)D\varphi_j(y)^T$ ($j\in\Z$), so that
$(\LL^j\omega)(y)=\Gamma_j(y)\omega(\varphi_jy)$ and, by \eqref{e:Lk},
$\|\LL^j\|=\max_y\|\Gamma_j(y)\|$.

\subsection{What survives without any assumption on periodic points}

\begin{proposition}\label{p:free}
Assume (a) and (H). Then:
\begin{enumerate}
\item For $\lambda\notin\sap(\LL)$, in particular for $\lambda\notin\sigma(\LL)$, the operator
  $T-\lambda$ is upper semi-Fredholm; that is, $\sigma_{uF}(T)\subseteq\sap(\LL)$. If $\Omega$ is a component of $\C\setminus\sigma(\LL)$ that meets
  the resolvent set of $T$ (for instance the unbounded component, which
  contains $\{|z|>\rho_+\}$, or the component of $0$, which contains
  $\{|z|<\rho_-\}$), then $T-\lambda$ is Fredholm of index $0$ on $\Omega$, and
  $\sigma(T)\cap\Omega$ consists of isolated eigenvalues of finite algebraic
  multiplicity. Moreover $\sess(T)\setminus\sigma(\LL)$ is the union of the
  components of $\C\setminus\sigma(\LL)$ on which $\ind(T-\lambda)=-\infty$.
\item The conclusions of Theorem~\ref{t:A}(2) hold.
\item The essential spectral radius of $T$ equals $\rho_+$, and that of
  $T^{-1}$ equals $\rho_-^{-1}$. In particular $\sess(T)$ contains points of
  modulus $\rho_+$ and of modulus $\rho_-$.
\end{enumerate}
\end{proposition}

\begin{proof}
(1) The proof of Proposition~\ref{p:specL}(3) that $T-\lambda\in\Phi_+$ for
$\lambda\notin\sap(\LL)$ does not use (Per). Since $\sigma(\LL)$ lies in
$\{\rho_-\le|z|\le\rho_+\}$, the connected set $\{|z|>\rho_+\}$ lies in the
unbounded component of $\C\setminus\sigma(\LL)$, which contains points
$|z|>\|T\|$, and the disc $\{|z|<\rho_-\}$ lies in the component of $0$, where
$T$ is invertible (Remark~\ref{r:inv}). On a component meeting the resolvent
set the index is $0$ by (F4), and (F5) applies. The last assertion is proved
as Lemma~\ref{l:prelim}: on each component the index is constant, and $T-\lambda$
is Fredholm exactly when the index is finite.

(2) The proof of Theorem~\ref{t:A}(2) in Section~\ref{s:outside} uses (Per) only through
Proposition~\ref{p:specL}(3), applied to $T$ on $\{|z|>\rho_+\}$ and to $T^{-1}$ on
$\{|z|>\rho_-^{-1}\}$. Both operators satisfy (H), and by (1) the required
discreteness holds without (Per).

(3) By (1), $T-\lambda$ is Fredholm for $|\lambda|>\rho_+$, so the essential
spectral radius $r_e(T)$ is at most $\rho_+$. For the converse recall that
$r_e(T)=\lim_k\|T^k\|_e^{1/k}$, where $\|S\|_e=\inf\{\|S-K'\|:K'\text{ compact}\}$.
Fix $k\ge1$ and a point $x_0\in\bG$, and put $z_0=\varphi_k(x_0)$. Choose a unit
$a\in\C^n$ with $|\Gamma_k(x_0)a|=\|\Gamma_k(x_0)\|$. For $j\ge2$ let $h_j$ be
the restriction to $\bG$ of the function of Lemma~\ref{l:bump} with this $z_0$
and $a$, with $\eps=1/j$ and $\delta=1/j$. Then $h_j(z_0)=0$,
$\nabla h_j(z_0)=a$ and $\|h_j\|\le1+2/j$. By \eqref{e:Tk},
$\nabla(T^kh_j)(x_0)=\Gamma_k(x_0)a$, while $T^kh_j$ vanishes outside the
compact set $S_j=\varphi_{-k}(\overline B(z_0,1/(2j))\cap\bG)$, which contains $x_0$
and whose diameter tends to $0$. Take points $g_m\in G\setminus\{x_0\}$ with
$g_m\to x_0$; for each $m$, $g_m\notin S_j$ once $\operatorname{diam}S_j<|g_m-x_0|$,
so a diagonal choice gives $y_j\in G\setminus S_j$ with $y_j\to x_0$. As $S_j$ is
closed, $T^kh_j$ vanishes near $y_j$, so $\nabla(T^kh_j)(y_j)=0$. Let $K'$ be
compact. Passing to a subsequence, $K'h_j\to g$ in $X$. Hence
\[
\liminf_j\|(T^k-K')h_j\|\ \ge\ \max\bigl(|\Gamma_k(x_0)a-\nabla g(x_0)|,\ |\nabla g(x_0)|\bigr)\ \ge\ \tfrac12\|\Gamma_k(x_0)\| ,
\]
and since $\|h_j\|\to1$, $\|T^k-K'\|\ge\frac12\|\Gamma_k(x_0)\|$. Taking the
supremum over $x_0$, $\|T^k\|_e\ge\frac12\|\LL^k\|$, and therefore
$r_e(T)\ge\lim_k\|\LL^k\|^{1/k}=\rho_+$. The operator $T^{-1}$ satisfies (H) and
its vector operator is $\LL^{-1}$ (\S\ref{ss:eigper}, Step~5), so
$r_e(T^{-1})=r(\LL^{-1})=\rho_-^{-1}$. Since
$\sess(T^{-1})=\{\lambda^{-1}:\lambda\in\sess(T)\}$, the last assertion follows.
\end{proof}

\subsection{Bounded periods}
For $x\in\per(\varphi)$ let $p(x)$ be its least period. We consider the
condition
\begin{itemize}
\item[(BP)] the least periods of the points of $\mathcal P$ are bounded.
\end{itemize}
Put
\[
\Sigma_{\mathrm{per}}=\overline{\bigcup_{x\in\mathcal P}\bigl\{\lambda\in\C:\ \lambda^{p(x)}=M_{p(x)}(x)\bigr\}} ,
\]
let $E_{\mathcal N}=C(\mathcal N,\C^n)$, and let $\LL_{\mathcal N}$ be the operator induced by $\LL$ on $E_{\mathcal N}$,
\[
(\LL_{\mathcal N}\omega)(x)=M(x)D\varphi(x)^T\omega(\varphi(x))\qquad(x\in\mathcal N).
\] If $\mathcal N\ne\emptyset$,
let $\rho_\pm(\mathcal N)$ be the outer and inner spectral radii of $\LL_{\mathcal N}$; if
$\mathcal N=\emptyset$, put $\sigma(\LL_{\mathcal N})=\emptyset$.

\begin{lemma}\label{l:struct}
Assume (H) and (BP), and let $m_{\mathcal P}$ be the least common multiple of the least
periods of the points of $\mathcal P$ ($m_{\mathcal P}=1$ if $\mathcal P=\emptyset$).
\begin{enumerate}
\item $\varphi_{m_{\mathcal P}}=\mathrm{id}$ and $D\varphi_{m_{\mathcal P}}=I$ on $\overline{\mathcal P}$.
\item $\mathcal P$ and $\mathcal N$ are $\varphi$-invariant, $\mathcal N$ is closed and has no isolated
  points, and the non-periodic points are dense in $\mathcal N$. In particular $\mathcal N$ is
  the closure of the set of non-periodic points.
\item The set $\mathcal P^*$ of points of $\mathcal P$ having a neighbourhood on which $p$ is
  constant is open and dense in $\mathcal P$. If $x\in \mathcal P^*$ and $p(z)=p(x)$ for $z$ in a neighbourhood $U$
  of $x$, then $\varphi_{p(x)}=\mathrm{id}$ and $D\varphi_{p(x)}=I$ on $U$.
\end{enumerate}
\end{lemma}

\begin{proof}
(1) Every $x\in \mathcal P$ satisfies $\varphi_{m_{\mathcal P}}(x)=x$, and by continuity so does every
$x\in\overline{\mathcal P}$. The set $\mathcal P$ is open in $\bG$, so $\mathcal P\cap G$ is open in $\R^n$
and dense in $\mathcal P$. On $\mathcal P\cap G$ we have $\varphi_{m_{\mathcal P}}=\mathrm{id}$, hence
$D\varphi_{m_{\mathcal P}}=I$, and by continuity $D\varphi_{m_{\mathcal P}}=I$ on $\overline{\mathcal P}$.

(2) As $\varphi$ is a homeomorphism of $\bG$ with $\varphi(\per(\varphi))=\per(\varphi)$,
we have $\varphi(\mathcal P)=\mathcal P$ and $\varphi(\mathcal N)=\mathcal N$. If an open set $U\subseteq\bG$ met
$\mathcal N$ but contained only periodic points, then $U\subseteq \mathcal P$, which is absurd. So
the non-periodic points are dense in $\mathcal N$. If $a\in \mathcal N$ were isolated in $\mathcal N$,
then, as $\bG$ has no isolated points, $a$ would lie in $\overline{\mathcal P}$ and be
periodic by (1), while $\{a\}$ is open in $\mathcal N$ and contains no non-periodic
point, a contradiction. Since $\mathcal N$ is closed and contains all non-periodic
points, it is their closure.

(3) The set $\{x\in \mathcal P:p(x)\le r\}=\mathcal P\cap\bigcup_{s\le r}\{\varphi_s(x)=x\}$ is
relatively closed, so $p$ is lower semicontinuous on $\mathcal P$. Given a non-empty
open $U\subseteq \mathcal P$, let $r=\max_Up$, which exists by (BP). Then
$\{x\in U:p(x)=r\}=\{x\in U:p(x)>r-1\}$ is open and non-empty, and lies in
$\mathcal P^*$. The last assertion is proved as (1).
\end{proof}

\begin{lemma}\label{l:finord}
Let $S$ be an $n\times n$ matrix with $S^s=I$ for some $s\ge1$ and
$\|S^j\|\le C_0$ for all $j\ge0$. If $\dist(z,\sigma(S))\ge c_0>0$, then
\[
\|(z-S)^{-1}\|\le C_0\,n\,2^n(1+|z|)^{n}\max(1,c_0^{-n}).
\]
\end{lemma}

\begin{proof}
Since $t^s-1$ has simple roots, $S$ is diagonalizable, and its minimal
polynomial is $m(t)=\prod_{\zeta\in\sigma(S)}(t-\zeta)=\sum_{i=0}^da_it^i$ with
$d\le n$ and $|a_i|\le\binom di$, because $|\zeta|=1$. As $m(S)=0$,
\[
(z-S)\sum_{i=1}^da_i\sum_{l=0}^{i-1}z^{i-1-l}S^l=m(z)-m(S)=m(z),
\]
and $|m(z)|\ge c_0^d$. The bound follows.
\end{proof}

\begin{theorem}\label{t:noPer}
Assume (a), (H) and (BP). Then:
\begin{enumerate}
\item $\sigma(\LL)=\sigma(\LL_{\mathcal N})\cup\Sigma_{\mathrm{per}}$.
\item $\sigma(\LL_{\mathcal N})$ is rotation invariant; if $\mathcal N\neq\emptyset$, it contains the
  circles $|z|=\rho_\pm(\mathcal N)$.
\item $\Sigma_{\mathrm{per}}\cup\sap(\LL_{\mathcal N})\subseteq\sigma_{uF}(T)$ and
  $\sigma(\LL_{\mathcal N})\setminus\sap(\LL_{\mathcal N})\subseteq\sigma_{lF}(T)$. In particular
  $\sigma(\LL)\subseteq\sess(T)$.
\item $T-\lambda\in\Phi_+$ for $\lambda\notin\sigma(\LL)$, and $\sess(T)$ is the
  union of $\sigma(\LL)$ and those components of $\C\setminus\sigma(\LL)$ on which
  $\ind(T-\lambda)=-\infty$; these components are bounded and do not contain
  $0$.
\end{enumerate}
\end{theorem}

If $\mathcal P=\emptyset$, then $\mathcal N=\bG$ and Theorem~\ref{t:noPer} reduces to Proposition~\ref{p:specL}. If $\mathcal P=\bG$, then $\sigma(\LL)=\Sigma_{\mathrm{per}}$, which in general
is not rotation invariant (Example~\ref{ex:rot}).

\begin{proof}
\emph{Step 1: the set $\mathcal N$.} By Lemma~\ref{l:struct}(2), $\mathcal N$ is a compact
invariant set without isolated points in which the non-periodic points are
dense; moreover $\LL_{\mathcal N}$ is invertible because $\varphi(\mathcal N)=\mathcal N$. The proofs of
Lemma~\ref{l:loc} and Proposition~\ref{p:rot} use only these properties of
$\bG$ and the continuity of $M$ and $D\varphi$. In particular, the step
``this neighbourhood contains a non-periodic point outside the finite set''
uses that $\mathcal N$ has no isolated points: a non-empty relatively open subset of
$\mathcal N$ minus a finite set is still non-empty and relatively open. They
therefore apply to $\LL_{\mathcal N}$, with all points chosen in $\mathcal N$, and give (2). The
proofs of Propositions~\ref{p:P} and~\ref{p:Q} use Lemma~\ref{l:loc} only
through the points and vectors it provides; the bump functions and the
point masses are then built in $\bG$, and the required estimates near these
points hold on $\bG$ by continuity of $A_k$ and $B_k$ on $\bG$. For a measure $\nu$ on $\mathcal N$ we have
$\LL^*\nu=\LL_{\mathcal N}^*\nu$. Hence these proofs, with Lemma~\ref{l:loc} applied to
$\LL_{\mathcal N}$, give $\sap(\LL_{\mathcal N})\subseteq\sigma_{uF}(T)$ and
$\sigma(\LL_{\mathcal N})\setminus\sap(\LL_{\mathcal N})\subseteq\sigma_{lF}(T)$.

\emph{Step 2: $\Sigma_{\mathrm{per}}\subseteq\sigma_{uF}(T)$.} First, $\Sigma_{\mathrm{per}}$ is the
closure of the same union taken over $\mathcal P^*$ only. Indeed, if $x\in \mathcal P$, then by
Lemma~\ref{l:struct}(3) there are $z_k\in \mathcal P^*$ with $z_k\to x$ and, after
passing to a subsequence, $p(z_k)=r$ for all $k$. Then $\varphi_r(x)=x$, so
$p(x)$ divides $r$, and if $\lambda^{p(x)}=M_{p(x)}(x)$, then
$\lambda^r=M_r(x)=\lim_kM_r(z_k)$; so $\lambda$ is a limit of points $\lambda_k$ with
$\lambda_k^r=M_r(z_k)$.

Since $\sigma_{uF}(T)$ is closed, it suffices to take $x\in \mathcal P^*$, $p=p(x)$ and
$\lambda^p=M_p(x)$. Choose an open neighbourhood $U$ of $x$ in $\bG$ on which
$p$ is constant and such that $\varphi_j(U)\cap U=\emptyset$ for $0<j<p$. By
Lemma~\ref{l:struct}(3), $\varphi_p=\mathrm{id}$ on $U$; as $\varphi_p$ is a
bijection of $\bG$, it maps $\bG\setminus U$ onto itself. For small $\delta>0$
let $h_\delta$ be the restriction to $\bG$ of the function of
Lemma~\ref{l:bump} with $z_0=x$, a unit vector $a$, $\eps=\delta$, and with
$\overline B(x,\delta/2)\cap\bG\subseteq U$, and put
$f_\delta=\sum_{j=0}^{p-1}\lambda^{-j}T^jh_\delta$. Then $T^ph_\delta=M_ph_\delta$, so
\[
(T-\lambda)f_\delta=\lambda^{1-p}(M_p-\lambda^p)h_\delta .
\]
By Lemma~\ref{l:taylor}, $|M_p-\lambda^p|\le C_G\|\nabla M_p\|_\infty\delta$ on the
support of $h_\delta$; together with $\|h_\delta\|_\infty\le\delta/2$ and
$\|\nabla h_\delta\|_\infty\le1+2\delta$ this gives $\|(T-\lambda)f_\delta\|\le C\delta$
and $\|f_\delta\|_\infty\le C\delta$. For $0<j<p$ the support of $T^jh_\delta$ is a
compact subset of $\varphi_{-j}(U)$, which does not meet $U$, so
$\nabla f_\delta(x)=a$ and $\|f_\delta\|\ge1$. If $T-\lambda\in\Phi_+$, then by (F2)
the bounded sequence $(f_{1/k})$ would have a convergent subsequence. Its limit
$g$ would satisfy $\|g\|_\infty=0$ and $\|g\|\ge1$, which is impossible.

\emph{Step 3: $\sigma(\LL_{\mathcal P})\subseteq\Sigma_{\mathrm{per}}$}, where $E_{\mathcal P}=\{\omega\in E:\omega=0\text{ on }\mathcal N\}$
is $\LL$-invariant and $\LL_{\mathcal P}=\LL|_{E_{\mathcal P}}$. Let $\lambda\notin\Sigma_{\mathrm{per}}$ and
$d_\lambda=\dist(\lambda,\Sigma_{\mathrm{per}})$.

(i) \emph{Let $y\in \mathcal P$ and $p=p(y)$. Every $\mu$ with $\mu^p\in\sigma(\Gamma_p(y))$
lies in $\Sigma_{\mathrm{per}}$.} The eigenvalues of $\Gamma_p(y)$ are $M_p(y)\zeta$,
$\zeta\in\sigma(D\varphi_p(y))$. Take $z_k\in \mathcal P^*$ with $z_k\to y$ and $p(z_k)=r$ for
all $k$. By Lemma~\ref{l:struct}(3), $D\varphi_r(z_k)=I$, hence $D\varphi_r(y)=I$;
also $\varphi_r(y)=y$, so $p$ divides $r$ and
$D\varphi_r(y)=D\varphi_p(y)^{r/p}$. Hence $\zeta^{r/p}=1$, and $\mu^p=M_p(y)\zeta$
implies $\mu^r=M_r(y)$. As in Step~2, $\mu$ is a limit of points $\mu_k$ with
$\mu_k^r=M_r(z_k)$, and $\mu_k\in\Sigma_{\mathrm{per}}$ because $p(z_k)=r$.

Consequently, for every eigenvalue $\beta$ of $\Gamma_p(y)$,
$|\lambda^p-\beta|=\prod_{\mu^p=\beta}|\lambda-\mu|\ge d_\lambda^p$.

(ii) \emph{A uniform bound.} Let $y\in \mathcal P$, $p=p(y)$ and $S=D\varphi_p(y)^T$. By
the chain rule and Lemma~\ref{l:struct}(1), $S^j=D\varphi_{jp}(y)^T$,
$S^{m_{\mathcal P}/p}=I$ and $\|S^j\|\le C_0:=\max_{0\le i<m_{\mathcal P}}\|D\varphi_i\|_\infty$. With
$z=\lambda^p/M_p(y)$ we have $\Gamma_p(y)-\lambda^p=M_p(y)(S-z)$, and by (i)
$\dist(z,\sigma(S))\ge d_\lambda^p/\|M\|_\infty^p$, while
$|z|\le|\lambda|^p/(\min_{\bG}|M|)^p$. Since $p\le m_{\mathcal P}$, Lemma~\ref{l:finord}
gives a constant $C_1$, independent of $y$, with
$\|(\Gamma_{p(y)}(y)-\lambda^{p(y)})^{-1}\|\le C_1$ for all $y\in \mathcal P$.

(iii) \emph{Solving $(\LL-\lambda)\omega=\tau$.} Let $\tau\in E_{\mathcal P}$. For $y\in \mathcal P$
with $p=p(y)$ put
\[
\omega(y)=(\Gamma_p(y)-\lambda^p)^{-1}\sum_{j=0}^{p-1}\lambda^{p-1-j}\Gamma_j(y)\tau(\varphi_jy),
\]
and $\omega=0$ on $\mathcal N$. Then $|\omega(y)|\le C_2\max_{0\le j<m_{\mathcal P}}|\tau(\varphi_jy)|$.
Let $O$ be the orbit of $y$ and $\LL_O$ the operator induced by $\LL$ on
$\C^n$-valued functions on $O$. Then $\LL_O^p$ acts at $\varphi_iy$ as
$\Gamma_p(\varphi_iy)$, which is similar to $\Gamma_p(y)$ via $\Gamma_i(y)$.
Hence $\LL_O-\lambda$ is invertible, with inverse
$(\LL_O^p-\lambda^p)^{-1}\sum_{j<p}\lambda^{p-1-j}\LL_O^j$, and evaluating at
$y$ we see that $\omega|_O=(\LL_O-\lambda)^{-1}(\tau|_O)$. So $(\LL-\lambda)\omega=\tau$
pointwise on $\mathcal P$, and trivially on $\mathcal N$. Conversely, any solution in $E_{\mathcal P}$
coincides with $\omega$ on each orbit, so $\LL_{\mathcal P}-\lambda$ is injective.

(iv) \emph{Continuity.} At points of $\mathcal N$: if $y\to a\in \mathcal N$, then
$\varphi_jy\to\varphi_ja\in \mathcal N$ and $\omega(y)\to0$. At $y\in \mathcal P$: let $y_k\to y$; since $\mathcal P$ is
open in $\bG$, $y_k\in \mathcal P$ for large $k$. Passing to a subsequence, $p(y_k)=r$ for all $k$ and
$\omega(\varphi_jy_k)\to w_j$ for $0\le j<r$. Extending $r$-periodically, the
sequence $(w_j)$ solves
$\Gamma_1(\varphi_jy)w_{j+1}-\lambda w_j=\tau(\varphi_jy)$, and so does the
$r$-periodic sequence $(\omega(\varphi_jy))$, since $p(y)$ divides $r$. The
difference $w'$ satisfies $w'_0=\lambda^{-r}\Gamma_r(y)w'_0$. The eigenvalues of
$\Gamma_r(y)$ are limits of eigenvalues $\beta_k$ of
$\Gamma_r(y_k)=\Gamma_{p(y_k)}(y_k)$, and $|\lambda^r-\beta_k|\ge d_\lambda^r$ by (i).
Hence $\lambda^r\notin\sigma(\Gamma_r(y))$, so $w'_0=0$ and $w_0=\omega(y)$. Every
subsequence of $(y_k)$ thus has a further subsequence along which
$\omega(y_k)\to\omega(y)$, so $\omega$ is continuous, $\omega\in E_{\mathcal P}$, and $\LL_{\mathcal P}-\lambda$ is bijective.

\emph{Step 4: proof of (1), (3) and (4).} Restriction to $\mathcal N$ maps $E$ onto
$E_{\mathcal N}$ (Tietze) with kernel $E_{\mathcal P}$, and the operator induced by $\LL$ on $E/E_{\mathcal P}$ is
$\LL_{\mathcal N}$. For an invariant subspace the standard relations
\[
\sigma(\LL)\subseteq\sigma(\LL_{\mathcal P})\cup\sigma(\LL_{\mathcal N}),\qquad
\sigma(\LL_{\mathcal N})\subseteq\sigma(\LL)\cup\sigma(\LL_{\mathcal P})
\]
hold (the first by the usual block-triangular argument; for the second, if
$\lambda\notin\sigma(\LL)\cup\sigma(\LL_{\mathcal P})$, then $(\LL-\lambda)^{-1}E_{\mathcal P}=E_{\mathcal P}$ because
$\LL_{\mathcal P}-\lambda$ maps $E_{\mathcal P}$ onto $E_{\mathcal P}$, and $(\LL-\lambda)^{-1}$ induces the inverse of
$\LL_{\mathcal N}-\lambda$). By Steps~3 and~2 and
Proposition~\ref{p:free}(1),
$\sigma(\LL_{\mathcal P})\subseteq\Sigma_{\mathrm{per}}\subseteq\sigma_{uF}(T)\subseteq\sigma(\LL)$. Hence
$\sigma(\LL_{\mathcal N})\subseteq\sigma(\LL)$ and
$\sigma(\LL)\subseteq\Sigma_{\mathrm{per}}\cup\sigma(\LL_{\mathcal N})\subseteq\sigma(\LL)$, which is (1).
Part (3) follows from Steps~1 and~2, and part (4) from
Proposition~\ref{p:free}(1).
\end{proof}

\begin{example}[a rotation of the disc]\label{ex:rot}
Let $G$ be the unit disc in $\R^2$, let $p\ge1$ and let $\varphi$ be the
rotation by $2\pi/p$. Let $M\in C^{(1)}(\bG)$ be positive, and put
$[a,b]=M_p(\bG)\subset(0,\infty)$. The centre is fixed and all other points have
least period $p$, so $\mathcal P=\bG$, $\mathcal N=\emptyset$ and (BP) holds. Since $M_p(\bG\setminus\{0\})$
is dense in $M_p(\bG)$,
\[
\Sigma_{\mathrm{per}}=\{\lambda:\lambda^p\in[a,b]\}=\bigcup_{\zeta^p=1}\zeta\,[a^{1/p},b^{1/p}] ,
\]
a union of $p$ radial segments. By Theorem~\ref{t:noPer}, $\Sigma_{\mathrm{per}}=\sigma(\LL)\subseteq\sess(T)$.
On the other hand, $T^p$ is multiplication by $M_p$, so $\sigma(T^p)=[a,b]$ by
Remark~\ref{r:inv}, and $\sigma(T)\subseteq\Sigma_{\mathrm{per}}$ by the spectral mapping
theorem. Hence $\sigma(T)=\sess(T)=\Sigma_{\mathrm{per}}$. This set has empty interior, so
$\partial\sess(T)=\sess(T)\subseteq\sigma_{sF}(T)$, and all six essential spectra
of \S\ref{ss:ess} coincide with $\Sigma_{\mathrm{per}}$. It is not rotation invariant
(for $p=1$ this is the example of Remark~\ref{r:noPer}).
\end{example}

\section{Higher derivatives}\label{s:Cm}

In this section we extend Theorems~\ref{t:A}(1),(3) and~\ref{t:SF} to the spaces
$C^{(m)}(\bG)$, $m\ge1$. Let $\mathcal S_m$ be the space of symmetric complex-valued
$m$-linear forms on $\R^n$, with the norm
\[
\|\omega\|=\sup\{|\omega[v_1,\dots,v_m]|:\ v_i\in\R^n,\ |v_i|\le1\}.
\]
For $m=1$ this norm is equivalent to, but not equal to, the Hermitian norm used
above; spectra and radii are unaffected. Let $X_m=C^{(m)}(\bG)$ be the space of
$f\in C^m(G)$ whose partial derivatives of order $\le m$ extend continuously to
$\bG$, with the norm $\|f\|_m=\max_{0\le j\le m}\|D^jf\|_\infty$, where $D^jf(x)\in\mathcal S_j$. Put
$E_m=C(\bG,\mathcal S_m)$.

\smallskip\noindent\textbf{(H$_m$)} $\varphi$ is a $C^m$-diffeomorphism of $\bG$ onto itself
($\varphi$ and $\varphi^{-1}$ have coordinates in $X_m$), and $M\in X_m$ has no zeros.

\smallskip\noindent Then $T$ is invertible on $X_m$, with $T^{-1}f=\widetilde M\cdot(f\circ\psi)$, $\widetilde M=1/(M\circ\psi)\in X_m$
(Lemma~\ref{l:int-m} below). Define $\LL_m$ on $E_m$ by
\[
(\LL_m\omega)(x)[v_1,\dots,v_m]=M(x)\,\omega(\varphi x)[D\varphi(x)v_1,\dots,D\varphi(x)v_m].
\]
For $m=1$ this is $\LL$. As in \eqref{e:Lk}, we have
$(\LL_m^k\omega)(x)=M_k(x)\,\omega(\varphi_kx)\circ D\varphi_k(x)^{\otimes m}$ for $k\in\Z$, and
$\|\LL_m^k\|=\max_x|M_k(x)|\,\|D\varphi_k(x)\|^m$. For the lower bound, use the constant
fields $\ip{\cdot}{u}^{\otimes m}$ with real $u$; for real $A$,
$\sup_{|v|\le1}|\ip{Av}u|^m=|A^Tu|^m$. Let $\rho^{(m)}_+=r(\LL_m)$ and
$\rho^{(m)}_-=r(\LL_m^{-1})^{-1}$. Since $\|(D\varphi_k^{-1})^{\otimes m}\|=\mathfrak m(D\varphi_k)^{-m}$, the
argument for \eqref{e:radii} gives
\[
\log\rho_+^{(m)}=\sup_\mu\Bigl(\int\log|M|\,d\mu+m\chi_1(\mu)\Bigr),\qquad
\log\rho_-^{(m)}=\inf_\mu\Bigl(\int\log|M|\,d\mu+m\chi_n(\mu)\Bigr).
\]

\begin{theorem}\label{t:Cm}
Assume (a), (H$_m$) and (Per). Then Theorem~\ref{t:A}(1),(3), Theorem~\ref{t:SF} and
Propositions~\ref{p:specL}, \ref{p:conn} and~\ref{p:ncomp} hold for $T$ on $X_m$, with $\LL_m$, $E_m$
and $\rho_\pm^{(m)}$ in place of $\LL$, $E$ and $\rho_\pm$, and with $n$ replaced by
$\dim\mathcal S_m=\binom{n+m-1}m$ in Proposition~\ref{p:ncomp}. In particular,
$\sess(T)=\sigma_w(T)=\sigma_b(T)=\{\rho_-^{(m)}\le|z|\le\rho_+^{(m)}\}$, $\sigma_{uF}(T)=\sap(\LL_m)$,
and outside this annulus $\sigma(T)$ consists of isolated eigenvalues of finite
algebraic multiplicity. Theorem~\ref{t:per} also holds in $X_m$ (see the end of this section). (Theorems~\ref{t:ns} and~\ref{t:noPer}
are not considered for $m\ge2$.)
\end{theorem}

Outside the annulus, periodic points contribute more eigenvalues than in
Theorem~\ref{t:A}(2).

\begin{proposition}\label{p:jets}
Assume (H$_m$). Let $x$ be a periodic point of least period $p$, and let
$e_1,\dots,e_n$ be the eigenvalues of $D\varphi_p(x)$, repeated according to
multiplicity. If $\lambda^p=M_p(x)e_{i_1}\cdots e_{i_j}$ for some $0\le j\le m$ and some
$i_1\le\dots\le i_j$, then $\lambda$ is an eigenvalue of $T^*$. For $j=m$, $\lambda\in\sigma(\LL_m)$.
\end{proposition}

\begin{example}
Let $n=1$, $m=2$, and let $\varphi$ be an increasing $C^2$-diffeomorphism of $[0,1]$
with $\varphi(x)>x$ on $(0,1)$, $\varphi'(0)=2$ and $\varphi'(1)=1/2$. Let $M\in C^{(2)}[0,1]$ be
positive with $M(0)=1$ and $M(1)=100$. Then $\rho_-^{(2)}=4$ and $\rho_+^{(2)}=25$. Since
$(Tf)'(1)=M'(1)f(1)+50f'(1)$, the functional $f\mapsto f'(1)-\frac{M'(1)}{50}f(1)$ is an
eigenvector of $T^*$ with eigenvalue $50=M(1)\varphi'(1)$, which lies outside the
annulus but is not a value $M_p(x)$. Similarly, $2=M(0)\varphi'(0)$ is an eigenvalue of
$T^*$ inside the hole of the annulus.
\end{example}

\subsection{Auxiliary lemmas}
The proofs of Sections~\ref{s:L}, \ref{s:Fred} and~\ref{s:gaps} use Lemmas~\ref{l:taylor}, \ref{l:bump},
\ref{l:realize} and formula~\eqref{e:intertwine}. Their $m$-th order versions
are as follows.

\begin{lemma}\label{l:taylor-m}
For $f\in X_m$ and $0\le j<m$, the form $D^jf$ is Lipschitz on $\bG$ with constant
$C_G\|D^{j+1}f\|_\infty$. The closed unit ball of $X_m$ is relatively compact in
$C^{(m-1)}(\bG)$, and $X_m$ consists of the restrictions to $\bG$ of functions in
$C^m(\R^n)$.
\end{lemma}
\begin{proof}
For real unit vectors $v_1,\dots,v_j$, integrate
\[
\tfrac d{dt}D^jf(\gamma(t))[v_1,\dots,v_j]=D^{j+1}f(\gamma(t))[\gamma'(t),v_1,\dots,v_j]
\]
along a path $\gamma$ of length
$\le C_G|x-y|$ (first in $G$, then by continuity); this gives the Lipschitz
constant. Then apply Arzel\`a--Ascoli to $D^jf$, $j\le m-1$. For the last claim, we show by induction on $k$ that
$D^{m-k}f(y)-\sum_{i\le k}D^{m-k+i}f(x)[(y-x)^{i}]/i!=o(|y-x|^k)$ uniformly. For
$k=1$ this is Lemma~\ref{l:taylor} applied to $D^{m-1}f$. For the induction step
let $R_j(x,y)=D^jf(y)-\sum_{i\le m-j}D^{j+i}f(x)[(y-x)^i]/i!$. For a path $\gamma$ from
$x$ to $y$ of length $\le C_G|x-y|$,
\[
\tfrac d{dt}R_j(x,\gamma(t))=R_{j+1}(x,\gamma(t))[\gamma'(t),\cdot,\dots,\cdot],
\]
and $|\gamma(t)-x|\le C_G|y-x|$. Since $R_j(x,x)=0$, integrating the estimate
$R_{j+1}=o(|\cdot-x|^k)$ gives $R_j(x,y)=o(|y-x|^{k+1})$, uniformly. So
$(D^jf)_{j\le m}$ is a Whitney jet of order $m$ on $\bG$, and Whitney's extension
theorem \cite{Wh} applies.
\end{proof}

\begin{lemma}\label{l:int-m}
For $f\in X_m$ and $k\in\Z$, we have $T^kf\in X_m$ and
$D^m(T^kf)=\LL_m^k(D^mf)+K_{m,k}f$, where $K_{m,k}:X_m\to E_m$ is compact. More
precisely, $K_{m,k}f$ is a finite sum of terms $c(x)\cdot(D^jf)(\varphi_kx)[\cdot]$ with
$j<m$ and with coefficients continuous on $\bG$.
\end{lemma}
\begin{proof}
We have $M_k\in X_m$ for all $k\in\Z$ (note that $1/M\in X_m$), and $\varphi_k$ is of
class $C^m$. Apply the Leibniz rule and Fa\`a di Bruno's formula to $C^m$
extensions to $\R^n$ (Lemma~\ref{l:taylor-m}). The only term containing $D^mf$
is $M_k\cdot(D^mf)(\varphi_k x)\circ D\varphi_k(x)^{\otimes m}$. The other terms factor through
$f\mapsto(D^jf\circ\varphi_k)_{j<m}$, which is compact into $\bigoplus_{j<m}C(\bG,\mathcal S_j)$ by
Lemma~\ref{l:taylor-m}.
\end{proof}

\begin{lemma}\label{l:bump-m}
Let $z_0\in\R^n$, $\omega\in\mathcal S_m$, $0<\eps<1$ and $0<\delta<1$. There are
$h\in C^\infty_c(\R^n)$ with $\supp h\subseteq\overline B(z_0,\delta/2)$ and a function $0\le\chi\le1$
such that:
\begin{itemize}
\item $D^mh(z_0)=\omega$;
\item $\|D^jh\|_\infty\le C\delta^{m-j}\|\omega\|$ for $j<m$;
\item $\|D^mh(z)-\chi(z)\omega\|\le C\eps\|\omega\|$ for all $z$.
\end{itemize}
Here $C$ depends only on $n$ and $m$.
\end{lemma}
\begin{proof}
Let $g(y)=\omega[y,\dots,y]/m!$, so that $D^mg\equiv\omega$ and
$\|D^{m-i}g(y)\|\le C|y|^i\|\omega\|$. With $\chi_0$ from the proof of Lemma~\ref{l:bump}, put
$\chi(z)=\chi_0(|z-z_0|)$ and $h(z)=g(z-z_0)\chi(z)$. Since $\chi_0(t)=\beta(\eps\log(t/\delta_1))$,
induction gives $|t^i\chi_0^{(i)}(t)|\le C_i\eps$ for $i\ge1$, hence
$\|D^i\chi(z)\|\le C\eps|z-z_0|^{-i}$. By the Leibniz rule, $D^mh-\chi\omega$ is a sum of
symmetrized products of $D^{m-i}g$ and $D^i\chi$, $1\le i\le m$, each bounded by
$C\eps\|\omega\|$. The bounds for $j<m$ follow from $|z-z_0|\le\delta/2$ on the support.
\end{proof}

\noindent In Proposition~\ref{p:P}, $\eps_N$ is then taken to be $R^{-N-1}/(CN)$.

\begin{lemma}\label{l:realize-m}
Let $z_1,\dots,z_J\in\bG$ be distinct, $a_j\in\mathcal S_m^*$, and
$\ell(f)=\sum_ja_j(D^mf(z_j))$. Then $\|\ell\|_{X_m^*}=\sum_j\|a_j\|$.
\end{lemma}
\begin{proof}
Choose $\omega_j\in\mathcal S_m$ with $\|\omega_j\|=1$ and $a_j(\omega_j)=\|a_j\|$. Apply
Lemma~\ref{l:bump-m} at $z_j$ to $\omega_j/(1+C\eps)$, with $\delta$ so small that the
balls are disjoint and $C\delta\le1$, and sum the restrictions to $\bG$.
\end{proof}

\subsection{Proof of Theorem~\ref{t:Cm}}
Throughout Sections~\ref{s:L}, \ref{s:Fred} and~\ref{s:gaps}, replace:
\begin{itemize}
\item $\nabla$ by $D^m$, $E$ by $E_m$, $\LL$ by $\LL_m$, and $K$ by $K_{m,1}$;
\item $A_k(y)$ by the map $\omega\mapsto M_k(\varphi_{-k}y)\,\omega\circ D\varphi_k(\varphi_{-k}y)^{\otimes m}$ of $\mathcal S_m$, and
  $B_k(x)$ by the adjoint of $A_k(\varphi_kx)$;
\item $E^*$ by the space of $\mathcal S_m^*$-valued measures, with the total variation
  taken with respect to the dual norm of $\mathcal S_m$, and the unit vectors $\xi$, $v$ of
  Lemma~\ref{l:loc} by unit elements of $\mathcal S_m$, $\mathcal S_m^*$;
\item Lemmas~\ref{l:taylor}, \ref{l:bump}, \ref{l:realize} and \eqref{e:intertwine}
  by Lemmas~\ref{l:taylor-m}--\ref{l:realize-m}.
\end{itemize}
We check the steps where something changes.
\begin{enumerate}
\item Lemma~\ref{l:loc} and Proposition~\ref{p:rot} use only that $\LL_m$ is a
  weighted shift on a trivial vector bundle over a map with dense
  non-periodic points.
\item In Proposition~\ref{p:P}, $D^mf_N=\omega_N+e_N$. By Lemma~\ref{l:int-m}, $e_N$ is a
  combination of terms $D^jh\circ\varphi_k$ with $j<m$. So $\|e_N\|$ and
  $\max_{j<m}\|D^jf_N\|_\infty$ are $\le C'_N\delta$ (for $j<m$ use the same Fa\`a di Bruno expansion).
  When $\delta$ is chosen, $\|\nabla M\|_\infty$ is replaced by the norm of $K_{m,1}$ on
  $C^{(m-1)}(\bG)$, and $\|(T-\lambda)f_N\|_{C^{(m-1)}}\le C\|f_N\|_{C^{(m-1)}}$, since $D^j(Tf)$ involves only
  $D^if$ with $i\le j$. The final argument is unchanged, with $\|g\|_{C^{(m-1)}}$ in place
  of $\|g\|_\infty$.
\item In Proposition~\ref{p:Q}, put $\ell_N(f)=\nu_N(D^mf)$ and use
  Lemma~\ref{l:realize-m}.
\item In Proposition~\ref{p:specL}(3), the compact operator is
  \[
  Jf=(f,Df,\dots,D^{m-1}f,CK_{m,1}f).
  \]
  Lemma~\ref{l:prelim} and the proofs of
  Theorems~\ref{t:A}(1),(3) and~\ref{t:SF} use only (F1)--(F5), Proposition~\ref{p:specL} and
  Proposition~\ref{p:gaps}, which is treated in item~(6).
\item In Proposition~\ref{p:conn}, if $D\varphi=sO$ with $O$ orthogonal, then
  $\|\omega\circ D\varphi_k^{\otimes m}\|=s_k^m\|\omega\|$ for all $\omega\in\mathcal S_m$, since $O^{\otimes m}$ preserves the
  norm of $\mathcal S_m$. The proof of Proposition~\ref{p:ncomp} is unchanged.
\item In \S\ref{ss:gaps}:
  \begin{itemize}
  \item $P(x)$ is a projection on $\mathcal S_m$ of constant rank $d$ with
    $1\le d<\dim\mathcal S_m$.
  \item Fix unit vectors $v_2,\dots,v_m$ and use
    \[
    \mu_\eps(\omega)=\frac1{|\mathfrak c|}\int_0^1\omega(x_0+\eps\mathfrak c(t))[\mathfrak c'(t),v_2,\dots,v_m]\,dt .
    \]
    It annihilates $D^mX_m$, because $D^mf[\cdot,v_2,\dots,v_m]$ is the gradient of
    the function $D^{m-1}f[v_2,\dots,v_m]\in C^1(G)$.
  \item Put $f_\eps(x)=\eps^mh((x-x_0)/\eps)$. Then $D^mf_\eps=(D^mh)((x-x_0)/\eps)$ and
    $\|D^jf_\eps\|_\infty=\eps^{m-j}\|D^jh\|_\infty$.
  \item Lemma~\ref{l:alg} is replaced by Lemma~\ref{l:alg-m} below. (For $n=1$
    there are no gaps.)
  \end{itemize}
\end{enumerate}

\begin{lemma}\label{l:alg-m}
Let $n\ge2$, and let $P_0$ be a linear map of $\mathcal S_m$ that is not a multiple of the
identity. Then there are a real symmetric $(m+1)$-linear form $S$, real unit vectors
$v_2,\dots,v_m$ and the unit square $Q$ centred at $0$ in a coordinate plane such that the integral of the
$1$-form $y\mapsto(P_0S[y,\cdot,\dots,\cdot])[\,dy,v_2,\dots,v_m]$ over $\partial Q$ is non-zero.
\end{lemma}
\noindent Taking $h(y)=cS[y,\dots,y]\chi(y)$, with $\chi=1$ on $B(0,2)$ and $c>0$ small, we
have $D^mh(y)=c(m+1)!\,S[y,\cdot,\dots,\cdot]$ on $B(0,2)$. This is what \S\ref{ss:gaps} needs.
\begin{proof}
Put $\widehat S(y,v_1,\dots,v_m)=(P_0S[y,\cdot,\dots,\cdot])[v_1,\dots,v_m]$. The $1$-form has linear
coefficients, so by Green's theorem all such integrals vanish iff $\widehat S$ is
symmetric in its first two arguments. Since $\widehat S$ is symmetric in its last $m$
arguments, it would then be symmetric. We show that this cannot hold for all
$S$.

Take $S=u^{m+1}$ for a unit vector $u$. Then $\widehat S=u\otimes P_0(u^m)$. In an
orthonormal basis with $e_1=u$, $\widehat S$ vanishes unless its first index is $1$; if
it is symmetric, it vanishes unless all indices are $1$. So $P_0(u^m)=c(u)u^m$ for
all $u\ne0$.

Let $u,u'$ be linearly independent. The forms $u^{m-k}u'^k$, $0\le k\le m$, are
linearly independent, and
\[
P_0((u+tu')^m)=c(u+tu')\sum_k\binom mkt^ku^{m-k}u'^k .
\]
Apply linear functionals $\theta,\theta'$ on $\mathcal S_m$ that vanish on $u^{m-k}u'^k$ for
$0<k\le m$, resp.\ $0\le k<m$, with $\theta(u^m)=\theta'(u'^m)=1$. Since the left side is a
polynomial in $t$ of degree $\le m$ with values in $\mathcal S_m$, this shows that
$c(u+tu')$ and $c(u+tu')t^m$ are polynomials of degree $\le m$. So $c(u+tu')$ is
constant in $t$. Since $c(sw)=c(w)$ for real $s\ne0$, we get
$c(u)=c(u+tu')=c(u'+t^{-1}u)=c(u')$, the last step by the same argument with $u,u'$
exchanged. Hence $c$ is constant, and since the powers $u^m$
span $\mathcal S_m$, $P_0$ is scalar.
\end{proof}

\begin{proof}[Proof of Proposition~\ref{p:jets}]
Let $J_x$ be the finite-dimensional space of $m$-jets at $x$, and let
$\pi_x:X_m\to J_x$ be the (continuous, surjective) jet map. Since $\varphi_p(x)=x$, $T^p$
induces a linear map $\mathcal T$ of $J_x$. It preserves the filtration by order of
vanishing, and on the graded piece of order $j$ it acts on homogeneous
polynomials of degree $j$ by $P\mapsto M_p(x)\,P\circ D\varphi_p(x)$, whose eigenvalues are the
numbers $M_p(x)e_{i_1}\cdots e_{i_j}$. Let $w=\lambda^p$ be one of them, and let $\theta$ be an
eigenvector of $\mathcal T^*$ for $w$. Then $\ell_0=\theta\circ\pi_x$ satisfies $T^{*p}\ell_0=w\ell_0$, and
$\ell=\sum_{i<p}\lambda^{-i}T^{*i}\ell_0\neq0$ satisfies $T^*\ell=\lambda\ell$; its summands are supported at
the distinct points $\varphi_i(x)$.

For $j=m$, let $a\in\mathcal S_m^*$ be an eigenvector, for $w$, of the adjoint of
$\omega\mapsto M_p(x)\,\omega\circ D\varphi_p(x)^{\otimes m}$. Then $\nu=a\delta_x$ satisfies $\LL_m^{*p}\nu=w\nu$, and
$\sum_{i<p}\lambda^{-i}\LL_m^{*i}\nu$ is an eigenvector of $\LL_m^*$ for the eigenvalue $\lambda$.
\end{proof}

\begin{proof}[Proof that Theorem~\ref{t:per} holds in $X_m$]
$X_m$ embeds continuously in $X$, and $T$ commutes with the embedding, so restriction of
functionals maps $\ker(T^*_X-\lambda)$ into $\ker(T^*_{X_m}-\lambda)$. The functionals $\ell_{b_i}$ of the proof of
Theorem~\ref{t:per} stay linearly independent on $X_m$, because the test functions used there are
in $C^\infty_c$.
\end{proof}

\section{Open problems}\label{s:open}

\begin{enumerate}
\item\label{op:sF} \emph{The main open problem: the lower semi-Fredholm spectrum.}
  Describe $\sigma_{lF}(T)$, equivalently $\sigma_{sF}(T)$, under the hypotheses of Theorem~\ref{t:A}.
  By Theorems~\ref{t:SF}(1) and~\ref{t:A}(3), $\sigma_{uF}(T)=\sap(\LL)$ is rotation invariant, and by
  Theorem~\ref{t:SF}(2), $\sigma_{lF}(T)$ is the disjoint union of the rotation
  invariant set $\sess(T)\setminus\sap(\LL)$ and $\sigma_{sF}(T)$. So the problem is to determine
  the points $\lambda\in\sap(\LL)$ with $T-\lambda\in\Phi_-\setminus\Phi_+$. In particular:
  \begin{enumerate}
  \item[(i)] Is $\sigma_{sF}(T)$ (equivalently, $\sigma_{lF}(T)$) rotation invariant?
  \item[(ii)] Can $\sigma_{uF}(T)$ and $\sigma_{lF}(T)$ both be proper subsets of $\sess(T)$?
  \end{enumerate}
  We know $\partial\sigma(\LL)\subseteq\sigma_{sF}(T)\subseteq\sap(\LL)$. The answer to (i) is positive in all
  examples satisfying (Per) where we can determine these spectra, and for $n=1$, where they are described in
  \cite{K16}: there, by the proof of \cite[Theorem~2.1]{K16}, $T$ is a one-dimensional extension of a
  compact perturbation of $\LL$, so all their semi-Fredholm spectra coincide, and all of them are rotation
  invariant \cite[Corollary~2.2(3) and Theorem~2.7(1)]{K16}. So the problem concerns $n\ge2$. The argument for
  $\sigma_{uF}$ does not dualize directly: for $n\ge2$ the gradients form a
  closed subspace of $E$ of infinite codimension, so surjectivity of
  $\LL-\lambda$ gives no information about the range of $T-\lambda$. For north--south
  maps whose derivatives at the two fixed points have eigenvalues of equal
  moduli (for example the disc), the answer is given by Corollary~\ref{c:ns}. In general,
  Theorem~\ref{t:per} and Corollary~\ref{c:sFper} place the annuli $\mathcal A_\pm(a)$ of admissible
  periodic points in $\sigma_{lF}(T)$, and their intersections with $\sap(\LL)$ in $\sigma_{sF}(T)$, and
  Proposition~\ref{p:circ} places finitely many circles in each local annulus $\mathcal R(a)$ in $\sigma_{sF}(T)$.
  Open cases include the parts of the local annuli not covered by these results, already for
  general north--south maps (the remark after Theorem~\ref{t:ns}), and the annuli between the
  local annuli of different periodic orbits. Partial results in this direction, in particular for
  maps whose chain-recurrent set is hyperbolic, will be published elsewhere.
\item\label{op:gaps} \emph{Gaps.} For $n\ge2$ a gap of $\sigma(\LL)$ at radius $r$ implies that
  the derivative cocycle has a dominated splitting with fibres of constant
  dimensions $d$ and $n-d$, $1\le d\le n-1$, and by
  Proposition~\ref{p:ncomp} there are at most $n-1$ gaps. Gaps do occur for
  $n=3$ (Examples~\ref{ex:torus} and~\ref{ex:inside}), and by
  Theorem~\ref{t:SF}(1) they always lie in $\sess(T)$, with index $-\infty$. Can gaps occur for $n=2$? Informally, products of
  a rotation with an interval diffeomorphism on a planar annulus give no gap,
  because the derivatives of the interval map at the ends of a wandering
  interval straddle~$1$. A gap for $n=2$ would need a dominated splitting of
  $\bG\times\R^2$ into two invariant line fields. Does Proposition~\ref{p:gaps} hold
  for annular gaps without (Per)? Its proof uses (Per) only through
  Proposition~\ref{p:specL} and the existence of a non-periodic point in $G$.
\item \emph{Unbounded periods.} Do the conclusions of Theorem~\ref{t:noPer} hold
  without (BP)? In that case Lemma~\ref{l:struct}(1), the density of $\mathcal P^*$ in
  Lemma~\ref{l:struct}(3), and the uniform bound in Step~3 of the proof of
  Theorem~\ref{t:noPer} are no longer available. A test case is a twist map
  $\varphi(r,\theta)=(r,\theta+2\pi\alpha(r))$ of the closed disc, with a smooth $\alpha$ that is constant near
  $r=0$ and equal to $1/k$ on disjoint intervals $I_k$ accumulating at a point.
\item\label{op:noninv} \emph{Non-invertible $T$.} When $M$ has zeros or $\varphi$ is not a
  diffeomorphism, several steps above fail: two-sided orbits are not
  available, the set $Z$ need not be invariant, and $\nabla f$ need not vanish
  on $Z$. Without a condition of type (Per), $\sess(T)$ can be a segment
  (take $\varphi=\mathrm{id}$ and $M(x)=x_1$ on the unit disc; compare
  Remark~\ref{r:noPer}). A natural conjecture is that $\sess(T)$ is a disc or an
  annulus centred at $0$ provided the periodic points of $\varphi$ form a set of
  first category and the zero set of $\det D\varphi$ is nowhere dense. For $n=1$,
  an increasing $\varphi$ with $\varphi(x)>x$ on $(0,1)$ and a weight with finitely many zeros, all in
  $(0,1)$, we expect that the zeros fill the hole of the annulus, so that
  $\sess(T)=\sigma_w(T)=\sigma_b(T)$ is the disc $\{|z|\le\rho_+\}$, $\rho_+=\max(|M(0)|\varphi'(0),|M(1)|\varphi'(1))$.
\item \emph{Higher derivatives.} In $C^{(m)}(\bG)$, $m\ge2$, Theorems~\ref{t:A}(1),(3)
  and~\ref{t:SF} hold (Theorem~\ref{t:Cm}), and the roots $\lambda$ of
  $\lambda^p=M_p(x)e_{i_1}\cdots e_{i_j}$, $j<m$, that lie outside $\{\rho_-^{(m)}\le|z|\le\rho_+^{(m)}\}$ are
  eigenvalues of $T$ (Proposition~\ref{p:jets} and Theorem~\ref{t:Cm}). Are these all
  the points of $\sigma(T)$ outside this annulus? The proof of
  Theorem~\ref{t:A}(2) does not see eigenfunctions that vanish to some order at
  the periodic point.
\item \emph{Other spaces.} Do analogous results hold in spaces of Lipschitz functions, or in
  algebras of analytic functions such as $C^{(1)}_A(G)$, $G\subset\C^n$?
\end{enumerate}

\section*{Declaration of generative AI and AI-assisted technologies in the research and writing process}
During the preparation of this work the author used Claude (Anthropic) in developing and
checking the arguments and in drafting the text. After using this tool, the author reviewed
and edited the content as needed and takes full responsibility for the content of the
publication.

\end{document}